\documentclass[english]{myarticle}

\usepackage{pgfplots}
\pgfplotsset{compat=1.18}

\title{Switching to Secondary Nonhyperbolic Cycles from Codim 2 Bifurcations of Cycles in ODEs}

\author{Bram Lentjes\thanks{Department of Mathematics, Hasselt University, Diepenbeek Campus, 3590 Diepenbeek, Belgium \email{(bram.lentjes@uhasselt.be)}.}
\and Maikel M. Bosschaert\thanks{Julius Center for Health Sciences and Primary Care, University Medical Center Utrecht, Utrecht University, 3584 CX Utrecht, The Netherlands \email{(maikel.bosschaert@umcutrecht.nl)}.}
\and Yuri A. Kuznetsov\thanks{Department of Mathematics, Utrecht University, 3508 TA Utrecht, The Netherlands and Department of Applied Mathematics, University of Twente, 7500 AE Enschede, The Netherlands \email{(i.a.kouznetsov@uu.nl)}.}}

\DeclareMathOperator{\inv}{INV}
\DeclareMathOperator{\spn}{span}
\DeclareMathOperator{\loc}{loc}
\newcommand{\flipT}{\hspace{-0.08em}{\rotatebox[origin=c]{180}{\scalebox{0.75}{$T$}}}}

\begin{document}
\maketitle

\begin{abstract}
In this paper, we perform the parameter-dependent center manifold reduction near the generalized period-doubling, 1:2 resonance, 1:4 resonance, fold-flip, and flip-Neimark-Sacker bifurcations of limit cycles in ODEs. This enables us to initialize the continuation of secondary codimension one cycle bifurcations of double- or quadruple-period cycles emanating from these codimension two bifurcation points. The resulting formulas are obtained via a normalization method based on the Fredholm alternative in a periodic setting. They are independent of the state space dimension and rely on solutions to certain periodic linear boundary-value problems. This structure allows for the use of robust numerical techniques based on orthogonal collocation. The actual implementation is described in detail, and its effectiveness is demonstrated on various models. This work completes the development of efficient computational methods for all generic local codimension one and two bifurcations of limit cycles in finite-dimensional ODEs.
\end{abstract}



\begin{sloppypar}
\section{Introduction} \label{sec:introduction}
Consider a system of ordinary differential equations depending on parameters
\begin{equation} \label{eq:ODE} \tag{ODE}
    \dot{x}(t) = f(x(t), \alpha),
\end{equation}
where $x(t) \in \mathbb{R}^n$, $\alpha \in \mathbb{R}^p$ and $f : \mathbb{R}^n \times \mathbb{R}^p \to \mathbb{R}^n$ is sufficiently smooth. It is well-known that isolated periodic orbits (limit cycles) of \eqref{eq:ODE} play an important role in applications. In generic systems of the form \eqref{eq:ODE} depending on one control parameter ($p=1$), a limit cycle is hyperbolic over an open interval of parameter values $\alpha$. At a boundary of this interval, it may still exist but become nonhyperbolic, generically giving rise to a \emph{fold} (limit point), \emph{period-doubling} (flip), or \emph{Neimark-Sacker} (torus) bifurcation. In two-parameter $(p=2)$ generic systems, these local bifurcations occur at certain curves in the parameter plane. Codimension two (codim 2) cycle bifurcations arise when two independent bifurcation conditions are satisfied. Depending on the case, codim 1 bifurcation curves may intersect or undergo a higher-order degeneracy at such a point. These codim 2 points play the role of organizing centers for the local dynamics near a degenerate cycle; see \cite{Kuznetsov2023a} for further details.

All eleven local codim 2 bifurcations of limit cycles in generic ODEs are well-understood theoretically with the help of the corresponding Poincar\'e maps and their normal forms on a parameter-dependent center manifold \cite{Kuznetsov2023a, Kuznetsov2019, Arnold1988, Guckenheimer1983}. The parameter-dependent normal forms for these codim 2 bifurcations can be used to derive nondegeneracy and transversality conditions, and to classify the bifurcation structures. Moreover, they provide insight into the unfolding of the bifurcation and determine the types of interesting dynamics that can arise near a codim 2 bifurcation point. However, applications of these results to the analysis of concrete ODEs are exceptional, since higher-order partial derivatives of the Poincar\'e map are required to compute the critical and parameter-related normal form coefficients \cite{Kuznetsov2023a, Kuznetsov2005}. These derivatives are hardly available numerically; see \cite{Witte2014, Witte2013} and the references therein. However, there is an alternative technique that is better suited to numerical bifurcation analysis. Building on the critical periodic center manifold theorem for nonhyperbolic cycles \cite{LentjesCMODE} and periodic normal forms \cite{Iooss1988, Iooss1999}, the authors of \cite{Kuznetsov2005} introduced the \emph{periodic normalization method} to compute critical normal form coefficients for all codim 1 cycle bifurcations in \eqref{eq:ODE}; see also \cite[Section 5.6]{Kuznetsov2023a} for an introductory overview. Later, the authors of \cite{Witte2013, Witte2014} extended this approach to study all codim 2 cases. One advantage of this normalization method is that the center manifold reduction and the calculation of the normal form coefficients are performed simultaneously. This method yields compact explicit expressions for the critical normal form coefficients in terms of solutions to certain periodic linear boundary-value problems. Such formulation enables the use of robust numerical
boundary-value solvers based on orthogonal collocation. Furthermore, these formulas have been fully implemented in the well-known user-friendly \verb|MATLAB| software package \verb|MatCont| \cite{Dhooge2003, Dhooge2008, Liessi2026}, and have been partially incorporated into the high-performance open-source \verb|Julia| software package \verb|BifurcationKit| \cite{Veltz2020}.

Computing the critical normal form coefficients at a codim 2 cycle bifurcation point yields qualitative insight into the types of new solutions (secondary nonhyperbolic limit cycles, bifurcations of tori, homo- and heteroclinic orbits) that may arise. While it is already valuable to know that such solutions can occur, our primary interest lies in determining the precise locations of the corresponding bifurcation curves in the parameter plane, and identifying the associated nonhyperbolic orbits in state space. In five out of the eleven codim 2 cycle bifurcations, there are generically secondary codim 1 cycle bifurcation curves rooted at these codim 2 points. More precisely, a secondary fold of cycles (LPC) curve of double-period cycles emanates from a \emph{generalized period-doubling} (GPD) point, while two secondary LPC curves of quadruple-period cycles emanate from a \emph{1:4 resonance} (R4) point. Secondary Neimark-Sacker (NS) curves of double-period cycles emanate from the \emph{1:2 resonance} (R2), \emph{fold-flip} (LPPD), and \emph{flip-Neimark-Sacker} (PDNS) points, whereas an NS curve of quadruple-period cycles emanates from the R4 point. This paper aims to derive asymptotically accurate predictors of these secondary codim 1 cycle bifurcation curves in the parameter plane, together with the corresponding nonhyperbolic cycles in state space. A central novelty of this paper is the development of a parameter-dependent extension of periodic normalization, which is particularly well-suited to this task and offers significant advantages over the Poincaré map approach. There are two main reasons for this. First, the nonhyperbolic cycles lie on the parameter-dependent periodic center manifold, for which this method yields an explicit parametrization. Second, this approach retains the additional phase component that is eliminated in the Poincaré map formulation, making it more effective for deriving an approximation to these nonhyperbolic cycles. The resulting predictors are sufficient to initialize the numerical continuation of the emanating secondary codim 1 curves using only local information available near the codim 2 point. Without these predictors, locating these secondary bifurcation curves and associated nonhyperbolic cycles is notoriously difficult and time-consuming. 

All formulas derived in this work have been implemented in the well-known \verb|MATLAB| numerical bifurcation analysis package \verb|MatCont|, but also in the open-source \verb|Julia| package \verb|PeriodicSwitchingODEs| \cite{PeriodicSwitchingODEs} that is compatible with \verb|BifurcationKit|. Based on the results in \cite{Kuznetsov2023a, Beyn2002, Kuznetsov2008, Kuznetsov1999, Meijer2013, Witte2013, Witte2014}, we may finally conclude that local one- and two-parameter bifurcation analysis of equilibria and limit cycles is now fully supported for generic systems of the form \eqref{eq:ODE}. Note that a similar but less involved analysis has been available for generic finite-dimensional iterated maps since 2019 \cite{Kuznetsov2019, Govaerts2007, Kuznetsov2005a}, and has been fully implemented in the \verb|MATLAB| software package \verb|MatContM| \cite{Kuznetsov2019, Meijer2017, Neirynck2016}.

\subsection{Overview}
The paper is organized as follows. In \cref{sec:periodic CM NF}, we review and extend the results from \cite{LentjesCMODE, Iooss1988, Iooss1999} on periodic smooth center manifolds and normal forms for \eqref{eq:ODE}, shifting attention from the critical case to the parameter-dependent setting. In particular, the existence of a periodic parameter-dependent center manifold provides a rigorous foundation for the results obtained in \cite{Witte2013, Witte2014, Kuznetsov2023a}.

In \cref{sec:normal forms codim 2}, we derive the periodic parameter-dependent normal forms for five codim 2 cycle bifurcations of interest. We also state the associated nondegeneracy conditions and derive the corresponding transversality conditions for each bifurcation; see also \Cref{appendix:derivation periodic}. Additionally, we obtain asymptotic expressions for the primary and secondary codim 1 cycle bifurcation curves in the parameter plane, along with an asymptotic expression for the corresponding nonhyperbolic cycles within the periodic center manifold. An application of the theoretical results on Poincar\'e maps reveals the nature (nondegenerate or degenerate) and direction (subcritical or supercritical) of these bifurcations.

In \cref{sec:normalization}, we extend the periodic normalization method to parameter-dependent systems of the form \eqref{eq:ODE}. This enables the computation of parameter-dependent normal form coefficients at the generic GPD, R2, R4, LPPD, and PDNS bifurcation points. We derive explicit formulas for all coefficients necessary to verify the transversality conditions, to construct predictors for the primary and secondary codim 1 cycle bifurcation curves in the parameter plane, and to characterize the corresponding nonhyperbolic limit cycles in state space.

In \cref{sec:implementationandexamples}, we discuss the implementation and illustrate the effectiveness and practical accuracy of our numerical methods for all five codim 2 bifurcations of interest across various models and examples.

\section{Periodic center manifolds and normal forms} \label{sec:periodic CM NF}
Consider \eqref{eq:ODE} with $f \in C^{k+1}(\mathbb{R}^n \times \mathbb{R}^p, \mathbb{R}^n)$ for some $k \geq 1$. Assume that \eqref{eq:ODE} admits a $T$-periodic solution $\gamma$ for some (minimal) $T > 0$ at the critical parameter value $\alpha = 0$, and let $\Gamma \coloneqq \gamma(\mathbb{R})$ denote the associated (limit) cycle. In fact, for the local analysis that follows, it suffices
to assume that $f$ is $C^{k+1}$-smooth on an open neighborhood of $\Gamma\times\{0\}^p$. Let $U(t,s) \in \mathbb{R}^{n \times n}$ be the fundamental matrix of the linear variational equation around $\Gamma$ at $\alpha = 0$. Assume in addition that $\Gamma$ is \emph{nonhyperbolic}, meaning that the total algebraic multiplicity of the Floquet multipliers of $U(s+T,s)$ on the unit circle is $n_0+1\geq2$. Thus, in addition to the always present \emph{trivial (Floquet) multiplier} $1$, counted with its algebraic multiplicity, at least one further critical multiplier is present. Denote the set of distinct critical multipliers by $\Lambda_0$, and denote the algebraic multiplicity of $\lambda\in\Lambda_0$ by $m_\lambda$. Let $X_0(s)$ denote the associated $(n_0+1)$-dimensional \emph{center subspace} (at time $s$), and let $X_0 \coloneqq \{(s,y_0) \in \mathbb{R} \times \mathbb{R}^n : y_0 \in X_0(s) \}$ denote the $(1+ (n_0+1))$-dimensional \emph{center bundle} in the extended state space $\mathbb{R} \times \mathbb{R}^n$. Under these assumptions, the periodic center manifold theorem \cite[Theorem 1]{LentjesCMODE} applies to \eqref{eq:ODE} at $\alpha=0$. Hence, there exists a locally defined $T$-periodic (critical) $C^k$-smooth $(n_0+1)$-dimensional locally invariant manifold around $\Gamma$ whose tangent bundle restricted to $\Gamma$ is $X_0$.

The first aim of this section is to construct a $C^k$-smooth family of local periodic invariant manifolds $\{\mathcal{W}_\alpha^c(\Gamma)\}_\alpha$ for sufficiently small $\|\alpha\|$, whose fiber at $\alpha=0$ is a periodic critical center manifold of $\Gamma$. To achieve this, we consider the augmented system
\begin{equation} \label{eq:ODEextended}
    \begin{dcases}
        \dot{x}(t) = f(x(t),\alpha(t)),\\
        \dot{\alpha}(t) = 0.
    \end{dcases}
\end{equation}
This system admits a $T$-periodic solution $\hat{\gamma}$ defined by $\hat{\gamma}(t)\coloneqq(\gamma(t),0)$ for all $t \in \mathbb{R}$, with associated (limit) cycle $\hat{\Gamma} = \hat{\gamma}(\mathbb{R})$ in $\mathbb{R}^{n} \times \mathbb{R}^p$. The monodromy matrix $\hat{U}(s+T,s)$ of the linear variational equation around $\hat{\Gamma}$ has the original Floquet multipliers together with $p$ additional multipliers equal to $1$, counted with algebraic multiplicity. Consequently, $\hat{\Gamma}$ is nonhyperbolic and has an $(n_0+1+p)$-dimensional center subspace $\hat{X}_0(s)$ for all $s \in \mathbb{R}$. Since the augmented vector field associated with \eqref{eq:ODEextended} is also $C^{k+1}$-smooth, the parameter-independent periodic center manifold theorem \cite[Theorem 1]{LentjesCMODE} applies to \eqref{eq:ODEextended}. Hence, there exists a locally defined $T$-periodic $C^k$-smooth $(n_0 + 1 + p)$-dimensional invariant manifold $\mathcal{W}^c_{\loc}(\hat{\Gamma})$ around $\hat{\Gamma}$ whose tangent bundle restricted to $\hat{\Gamma}$ is the center bundle $\hat{X}_0$. Next, consider the projection $\pi_p:\mathbb{R}^n\times\mathbb{R}^p\to\mathbb{R}^p$ with action $\pi_p (x,\alpha) \coloneqq \alpha$. Since the parameter dynamics in \eqref{eq:ODEextended} is trivial, the stable and unstable subspaces of $\hat{U}(s+T,s)$ are both contained in $\mathbb{R}^n\times\{0\}^p$. Because $\mathbb{R}^n \times \mathbb{R}^{p}$ can be decomposed into a direct sum of the stable, center, and unstable subspaces of $\hat{U}(s+T,s)$, the restriction of $\pi_p$ to $\hat{X}_0(s)$ is surjective for every $s\in\mathbb{R}$. Because $\mathcal{W}^c_{\loc}(\hat{\Gamma})$ is tangent to $\hat{X}_0$ along $\hat{\Gamma}$, the restriction of $\pi_p$ to $\mathcal{W}^c_{\loc}(\hat{\Gamma})$ remains a submersion of rank $p$ in a sufficiently small neighborhood of $\hat{\Gamma}$. The submersion theorem therefore guarantees, after possibly shrinking this neighborhood to $U_\Gamma \times U_p \supseteq \Gamma \times \{0\}^p$, that for each fixed $\alpha\in U_p$, the fiber
\begin{equation*}
    \mathcal{W}_\alpha^c(\Gamma) \coloneqq \{x\in\mathbb{R}^n : (x,\alpha) \in \mathcal{W}^c_{\loc}(\hat{\Gamma}) \}
\end{equation*}
is a locally defined $C^k$-smooth $(n_0+1)$-dimensional manifold, and that the family $\{\mathcal{W}_\alpha^c(\Gamma)\}_{\alpha\in U_p}$ depends $C^k$-smoothly on $\alpha$. Since $\dot{\alpha}=0$ in \eqref{eq:ODEextended}, each fiber $\mathcal{W}_\alpha^c(\Gamma)$ is locally invariant under \eqref{eq:ODE} at the fixed value of $\alpha$. In particular, $\mathcal{W}_0^c(\Gamma)$ contains $\Gamma$ and its tangent bundle restricted to $\Gamma$ coincides with $X_0$. We refer to $\mathcal{W}_\alpha^c(\Gamma)$ as the \emph{(local) periodic parameter-dependent center manifold} at $\alpha$.

The second aim of this section is to describe the local dynamics of \eqref{eq:ODE} on $\mathcal{W}_{\alpha}^c(\Gamma)$. It follows from  \cite[Section III.3]{Iooss1999} and \cite[Section 6]{Iooss1988} that one can select $(\tau,\xi)$-coordinates on $\mathcal{W}_{\alpha}^c(\Gamma)$ so that the restriction of \eqref{eq:ODE} on $\mathcal{W}_{\alpha}^c(\Gamma)$ can be described in terms of \emph{periodic parameter-dependent normal forms}, see especially \cite[Theorem III.19]{Iooss1999}. Let us summarize in the remaining part of this section some basic principles of this theory. The $(\tau,\xi)$-coordinate system and normal forms consist of two parts. The first part $\tau \in \mathbb{R}$ expresses the dynamics along $\Gamma$ by a time-dependent phase and the second part $\xi \in \mathbb{R}^{n_0}$ expresses the dynamics transverse to $\Gamma$ in terms of this phase, see \cite[Figure 5.18-5.22]{Kuznetsov2023a} for a visualization when $n_0 \in \{1,2\}$. The normal forms depend on the location and multiplicities of the critical multipliers on the unit circle. Since $X_0(\tau)$ is $(n_0+1)$-dimensional, it follows from \cite[Proposition III.1 and III.4]{Iooss1999} that there exists an $lT$-periodic $C^{k+1}$-smooth basis of $X_0(\tau) = \oplus_{\lambda \in \Lambda_0} E_\lambda(\tau)$ for some $l \in \{1,2\}$, where $E_\lambda(\tau)$ is the $m_\lambda$-dimensional (\emph{generalized}) \emph{eigenspace} (at time $\tau$) associated with a multiplier $\lambda$. For the five generic codim 2 bifurcations considered here, each critical multiplier $\lambda \in \Lambda_0$ has geometric multiplicity one, so a single Jordan chain per multiplier suffices. To construct for $\lambda \neq -1$ a $T$-periodic $C^{k+1}$-smooth basis $\{\varphi_0(\tau),\dots,\varphi_{m_\lambda - 1}(\tau)\}$ of $E_\lambda(\tau) \subseteq \mathbb{C}^n$, one has to solve the periodic linear operator equation(s)
\begin{equation} \label{eq:ODEeig}
    (\mathcal{A} - \sigma I) \varphi_i = 
    \begin{cases}
    0, \quad &i = 0,\\
    \varphi_{i-1}, \quad &i=1,\dots,m_\lambda-1,
    \end{cases}
\end{equation}
where $\sigma \in \mathbb{C}$ is the associated \emph{Floquet exponent} (a number satisfying $\lambda = e^{\sigma T}$), and $\mathcal{A} : \mathcal{D}(\mathcal{A}) \subseteq C_T(\mathbb{R},\mathbb{C}^n) \to C_T(\mathbb{R},\mathbb{C}^n)$ is the closed linear operator defined by
\begin{equation} \label{eq:actionA}
    \mathcal{D}(\mathcal{A}) \coloneqq C_T^1(\mathbb{R},\mathbb{C}^n), \quad (\mathcal{A} \varphi)(\tau) \coloneqq A(\tau) \varphi(\tau) - \dot{\varphi}(\tau),
\end{equation}
where $A(\tau) \coloneqq D_1f(\gamma(\tau),0)$. Here, $C_T^l(\mathbb{R},\mathbb{C}^n)$ denotes the space of $T$-periodic $C^l$-smooth $\mathbb{C}^n$-valued functions defined on $\mathbb{R}$ with $l \in \{0,1\}$. In particular, $C_T(\mathbb{R},\mathbb{C}^n) \coloneqq C_T^0(\mathbb{R},\mathbb{C}^n)$ is a Banach space when equipped with the supremum norm. We refer to \cite[Section 3]{Article2} and \cite[Section 3]{Article3} for more information on topological and spectral properties $\mathcal{A}$, explicitly recalling here that the spectrum of $\mathcal{A}$ consists of isolated eigenvalues of finite type only:
\begin{equation} \label{eq:spectrumA}
    \sigma(\mathcal{A}) = \sigma_p(\mathcal{A}) = \{ \sigma \in \mathbb{C} : \text{$\sigma$ is a Floquet exponent} \}.
\end{equation}
Since the trivial multiplier $1$ is always present on the unit circle, with associated $T$-periodic eigenfunction $\dot{\gamma}$, we choose $\varphi_0 \coloneqq \dot{\gamma}$ and $\tilde{X}_0(\tau) \coloneqq \spn \{\varphi_1(\tau),\dots,\varphi_{n_0}(\tau)\}$ whenever $-1 \notin \Lambda_0$. Here, for each pair of nonreal complex conjugate critical multipliers, this basis is obtained by replacing the corresponding complex (generalized) eigenfunctions by their real and imaginary parts. For each $\tau\in\mathbb R$, we then define the coordinate map $\tilde Q_0(\tau):\mathbb R^{n_0}\to\tilde X_0(\tau)$ by
\begin{equation*}
    \tilde Q_0(\tau)\xi \coloneqq \sum_{i=1}^{n_0}\xi_i\varphi_i(\tau), \quad \forall\xi=(\xi_1,\ldots,\xi_{n_0})\in\mathbb R^{n_0}.
\end{equation*}
For each critical multiplier $\lambda \neq -1$, fix the unique Floquet exponent $\sigma$ satisfying $\Im(\sigma) \in (-\pi/T,\pi/T)$. Let $M_0$ denote the corresponding real block-Jordan representation of the selected critical Floquet exponents, and let $\tilde{M}_0$ be obtained from $M_0$ by removing the first row and column that are associated with the phase direction. Moreover, we let $\tilde{M}_0^\star$ denote the adjoint (transpose) of $\tilde{M}_0$.

\begin{theorem}[{\cite[Theorem III.7, III.10 and III.19]{Iooss1999}}] \label{thm:normalformI}
Assume that $-1$ is not a critical multiplier. Then there exist a $C^k$-smooth map $H : \mathbb{R} \times \mathbb{R}^{n_0} \times U_p \to \mathbb{R}^n$ and maps $p : \mathbb{R} \times \mathbb{R}^{n_0} \times U_p \to \mathbb{R}$ and $P:\mathbb{R} \times \mathbb{R}^{n_0} \times U_p \to \mathbb{R}^{n_0}$ such that every solution $x : I \subseteq \mathbb{R} \to \mathbb{R}^n$ of \eqref{eq:ODE} on $\mathcal{W}_{\alpha}^{c}(\Gamma)$ may be represented locally as
\begin{equation*}
    x(t)= \gamma(\tau) + \tilde{Q}_0(\tau)\xi + H(\tau,\xi,\alpha), \quad \forall t \in I,
\end{equation*}
where the time dependence of the coordinates $(\tau,\xi)$ describing the dynamics of \eqref{eq:ODE} on $\mathcal{W}_{\alpha}^{c}(\Gamma)$ is defined by the normal form
\begin{equation*}
    \begin{cases}
    \dfrac{\mathrm{d} \tau}{\mathrm{d}t} = 1 + \chi(\xi_1) + p(\tau,\xi,\alpha) + o( \|\xi\|^{k}),\\
    \\[-8pt]
    \dfrac{\mathrm{d} \xi}{\mathrm{d}\tau} = \tilde{M}_0 \xi + P(\tau,\xi,\alpha) + o( \|\xi\|^{k}),
    \end{cases}
\end{equation*}
where $\chi(\xi_1) = 0$ if the trivial multiplier is simple. Otherwise, $\chi(\xi_1)=\xi_1$, where $\xi_1$ denotes the coordinate associated with the first generalized trivial direction. Here the functions $H,p$, and $P$ are $T$-periodic in $\tau$ and may contain terms depending only on $\alpha$, as well as terms linear in $\xi$ whose coefficients vanish at $\alpha=0$. Moreover, $H$ satisfies
$H(\cdot,0,0) = D_\xi H(\cdot,0,0) = 0$, while $p$ and $P$ are polynomials of degree at most $k$ in $\xi$, whose coefficients of degree $j$ are $C^k$-smooth in $\tau$ and $C^{k-j}$-smooth in $\alpha$. The $o$-terms are $T$-periodic in $\tau$, with the little-$o$ estimates holding locally uniformly in $(\tau,\alpha)$. Furthermore, $p$ and $P$ satisfy
\begin{equation*}
    \frac{\mathrm{d}}{\mathrm{d}\tau}p(\tau,e^{-\tau \tilde{M}_0^{\star}} \xi,\alpha) = 0, \quad  \frac{\mathrm{d}}{\mathrm{d}\tau}\bigg( e^{\tau \tilde{M}_0^{\star}} P(\tau,e^{-\tau \tilde{M}_0^{\star}} \xi,\alpha)\bigg) = 0, \quad  \forall (\tau,\xi,\alpha) \in \mathbb{R} \times \mathbb{R}^{n_0} \times U_p.
\end{equation*}
\end{theorem}
We now consider the case where $-1$ is a critical Floquet multiplier. Following \cite[Chapter III]{Iooss1999}, we work with a $T$-antiperiodic Jordan chain satisfying \eqref{eq:ODEeig} with $\sigma=0$, where $\mathcal{A}:C_{\flipT}^1(\mathbb{R},\mathbb{R}^n)\to C_{\flipT}(\mathbb{R},\mathbb{R}^n)$, and $C_{\flipT}^l(\mathbb{R},\mathbb{R}^n)$ denotes the space of $T$-antiperiodic $C^l$-smooth $\mathbb{R}^n$-valued functions defined on $\mathbb{R}$ for $l \in \{0,1\}$. Consider the decomposition
\begin{equation*}
    \tilde{X}_0(\tau)=\tilde{X}'_0(\tau)\oplus\tilde{X}''_0(\tau),
\end{equation*}
where $\tilde{X}'_0(\tau)$ \vspace{-0.1em} is spanned by $T$-periodic functions $\varphi_1(\tau),\dots,\varphi_{n_0'}(\tau)$, while $\tilde{X}''_0(\tau)$ is spanned by $T$-antiperiodic functions $\varphi_{n_0'+1}(\tau),\dots,\varphi_{n_0'+n_0''}(\tau)$, with $n_0'+n_0''=n_0$. \vspace{-0.2em} For $\xi=(\xi',\xi'')$, define the symmetry $\tilde{S}_0:\mathbb{R}^{n_0}\to\mathbb{R}^{n_0}$ by $\tilde{S}_0\xi\coloneqq (\xi',-\xi'')$. Then $\tilde{Q}_0(\tau+T)\xi=\tilde{Q}_0(\tau)\tilde{S}_0\xi$ for all $(\tau,\xi)\in\mathbb{R}\times\mathbb{R}^{n_0}$, and the following normal form theorem holds.

\begin{theorem}[{\cite[Theorem III.13 and III.19]{Iooss1999}}] \label{thm:normalformII} 
Assume that $-1$ is a critical multiplier. Then the conclusions of \Cref{thm:normalformI} remain valid with the following modification: the maps $H,p$ and $P$ are $2T$-periodic in the first component and satisfy
\begin{equation*}
    H(\tau+T, \xi,\alpha) = H(\tau, \tilde{S}_0\xi,\alpha), \quad p(\tau+T,\xi,\alpha) = p(\tau, \tilde{S}_0\xi,\alpha), \quad P(\tau+T,\tilde{S}_0\xi,\alpha) =  \tilde{S}_0P(\tau, \xi,\alpha),
\end{equation*}
for all $(\tau,\xi,\alpha) \in \mathbb{R} \times \mathbb{R}^{n_0} \times U_p$.
\end{theorem}

Applying these periodic normal form theorems to a previously selected manifold $\mathcal{W}_{\alpha}^{c}(\Gamma)$ at a fixed $\alpha \in U_p$ yields the local parametrization
\begin{equation*}
    \mathcal{W}_{\alpha}^{c}(\Gamma) = \{ \gamma(\tau)  + \tilde{Q}_0(\tau)\xi + H(\tau,\xi,\alpha) \in \mathbb{R}^n : \tau \in \mathbb{R} \mbox{ and } \xi \in V_0 \},
\end{equation*}
where $V_0 \subseteq \mathbb{R}^{n_0}$ is a sufficiently small neighborhood of the origin. In the presence of the multiplier $-1$, the neighborhood $V_0$ is chosen invariant under $\tilde S_0$, meaning that $\tilde{S}_0 V_0 = V_0$. Here, the map $H$ can be regarded as the nonlinear correction term in the parameter-dependent center manifold parametrization.

In the sequel, whenever nonreal complex conjugate critical multipliers are present, we equivalently express the real center manifold parametrization and periodic normal forms from \cref{thm:normalformI,thm:normalformII} in complex conjugate coordinates. In this complex representation, $\tilde M_0^\star$ denotes the conjugate transpose of $\tilde M_0$; see \cref{appendix:derivation periodic} for further details and derivations.

\section{Predictors of secondary nonhyperbolic cycles} \label{sec:normal forms codim 2}
Recall from \cref{sec:introduction} that there are five out of eleven codim 2 cycle bifurcations at which additional secondary codim 1 bifurcation curves of limit cycles are rooted. The goal of this section is to derive, by applying the appropriate periodic normal form theorem (\cref{thm:normalformI} or \cref{thm:normalformII}), a periodic parameter-dependent normal form for each of these codim 2 bifurcations, and to provide an asymptotic expansion of the associated secondary bifurcation curves in the normal form. In what follows, we assume that $k$ is sufficiently large to justify the stated asymptotic remainder estimates, accounting for the resonance-induced symmetries, and replace the $o$-terms by weaker $\mathcal{O}$-terms whenever appropriate.

The explicit computation of the periodic parameter-dependent normal forms for these five codim 2 cycle bifurcations is delegated to \cref{appendix:derivation periodic}. To analyze the local dynamics of \eqref{eq:ODE} on $\mathcal{W}_\alpha^c(\Gamma)$ for parameter values $\alpha$ sufficiently close to the critical value $\alpha = 0$, we assume that the bifurcation in \eqref{eq:ODE} is \emph{generic}, meaning that the corresponding \emph{nondegeneracy} and \emph{transversality} conditions are satisfied; see \cite[Section 2]{Kuznetsov2023a} for further details. For each bifurcation, the nondegeneracy conditions will be specified in this section, while the transversality conditions will be detailed in \cref{sec:normalization} and \cref{appendix:derivation periodic}. In particular, the assumption of these conditions allows us to simplify the normal form by introducing regular local unfolding parameters $\beta = (\beta_1, \beta_2) \in \mathbb{R}^2$ in place of the original parameters $\alpha = (\alpha_1, \alpha_2) \in \mathbb{R}^2$, so that we can write $\mathcal W_\beta^c(\Gamma)\coloneqq \mathcal W_{\alpha(\beta)}^c(\Gamma)$. The results in \cref{appendix:derivation periodic} show that the five codim 2 bifurcations of interest take in $\beta$-coordinates the form
\begin{equation} \label{eq:periodic normal form}
    \begin{dcases}
        \dot{\tau} = 1 + \hat{p}(\xi,\beta) + r(\tau,\xi,\beta), \\
        \dot{\xi} = \hat{P}(\xi,\beta) + R(\tau,\xi,\beta),
    \end{dcases}
\end{equation}
where $\hat{p}$ and $\hat{P}$ are finite-order polynomial truncations in $\xi$, with coefficients depending smoothly on $\beta$, while $r$ and $R$ contain the corresponding higher-order terms that are $lT$-periodic in $\tau$ for some $l \in \{1,2,4\}$. Here, the dot denotes differentiation with respect to $t$, and $\hat P$ and $R$ include the contributions obtained from an application of the chain rule.

Hence, the local dynamics of \eqref{eq:ODE} near $\Gamma$ can be described on $\mathcal{W}_\beta^c(\Gamma)$ by the normal form \eqref{eq:periodic normal form}. At $\beta=0$, the trivial solution $\xi=0$ of the transverse system corresponds to the primary cycle at the codim 2 bifurcation point. In the truncated transverse system 
\begin{equation} \label{eq:transversetruncated} 
\dot{\xi} = \hat{P}(\xi,\beta), 
\end{equation} 
a secondary nonhyperbolic limit cycle in \eqref{eq:ODE} is approximated by a nontrivial equilibrium undergoing a fold, pitchfork, or Hopf bifurcation. These equilibrium bifurcations provide leading-order approximations to fold, period-doubling, and Neimark-Sacker bifurcations of limit cycles in \eqref{eq:ODE}, respectively. Here, the correspondence between pitchfork and period-doubling bifurcations results from the $\tilde S_0$-symmetry in the $T$-antiperiodic setting. We therefore obtain asymptotic expansions of the secondary bifurcation curves in $(\xi,\beta)$-coordinates by determining the nontrivial equilibria of \eqref{eq:transversetruncated} and imposing the corresponding equilibrium bifurcation conditions near $\beta=0$. To establish the persistence, nature (nondegenerate or degenerate), and direction (subcritical or supercritical) of these codim 1 bifurcation curves in the full normal form \eqref{eq:periodic normal form}, we proceed as follows. We begin by reparametrizing the reduced flow on $\mathcal{W}_{\beta}^c(\Gamma)$ such that  $\dot{\tau} = 1$, which is allowed since $1 + \hat{p}(\xi,\beta) + r(\tau,\xi,\beta) > 0$ for all $\tau \in [0,lT]$ and sufficiently small $\|(\xi,\beta)\|$, so that the transverse system becomes
\begin{equation*}
    \dot{\xi} = \tilde{P}(\xi,\beta) + \tilde{R}(t,\xi,\beta),
\end{equation*}
where $\tilde{P}$ is the corresponding autonomous polynomial truncation, and $\tilde{R}$ is a smooth $lT$-periodic higher-order remainder. The $lT$-shift along orbits of the resulting truncated autonomous system
\begin{equation*}
    \dot{\xi} = \tilde{P}(\xi,\beta),
\end{equation*}
agrees, up to the finite order required for the stated predictors and after a smooth local coordinate transformation, with the $l$th iterate of the Poincaré map restricted to the center manifold; see \cite{Witte2013, Witte2014, DellaRossa2011}. The generic unfolding results for the full Poincaré map \cite[Chapter 3]{Kuznetsov2019} then establish the persistence, nature, and direction of the corresponding secondary codim 1
bifurcation curves in the full periodic normal form \eqref{eq:periodic normal form} near the codim 2 point, while the truncated transverse system determines their leading-order asymptotic predictors.

\subsection{Generalized period-doubling bifurcation} \label{subsec:GPDNF}
The critical cycle $\Gamma$ undergoes a \emph{generalized period-doubling} (GPD) bifurcation if $\Lambda_0 = \{\pm 1\}$, where both multipliers are simple, and the period-doubling bifurcation is degenerate. The corresponding $2$-dimensional center manifold $\mathcal{W}_\beta^c(\Gamma)$ can be parametrized locally near $\Gamma$ in $(\tau,\xi)$-coordinates, where $\tau \in [0,2T]$ and $\xi$ is a real coordinate on $\mathcal{W}_\beta^c(\Gamma)$ transverse to $\Gamma$. It follows from \cref{sec:appendixgenflip} that a periodic parameter-dependent normal form at the generic GPD bifurcation is given by
\begin{equation} \label{eq:genflip}
    \begin{dcases}
        \dot{\tau} = 1 + a_0(\beta) + a_1(\beta) \xi^2 + a_2(\beta)\xi^4 + \mathcal{O}(\xi^6), \\
        \dot{\xi} = \beta_1 \xi + \beta_2\xi^3 + {b}_1(\beta)\xi^5 + \mathcal{O}(\xi^7),
    \end{dcases}
\end{equation}
where the $\mathcal{O}$-terms are $2T$-periodic in $\tau$ and depend smoothly on $\beta$. We expand $a_i(\beta) = a_{i00} + a_{i10}\beta_1 + a_{i01} \beta_2 + \mathcal{O}(\|\beta\|^2)$ for $i\in\{0,1,2\}$ with $a_{000} = 0$, and $b_1(\beta) = b_{100} + b_{110}\beta_1 + b_{101} \beta_2 + \mathcal{O}(\|\beta\|^2)$. The GPD bifurcation, located at $\beta = 0$, is nondegenerate if $b_{100} \neq 0$. 

It is well-known \cite[Section 3.1.2]{Kuznetsov2019} that a nondegenerate secondary fold curve (LP2) of double-period cycles emanates from the GPD point. This curve corresponds to a nontrivial equilibrium at which the right-hand side of the second equation in \eqref{eq:genflip} has a double zero. Hence, we obtain the predictor
\begin{equation} \label{eq:GPDxibetaexp}
(\xi,\beta_1,\beta_2) = (\varepsilon, b_{100}\varepsilon^4 + \mathcal{O}(\varepsilon^6), -2b_{100}\varepsilon^2 + \mathcal{O}(\varepsilon^4)), \quad \varepsilon > 0.
\end{equation}
The primary PD curve (PD1) corresponds to the trivial equilibrium undergoing a pitchfork bifurcation, and thus we obtain the predictor
\begin{equation*}
    (\beta_1,\beta_2) = (0,\varepsilon), \quad \varepsilon \neq 0.
\end{equation*}

\subsection{Strong resonance 1:2 bifurcation} \label{subsec:R2NF}
The critical cycle $\Gamma$ undergoes a \emph{strong resonance 1:2} (R2) bifurcation if $\Lambda_0 = \{\pm 1\}$, where the trivial multiplier is simple and $-1$ is double nonsemisimple (algebraic multiplicity two and geometric multiplicity one). The corresponding $3$-dimensional center manifold $\mathcal{W}_\beta^c(\Gamma)$ can be parametrized locally near $\Gamma$ in $(\tau,\xi)$-coordinates, where $\tau \in [0,2T]$ and $\xi = (\xi_1,\xi_2) \in \mathbb{R}^2$ is a real coordinate on $\mathcal{W}_\beta^c(\Gamma)$ transverse to $\Gamma$. It follows from \cref{sec:appendixR2} that a periodic parameter-dependent normal form at the generic R2 bifurcation is given by
\begin{equation} \label{eq:resonance2}
    \begin{dcases}
        \dot{\tau} = 1 + a_0(\beta) + a_1(\beta)\xi_1^2 + \mathcal{O}(\|\xi\|^4), \\
        \dot{\xi}_1 = \xi_2 + a_0(\beta) \xi_2 + a_1(\beta) \xi_1^2 \xi_2 + \mathcal{O}(\|\xi\|^4), \\
        \dot{\xi}_2 = \beta_1\xi_1 + \beta_2\xi_2 + b_1(\beta)\xi_1^3 + b_2(\beta)\xi_1^2 \xi_2 + \mathcal{O}(\|\xi\|^4),
    \end{dcases}   
\end{equation}
where the $\mathcal{O}$-terms are $2T$-periodic in $\tau$ and depend smoothly on $\beta$. We expand $a_i(\beta) = a_{i00} + a_{i10}\beta_1 + a_{i01} \beta_2 + \mathcal{O}(\|\beta\|^2)$ for $i\in\{0,1\}$ with $a_{000} = 0$, and $b_j(\beta) = b_{j00} + b_{j10}\beta_1 + b_{j01} \beta_2 + \mathcal{O}(\|\beta\|^2)$ for $j \in \{1,2\}$. The R2 bifurcation, located at $\beta = 0$, is nondegenerate if $b_{100}b_{200} \neq 0$.

It is well-known \cite[Section 3.3.2]{Kuznetsov2019} that a nondegenerate secondary Neimark-Sacker curve, with opposite criticality to the primary NS curve, of double-period cycles emanates from the R2 point whenever $b_{100} < 0$. This NS curve (NS2) corresponds to a nontrivial equilibrium of the transverse system in \eqref{eq:resonance2} undergoing a Hopf bifurcation. This yields the predictor
\begin{equation} \label{eq:R2xibetaexp}
    (\xi_1,\xi_2, \beta_1,\beta_2) = \bigg( \sqrt{-\frac{1}{b_{100}}} \varepsilon^{1/2} + \mathcal{O}(\varepsilon^{3/2}),0,\varepsilon,\frac{b_{200}}{b_{100}}\varepsilon + \mathcal{O}(\varepsilon^2) \bigg), \quad \varepsilon > 0.
\end{equation}
The primary NS curve (NS1) corresponds to the trivial equilibrium undergoing a Hopf bifurcation, which yields the predictor
\begin{equation*}
    (\beta_1,\beta_2) = (\varepsilon,0), \quad\varepsilon < 0.
\end{equation*}
The remaining primary PD curve (PD1) corresponds to the trivial equilibrium undergoing a pitchfork bifurcation, which yields the predictor
\begin{equation*}
    (\beta_1,\beta_2) = (0,\varepsilon), \quad \varepsilon \neq 0.
\end{equation*}

\subsection{Strong resonance 1:4 bifurcation} \label{subsec:R4NF}
The critical cycle $\Gamma$ undergoes a \emph{strong resonance 1:4} (R4) bifurcation if $\Lambda_0 = \{1, \pm i \}$, where all critical multipliers are simple. The corresponding $3$-dimensional center manifold $\mathcal{W}_\beta^c(\Gamma)$ can be parametrized locally near $\Gamma$ in $(\tau,\xi)$-coordinates, where $\tau \in [0,4T]$ and $\xi$ is a complex coordinate on $\mathcal{W}_\beta^c(\Gamma)$ transverse to $\Gamma$. It follows from \cref{sec:appendixR4} that a periodic parameter-dependent normal form at the generic R4 bifurcation is given by
\begin{equation} \label{eq:R4NF}
    \begin{dcases}
        \dot{\tau} = 1+a_{0}(\beta) + a_{1}(\beta)|\xi|^2 + a_{2}(\beta) \xi^4 + \overline{a_2}(\beta) \bar{\xi}^4 + a_{3}(\beta)|\xi|^4 + \mathcal{O}(|\xi|^5), \\
        \dot{\xi} = (\beta_1+i \beta_2) \xi + b_1(\beta) \xi |\xi|^2 + b_2(\beta) \bar{\xi}^3 + \mathcal{O}(|\xi|^5),
    \end{dcases}
\end{equation}
where the $\mathcal{O}$-terms are $4T$-periodic in $\tau$ and depend smoothly on $\beta$. We expand $a_i(\beta) = a_{i00} + a_{i10}\beta_1 + a_{i01} \beta_2 + \mathcal{O}(\|\beta\|^2)$ for $i\in\{0,1,2,3\}$ with $a_{000} = 0$, and $b_j(\beta) = b_{j00} + b_{j10}\beta_1 + b_{j01} \beta_2 + \mathcal{O}(\|\beta\|^2)$ for $j \in \{1,2\}$. The R4 bifurcation, located at $\beta = 0$, is nondegenerate if $b_{100}b_{200} \neq 0$. The bifurcation diagram of the unfolding depends on the complex number $A(0)$, where $A(\beta) \coloneqq b_1(\beta)/|b_2(\beta)|$ for sufficiently small $\|\beta \|$. In particular, the primary NS curve (NS1) is supercritical if $\Re(A(0)) < 0$, and subcritical if $\Re(A(0)) > 0$. For a detailed analysis of the dynamics and bifurcation scenarios associated with this normal form, we refer to \cite{DellaRossa2011, Kuznetsov2023a, Kuznetsov2019, Krauskopf1994}.

In contrast to the previously described bifurcations, there are now two cases in which a secondary codim 1 cycle bifurcation curve emerges from the R4 point. To describe these different scenarios, consider the scaling $\xi = e^{i \arg (b_2(\beta))/4} z/|b_2(\beta)|^{1/2}$ for $z \in \mathbb{C}$, and write the rescaled system in polar coordinates $(\rho,\phi)$ using $z = \rho e^{i \phi}$ as
\begin{equation} \label{eq:R4polarNF}
    \begin{dcases}
    \dot{\rho} = \rho(\beta_1  + \Re(A(\beta)) \rho^2 + \rho^2 \cos (4\phi)) + \mathcal{O}(\rho^5), \\
    \dot{\phi} = \beta_2 + \Im(A(\beta)) \rho^2 - \rho^2 \sin(4\phi) + \mathcal{O}(\rho^4).
\end{dcases}
\end{equation}
It is convenient \cite[Section 3.3.4]{Kuznetsov2019} to introduce the scalars $a \coloneqq \Re(A(0))$ and $b \coloneqq \Im(A(0))$ together with the quantities $\Delta_1 \coloneqq a^2 + b^2 - 1$ and $\Delta_2 \coloneqq |b| - (1+a^2)/\sqrt{1-a^2}$ at the R4 point, provided that $a \in [0,1)$ in the definition of $\Delta_2$. The lengthy derivation of the following predictors closely parallels the corresponding analysis for iterated maps in \cite[Theorem 3.28]{Kuznetsov2019}, and is therefore omitted. Our formulation for $\phi$ in \eqref{eq:R4LP4} additionally remains well-defined when $b^2=1$, and preserves the correct quadrant through the use of $\operatorname{atan2}$ compared to \cite[Equation (3.57)]{Kuznetsov2019} derived for iterated maps.

1) If $\Delta_1 > 0$, then there are two nondegenerate secondary fold half-lines of quadruple-period cycles rooted at the R4 point. These fold curves (LP4$_\pm$) correspond to nontrivial equilibria of the second equation in \eqref{eq:R4NF}, or equivalently \eqref{eq:R4polarNF}, undergoing a fold bifurcation. This yields the predictors
\begin{align}
\begin{split} \label{eq:R4LP4}
     (\rho^2,\phi,\beta_1,\beta_2) &=  \bigg(\varepsilon,\frac{1}{4} \mbox{atan2} \big(b \pm a\sqrt{\Delta_1}, -a \pm b \sqrt{\Delta_1} \big) + \mathcal{O}(\varepsilon), \\
     &\frac{-a \Delta_1 \mp b \sqrt{\Delta_1}}{a^2 + b^2} \varepsilon + \mathcal{O}(\varepsilon^2), \frac{-b\Delta_1 \pm a \sqrt{\Delta_1}}{a^2 + b^2} \varepsilon + \mathcal{O}(\varepsilon^2)\bigg), \quad \varepsilon > 0.
\end{split}
\end{align}

2) If $\Delta_2 > 0$, then there is a secondary Neimark-Sacker curve of quadruple-period cycles rooted at the R4 point, which is subcritical if $a < 0$ and supercritical if $a > 0$. This NS curve (NS4) corresponds to a nontrivial equilibrium of the second equation in \eqref{eq:R4NF}, or equivalently \eqref{eq:R4polarNF}, undergoing a Hopf bifurcation. This yields the predictor
\begin{align}
\begin{split} \label{eq:R4NS4}
    (\rho^2,\phi,\beta_1,\beta_2) &= \bigg(\varepsilon, \frac{\text{sign}(b)}{4} \arccos(a) + \mathcal{O}(\varepsilon), \\
    &-2a \varepsilon + \mathcal{O}(\varepsilon^2),-\big(b- \text{sign}(b) \sqrt{1-a^2} \big) \varepsilon + \mathcal{O}(\varepsilon^2) \bigg), \quad \varepsilon > 0.
\end{split}
\end{align}
When $a=0$, the leading-order transverse system along the predicted NS4 curve is Hamiltonian, so higher-order terms are required to determine its nondegeneracy and criticality, although the predictor \eqref{eq:R4NS4} remains valid. If we replace $\text{sign}(b)$ with $-\text{sign}(b)$ in \eqref{eq:R4NS4}, we obtain a predictor for the hyperbolic neutral quadruple-period saddle cycle. The primary NS curve (NS1) corresponds to the trivial equilibrium undergoing a Hopf bifurcation, which yields the predictor
\begin{equation*}
    (\beta_1,\beta_2) = (0,\varepsilon), \quad \varepsilon \neq 0.
\end{equation*}

\subsection{Fold-flip bifurcation} \label{sec:LPPDNF}
The critical cycle $\Gamma$ undergoes a \emph{fold-flip} (LPPD) bifurcation if $\Lambda_0 = \{\pm1\}$, where the trivial multiplier is double nonsemisimple and $-1$ is simple. The corresponding $3$-dimensional center manifold $\mathcal{W}_\beta^c(\Gamma)$ can be parametrized locally near $\Gamma$ in $(\tau,\xi)$-coordinates, where $\tau \in [0,2T]$ and $\xi=(\xi_1,\xi_2) \in \mathbb{R}^2$ is a real coordinate on $\mathcal{W}_\beta^c(\Gamma)$ transverse to $\Gamma$. It follows from the computations performed in \cref{sec:appendixfoldflip} that a periodic parameter-dependent normal form at the generic LPPD bifurcation is given by
\begin{equation} \label{eq:LPPDNF}
    \begin{dcases}
        \dot{\tau} = 1 + a_{00}(\beta) + (a_{10}(\beta)-1)\xi_1 + a_{20}(\beta)\xi_1^2 + a_{02}(\beta)\xi_2^2 + \mathcal{O}(\|\xi\|^3), \\
        \dot{\xi}_1 = \beta_1 + \beta_2\xi_1 + {b}_{20}(\beta)\xi_1^2 + {b}_{02}(\beta)\xi_2^2 + {b}_{30}(\beta) \xi_1^3 + {b}_{12}(\beta) \xi_1\xi_2^2 + \mathcal{O}(\|\xi\|^4), \\
        \dot{\xi}_2 = {c}_{11}(\beta)\xi_1\xi_2 + {c}_{21}(\beta)\xi_1^2\xi_2 + {c}_{03}(\beta) \xi_2^3 + \mathcal{O}(\|\xi\|^4), \\
    \end{dcases}
\end{equation}
where the $\mathcal{O}$-terms are $2T$-periodic in $\tau$ and depend smoothly on $\beta$. We expand $a_{\mu}(\beta) = a_{\mu00} + a_{\mu10} \beta_1 + a_{\mu01} \beta_2 + \mathcal{O}(\|\beta\|^2)$ for $\mu \in \{00,10,20,02\}$ with $a_{0000} = a_{1000} = 0$, $b_{\nu}(\beta) = b_{\nu00} + b_{\nu10} \beta_1 + b_{\nu01} \beta_2 + \mathcal{O}(\|\beta\|^2)$ for $\nu \in \{20,02,30,12\}$, and $c_{\upsilon}(\beta) = c_{\upsilon00} + c_{\upsilon10}\beta_1 + c_{\upsilon01}\beta_2 + \mathcal{O}(\|\beta\|^2)$ for $\upsilon \in \{11,21,03\}$. The LPPD bifurcation, located at $\beta = 0$, is nondegenerate if $b_{2000}b_{0200}c_{1100} \neq 0$.

It is well-known \cite[Section 3.4.1]{Kuznetsov2019} that a nondegenerate secondary Neimark-Sacker curve (NS2) of double-period cycles emanates from the LPPD point if $b_{0200}c_{1100} < 0$ and $C_{\text{NS2}} \neq 0$, where
\begin{equation*}
    C_{\text{NS2}} \coloneqq -2b_{2000}^2c_{0300} - 3b_{0200}b_{3000}c_{1100} + b_{2000}\big(b_{1200}c_{1100} + 2c_{0300}c_{1100} + 2b_{0200}c_{2100}\big).
\end{equation*}
This NS curve corresponds to a nontrivial equilibrium of the transverse system in \eqref{eq:LPPDNF} undergoing a Hopf bifurcation. The first Lyapunov coefficient can be computed using the invariant expression of \cite[Equation (5.34)]{Kuznetsov2023a} and has the sign of $C_{\text{NS2}}$. Hence, NS2 is supercritical if $C_{\text{NS2}} < 0$ and subcritical if $C_{\text{NS2}} > 0$. The Hopf bifurcation yields the predictor
\begin{align} \label{eq:LPPDNSpred}
\begin{split}
    (\xi_1,\xi_2,\beta_1,\beta_2) = \bigg( &-\frac{c_{0300}}{c_{1100}} \varepsilon^2 + \mathcal{O}(\varepsilon^4), \varepsilon, -b_{0200} \varepsilon^2 + \mathcal{O}(\varepsilon^4),  \\
    &\bigg(2 c_{0300} \bigg[ \frac{b_{2000}}{c_{1100}} - 1\bigg]-b_{1200} \bigg) \varepsilon^2 + \mathcal{O}(\varepsilon^4) \bigg), \quad \varepsilon > 0.
\end{split}
\end{align}
The primary LPC curve (LP1) corresponds to a nontrivial equilibrium undergoing a fold bifurcation ($b_{2000} \neq 0$), which yields the predictor
\begin{equation*}
   (\xi_1,\xi_2,\beta_1,\beta_2)= (\varepsilon,0,b_{2000}\varepsilon^2 + \mathcal{O}(\varepsilon^3),-2b_{2000} \varepsilon + \mathcal{O}(\varepsilon^2)), \quad \varepsilon \neq 0.
\end{equation*}
The remaining primary PD curve (PD1) corresponds to the trivial equilibrium undergoing a pitchfork bifurcation ($b_{0200} \neq 0$), which yields the predictor
\begin{equation*}
    (\beta_1,\beta_2)= (0,\varepsilon), \quad \varepsilon \neq 0.
\end{equation*}

\subsection{Flip-Neimark-Sacker bifurcation} \label{subsec:PDNSNF}
The critical cycle $\Gamma$ undergoes a \emph{flip-Neimark-Sacker} (PDNS) bifurcation if $\Lambda_0 = \{\pm1, e^{ \pm i \omega_0 T} \}$, where all multipliers on the unit circle are simple and do not satisfy any strong resonance conditions, that is, $e^{iq \omega_0 T} \neq 1$ for all $q \in \{1,2,3,4,6\}$. The additional condition for $q=6$ excludes the third-order resonance associated with the
flip multiplier; see \cite[Section 3.5.1]{Kuznetsov2019}. The corresponding $4$-dimensional center manifold $\mathcal{W}_\beta^c(\Gamma)$ can be parametrized locally near $\Gamma$ in $(\tau,\xi)$-coordinates, where $\tau \in [0,2T]$ and $\xi=(\xi_1,\xi_2) \in \mathbb{R} \times \mathbb{C}$ is a coordinate on $\mathcal{W}_\beta^c(\Gamma)$ transverse to $\Gamma$. It follows from \cref{sec:appendixflipNS} that a periodic parameter-dependent normal form at the generic PDNS bifurcation is given by
\begin{equation} \label{eq:PDNSNF}
    \begin{dcases}
        \dot{\tau} = 1+a_{000}(\beta) + a_{200}(\beta)\xi_1^2 + a_{011}(\beta)|\xi_2|^2 + \mathcal{O}(\|\xi\|^4), \\
        \dot{\xi}_1 = \beta_1 \xi_1 + b_{300}(\beta)\xi_1^3 + b_{111}(\beta) \xi_1 |\xi_2|^2 + \mathcal{O}(\|\xi\|^4), \\
        \dot{\xi}_2 = (\beta_2 +i\omega(\beta))\xi_2 + c_{210}(\beta)\xi_1^2 \xi_2 + c_{021}(\beta) \xi_2 |\xi_2|^2 + \mathcal{O}(\|\xi\|^4), \\
    \end{dcases}
\end{equation}
where the $\mathcal{O}$-terms are $2T$-periodic in $\tau$ and depend smoothly on $\beta$. We expand $a_{\mu}(\beta) = a_{\mu00} + a_{\mu10} \beta_1 + a_{\mu01} \beta_2 + \mathcal{O}(\|\beta\|^2)$ for $\mu \in \{000,200,011\}$ with $a_{00000} = 0$, $b_{\nu}(\beta) = b_{\nu00} + b_{\nu10} \beta_1 + b_{\nu01} \beta_2 + \mathcal{O}(\|\beta\|^2)$ for $\nu \in \{300,111\}$, $c_{\upsilon}(\beta) = c_{\upsilon00} + c_{\upsilon10}\beta_1 + c_{\upsilon01}\beta_2 + \mathcal{O}(\|\beta\|^2)$ for $\upsilon \in \{210,021\}$, and $\omega(\beta) = \omega_0 + \omega_{10} \beta_1 + \omega_{01} \beta_2 + \mathcal{O}(\|\beta\|^2)$. The PDNS bifurcation, located at $\beta = 0$, is nondegenerate if $b_{30000}b_{11100} \Re (c_{21000}) \Re (c_{02100}) \neq 0$.

It is well-known \cite[Section 3.5.1]{Kuznetsov2019} that a nondegenerate secondary Neimark-Sacker curve (NS2) of double-period cycles emanates from the PDNS point if $C_{\text{NS2}} \neq 0$, where
\begin{equation*}
    C_{\text{NS2}} \coloneqq \Re(c_{02100}) - \frac{b_{11100}}{b_{30000}}\Re(c_{21000}).
\end{equation*}
This NS curve corresponds to a nontrivial equilibrium lying on the $\xi_1$-axis of the transverse system in \eqref{eq:PDNSNF} undergoing a Hopf bifurcation. The first Lyapunov coefficient of this system can be computed using the invariant expression of \cite[Equation (5.34)]{Kuznetsov2023a} and has the sign of $C_{\text{NS2}}$. Hence, NS2 is supercritical if $C_{\text{NS2}} < 0$ and subcritical if $C_{\text{NS2}} > 0$. The Hopf bifurcation yields the predictor
\begin{equation} \label{eq:PDNSNSpred}
    (\xi_1,\xi_2,\beta_1,\beta_2) = (\varepsilon^{1/2} + \mathcal{O}(\varepsilon^{3/2}),0,-b_{30000}\varepsilon + \mathcal{O}(\varepsilon^2),-\Re(c_{21000})\varepsilon + \mathcal{O}(\varepsilon^2)), \quad \varepsilon > 0.
\end{equation}
It is worth mentioning that the associated amplitude system also possesses a mixed-mode equilibrium for which $\xi_1 \neq 0$ and $|\xi_2| \neq 0$. A Hopf bifurcation of this mixed-mode equilibrium corresponds to a torus bifurcation in the full transverse system, rather than to an additional secondary Neimark-Sacker bifurcation of higher-period cycles. The analysis of this torus bifurcation requires fifth-order normal form coefficients; see \cite[Section 2.2.2]{Witte2014}. The primary NS curve (NS1) corresponds to the trivial equilibrium undergoing a Hopf bifurcation, which yields the predictor
\begin{equation*}
    (\beta_1,\beta_2) = (\varepsilon,0), \quad \varepsilon \neq 0.
\end{equation*}
The remaining primary PD curve (PD1) corresponds to the trivial equilibrium undergoing a pitchfork bifurcation, which yields the predictor
\begin{equation*}
    (\beta_1,\beta_2) = (0,\varepsilon), \quad \varepsilon \neq 0.
\end{equation*}

\section{Periodic normalization on the center manifold} \label{sec:normalization}
Suppose that there are $n_0 + 1$ critical multipliers (counted with algebraic multiplicity) on the unit circle. We can assume that a parameterization of the $(n_0 +1)$-dimensional center manifold $\mathcal{W}_{\alpha}^c(\Gamma)$ has been selected so that the restriction of \eqref{eq:ODE} to this manifold has one of the periodic parameter-dependent normal forms from \Cref{sec:normal forms codim 2}. Additionally, suppose that an (approximate) formula is available for an emanating codim 1 cycle bifurcation curve that is rooted at a codim 2 cycle bifurcation point. To transfer this curve from the normal form $\beta$-coordinates to the original parameters $\alpha$ of \eqref{eq:ODE}, we seek a locally defined $C^k$-smooth parameter transformation $K:\mathbb R^2\to\mathbb R^2$ of the form $\alpha=K(\beta)$ satisfying $K(0)=0$. For each bifurcation discussed in \cref{sec:normal forms codim 2}, the transversality condition will be shown to be equivalent to the invertibility of $DK(0)$. Hence, under this condition, the inverse function theorem implies that $K$ defines a local $C^k$-diffeomorphism near the origin. In what follows, we assume that $k$ is sufficiently large for all derivatives required by the corresponding normal form calculations to exist.

Let $\{\varphi_0(\tau),\dots,\varphi_{n_0}(\tau) \}$ be an $lT$-periodic basis of $X_0(\tau)$ for some $l \in \{1,2,4\}$. Recall from the normal form theorems (\cref{sec:periodic CM NF}) that there exists a locally defined $C^k$-smooth parametrization $\mathcal{H}: \mathbb{R} \times \mathbb{R}^{n_0} \times \mathbb{R}^2 \to \mathbb{R}^n$ of $\mathcal{W}_\alpha^c(\Gamma)$ in $(\tau,\xi)$-coordinates such that any solution $x : I \subseteq \mathbb{R} \to \mathbb{R}^n$ of \eqref{eq:ODE} on $\mathcal{W}_\alpha^c(\Gamma)$ can be written, in terms of the normal form $\beta$-coordinates, as
\begin{equation} \label{eq:x=H}
    x(t) = \mathcal{H}(\tau(t),\xi(t),\beta), \quad \forall t \in I.
\end{equation}
In particular, the map $\mathcal{H}$ has locally in $(\tau,\xi)$-coordinates the representation
\begin{equation*}
    \mathcal{H}(\tau,\xi,\beta) = \gamma(\tau) + \sum_{i=1}^{n_0} \xi_i \varphi_i(\tau) + H(\tau,\xi,\beta),
\end{equation*}
where $H$ is $C^k$-smooth and satisfies $H(\cdot,0,0) = D_\xi H(\cdot,0,0) = 0$. Substituting \eqref{eq:x=H} into \eqref{eq:ODE} produces the \emph{homological equation}
\begin{equation} \label{eq:HOM} \tag{HOM}
    D_\tau \mathcal{H}(\tau,\xi,\beta) \dot{\tau} + D_\xi \mathcal{H}(\tau,\xi,\beta) \dot{\xi} = f(\mathcal{H}(\tau,\xi,\beta),K(\beta)),
\end{equation}
where $\dot{\tau}$ and $\dot{\xi}$ are given by the right-hand side of the periodic parameter-dependent normal form \eqref{eq:periodic normal form}. The unknowns in \eqref{eq:HOM} are $H$ and $K$, and the coefficients of the polynomials $\hat{p}$ and $\hat{P}$ from \eqref{eq:periodic normal form}. The Taylor coefficients of these maps are determined up to a certain (finite) order of interest, depending on the type of bifurcation. The homological equation provides a recursive procedure for determining these coefficients. To derive our predictors, we will expand these maps as follows. First, we retain only those terms required for subsequent normal form calculations:
\begin{align*}
    f(\gamma(\tau) + y(\tau),\alpha) &= f(\gamma(\tau),0) + A(\tau)y(\tau) + J_1(\tau) \alpha 
    +\frac{1}{2}B(\tau;y(\tau),y(\tau)) + A_1(\tau;y(\tau),\alpha) \\
    &+ \frac{1}{6}C(\tau;y(\tau),y(\tau),y(\tau)) + \frac{1}{2}B_1(\tau;y(\tau),y(\tau),\alpha) \\
    &+ \frac{1}{24} D(\tau;y(\tau),y(\tau),y(\tau),y(\tau)) + \frac{1}{6} C_1(\tau;y(\tau),y(\tau),y(\tau),\alpha) \\
    &+\frac{1}{120}E(\tau;y(\tau),y(\tau),y(\tau),y(\tau),y(\tau)) + \dots,
\end{align*}
where the omitted terms include all terms that are at least quadratic in $\alpha$, as well as higher-order terms in $y$. Here, $A, B, C, D, E, A_1, B_1, C_1$, and $J_1$ are the standard (multi)linear forms. For example,
\begin{equation*}
    B(\tau;y(\tau),y(\tau)) = D_1^2f(\gamma(\tau),0)(y(\tau),y(\tau)), \quad B_1(\tau;y(\tau),y(\tau),\alpha) = D_1^2D_2f(\gamma(\tau),0)(y(\tau),y(\tau),\alpha).
\end{equation*}
For simplicity of notation, we will denote the operator $\tau \mapsto B(\tau;y(\tau),y(\tau))$ simply as $B(y,y)$ and $(\tau,\alpha) \mapsto A_1(\tau;y(\tau),\alpha)$ as $A_1(y,\alpha)$. This notation will also be used for all other standard multilinear forms. These forms are $\mathbb{R}^n$-valued on real arguments, while their complex multilinear extensions are used whenever one or more arguments are complex. Second, we expand the maps $H$ and $K$ as
\begin{align}
\begin{split} \label{eq:alphaKbeta}
    H(\tau,\xi,\beta) &= H_{010}(\tau) \beta_1 + H_{001}(\tau)\beta_2 +  \sum_{2 \leq |\nu| + |\mu| \leq k} \frac{1}{\nu! \mu!}H_{\nu \mu}(\tau) \xi^\nu \beta^\mu + o(\|(\xi,\beta)\|^{k}),  \\
    K(\beta) &= K_{10} \beta_1 + K_{01} \beta_2 + \mathcal{O}(\| \beta \|^{2}),
\end{split}
\end{align}
where the maps $H_{\nu \mu}$ are $lT$-periodic for $l \in \{1,2,4\}$, depending on the type of bifurcation, and $\nu \in \mathbb{N}_0^{n_0}$ and $\mu \in \mathbb{N}_0^2$. Since the maps $\hat{p}$ and $\hat{P}$ from the periodic normal form are also present in \eqref{eq:HOM}, we will expand these as well via the same logic as described before. 

Substituting these expansions into \eqref{eq:HOM}, collecting coefficients of the terms $\xi^\nu \beta^\mu$ from lower to higher order, we obtain periodic linear operator equations for the unknown coefficients of the polynomials $\hat{p}$ and $\hat{P}$, and the coefficients $H_{\nu \mu}$ and $K_\mu$. The normal form coefficients and the coefficients of $K$ are selected so that the resulting linear equations for $H_{\nu\mu}$ satisfy the corresponding Fredholm solvability conditions, as required by the invariance equation. These periodic linear operator equations are of the form
\begin{equation} \label{eq:solvability}
(z I - \mathcal{A})v = w,
\end{equation}
where $z \in \mathbb{C}$ and $w \in C_T(\mathbb{R},\mathbb{C}^{n})$ are given and $v \in C_T^1(\mathbb{R},\mathbb{C}^{n})$ is the unknown. We discuss here only the solvability of $T$-periodic linear operator equations, as the solvability of $T$-antiperiodic and so-called $(T,\pm i)$-periodic linear operator equations is treated analogously; see \cref{remark:Tzperiodic} for further details. When $z$ is not a Floquet exponent, recall from \eqref{eq:spectrumA} that \eqref{eq:solvability} has a unique solution $v$. On the other hand, when $z = \sigma$ is a Floquet exponent, then \eqref{eq:solvability} need not have a solution. To find a solution, we invoke a Fredholm alternative suited for periodic linear operator equations of the form \eqref{eq:solvability}. Before we can state and prove this result, we need some preparation. First, let us introduce the \emph{pairing} as the complex sesquilinear map $\langle \cdot, \cdot \rangle_T : C_T(\mathbb{R},\mathbb{C}^{n \star}) \times C_T(\mathbb{R},\mathbb{C}^{n}) \to \mathbb{C}$ defined by
\begin{equation} \label{eq:pairing}
    \langle p,q \rangle_T \coloneqq \int_{0}^T \overline{p(\tau)} q(\tau) \,\mathrm{d} \tau.
\end{equation}
Second, consider the closed linear operator $\mathcal{A}^\star : \mathcal{D}(\mathcal{A}^\star) \subseteq C_T(\mathbb{R},\mathbb{C}^{n\star}) \to C_T(\mathbb{R},\mathbb{C}^{n\star})$ defined by
\begin{equation*}
    \mathcal{D}(\mathcal{A}^\star) \coloneqq C_T^1(\mathbb{R},\mathbb{C}^{n\star}), \quad (\mathcal{A}^\star\varphi^\star)(\tau) \coloneqq \varphi^\star(\tau)A(\tau) + \dot{\varphi}^\star(\tau),
\end{equation*}
and recall from \cite[Remark 7]{Article2} that $\mathcal{A}^\star$ is the adjoint of $\mathcal{A}$ with respect to the nondegenerate pairing $\langle \cdot,\cdot \rangle_T$, where $\mathbb{C}^{n\star}$ denotes the dual of $\mathbb{C}^n$, represented by complex row vectors. Recalling \cite[Theorem 14]{Article2}, we know that there exists an $lT$-periodic $C^{k+1}$-smooth dual basis $\{\varphi_{m_\lambda-1}^\star(\tau),\dots,\varphi_0^\star(\tau) \}$ of the adjoint (generalized) eigenspace $E_{\lambda}^\star(\tau) \subseteq \mathbb{C}^{n \star}$ (at time $\tau \in \mathbb{R}$) for some $l \in \{1,2,4\}$ that satisfies, similar to \eqref{eq:ODEeig}, the periodic linear operator equation(s)
\begin{equation*}
    (\mathcal{A}^\star - \overline{\sigma} I) \varphi_i^\star = 
    \begin{cases}
    0, \quad &i = m_\lambda - 1,\\
    \varphi_{i+1}^\star, \quad &i=m_{\lambda}-2,\dots,0.
    \end{cases}
\end{equation*}
We choose the dual basis biorthogonal to the primal basis, that is $ \langle\varphi_i^\star,\varphi_j\rangle_T=\delta_{ij}$, where $\varphi_i^\star$ and $\varphi_j$ are the (adjoint) (generalized) eigenfunctions corresponding to $\overline{\sigma}$ and $\sigma$, respectively. The diagonal pairings required for this normalization are nonzero by \cite[Corollary 23]{Article2}. In this terminology, the Fredholm alternative for periodic linear operator equations of the form \eqref{eq:solvability} is established in \cite{Article3, Kuznetsov2005}, leading to the following result. 
\begin{proposition}[Fredholm solvability condition] \label{prop:FSC}
Suppose that $z = \sigma$ is a Floquet exponent. Then, there exists a solution $v$ of \eqref{eq:solvability} if and only if
\begin{equation} \label{eq:FSC} \tag{FSC}
    \langle \varphi^\star,w \rangle_T = 0, \quad \forall \varphi^\star \in \mathcal{N}(\overline{\sigma} I - \mathcal{A}^\star).
\end{equation}
\end{proposition}
If $z = \sigma$ is a Floquet exponent and \eqref{eq:solvability} is consistent ($w \in \mathcal{R}(\sigma I - \mathcal{A})$), then any solution that does exist is not unique since we may add an arbitrary linear combination of eigenfunctions to it. To select a particular solution systematically and conveniently, we employ the \emph{bordered operator inverse} of \eqref{eq:solvability}. For the case that $\sigma$ is a simple Floquet exponent, it assigns a unique solution $v$ to the extended linear system
\begin{equation} \label{eq:borderdinv}
    (\sigma I - \mathcal{A})v = w, \quad \langle \varphi^\star,v \rangle_T = 0,
\end{equation}
where $\varphi^\star$ is an adjoint eigenfunction satisfying $\mathcal{A}^\star \varphi^\star = \overline{\sigma} \varphi^\star$. To determine $v$ explicitly, note that any solution to the first equation in \eqref{eq:borderdinv} is of the form $v = v_0 + c \varphi$ for a particular solution $v_0$ and any constant $c \in \mathbb{C}$, where $\varphi$ is an eigenfunction satisfying $\mathcal{A} \varphi = \sigma \varphi$ and $\langle \varphi^\star,\varphi\rangle_T = 1$. Applying the constraint arising from the second equality in \eqref{eq:borderdinv} uniquely determines $v$ as $c = - \langle \varphi^\star,v_0\rangle_T$. To extend this mapping to arbitrary right-hand sides $w \in C_T(\mathbb{R},\mathbb{C}^n)$ rather than restricting it to $w \in \mathcal{R}(\sigma I - \mathcal{A})$, we augment the operator to a bordered $2\times2$ block operator system:
\begin{equation} \label{eq:bordered_system}
    \begin{pmatrix} \sigma I - \mathcal{A} & \varphi \\ \langle \varphi^\star, \cdot \rangle_T & 0 \end{pmatrix}
    \begin{pmatrix}
        v \\ 
        s
    \end{pmatrix}
    =
    \begin{pmatrix}
        w \\ 0
    \end{pmatrix},
\end{equation}
where $(v,s) \in C_T^1(\mathbb{R},\mathbb{C}^n) \times \mathbb{C}$ is the unknown. In fact, \eqref{eq:bordered_system} implicitly projects $w$ onto the range $\mathcal{R}(\sigma I - \mathcal{A})$ along $\operatorname{span}\{\varphi\}$ via $w\mapsto w-s\varphi$, ensuring that $(\sigma I - \mathcal{A})v = w - s \varphi$ is always solvable for $v$. In particular, applying \eqref{eq:FSC} to this equation yields $s = \langle \varphi^\star, w\rangle_T$. Therefore, $s$ explicitly quantifies the solvability residual, as it vanishes whenever $w \in \mathcal{R}(\sigma I - \mathcal{A})$ due to \eqref{eq:FSC}. Throughout the remainder of this text, we let $\mathcal{A}_\sigma : C_T^1(\mathbb{R},\mathbb{C}^n) \times \mathbb{C} \to C_T(\mathbb{R},\mathbb{C}^n) \times \mathbb{C}$ denote the block operator appearing on the left-hand side in \eqref{eq:bordered_system}. It is proven in \cref{prop:Asigma} from \cref{appendix:Asigma} that the linear operator $\mathcal{A}_\sigma$ has bounded inverse $\mathcal{A}_\sigma^{-1} : C_T(\mathbb{R},\mathbb{C}^n) \times \mathbb{C} \to C_T^1(\mathbb{R},\mathbb{C}^n) \times \mathbb{C}$. The bounded linear operator $\mathcal{A}_\sigma^{\inv}: C_T(\mathbb{R},\mathbb{C}^n) \to C_T^1(\mathbb{R},\mathbb{C}^n)$, called the \emph{(extended) bordered operator inverse} of \eqref{eq:bordered_system}, denotes the projection onto the first component of the solution to \eqref{eq:bordered_system}, meaning that $\mathcal{A}_\sigma^{\inv} w \coloneqq \pi_1 ( \mathcal{A}_\sigma^{-1} (w, 0)) = v$. For multiple nonsemisimple Floquet exponents, for example in the R2 bifurcation (\cref{subsec:R2}), the bordering must be modified using the corresponding generalized primal and adjoint eigenfunctions; these extended bordered systems will be introduced when needed.

\begin{remark} \label{remark:Tzperiodic}
For $\nu \in \mathbb{C}$, we say that a function $f : \mathbb{R} \to \mathbb{C}^n$ is \emph{$(T,\nu)$-periodic} if $f(t+T) = \nu f(t)$ for all $t \in \mathbb{R}$. If $\nu \in \mathbb{R}$, then this definition remains valid with the codomain $\mathbb{C}^n$ replaced by $\mathbb{R}^n$. In particular, $(T,1)$-periodicity coincides with ordinary $T$-periodicity, while $(T,-1)$-periodicity corresponds to $T$-antiperiodicity. For $\nu \in S^1 \coloneqq \{ z \in \mathbb{C} : |z| = 1\}$, we denote by $C_T^l(\mathbb{R}, \mathbb{C}^n)_\nu$ the Banach space of all $(T,\nu)$-periodic $C^l$-smooth functions $f : \mathbb{R} \to \mathbb{C}^n$, equipped with the $C^l$-norm. Moreover, we have $C_T^l(\mathbb{R},\mathbb{R}^n)_1 = C_T^l(\mathbb{R},\mathbb{R}^n)$ and $C_T^l(\mathbb{R},\mathbb{R}^n)_{-1} = C_{\flipT}^l(\mathbb{R},\mathbb{R}^n)$. The results presented in this section extend analogously to \(C_T(\mathbb{R}, \mathbb{C}^n)_\nu\) for any \(\nu \in S^1\). Indeed, for $\nu \in S^1$, the primal and adjoint functions satisfy the same $(T,\nu)$-periodic boundary conditions, ensuring that the boundary term arising from integration by parts vanishes. To avoid unnecessary notation, this dependence on \(\nu\) will be left implicit whenever it is clear from the context.

Moreover, we will frequently use the convention that $\langle u,u \rangle_T$ should be interpreted as $\langle u^\mathrm{T},u\rangle_T$, where the \emph{transpose} $u^\mathrm{T}$ of $u \in C_T(\mathbb{R},\mathbb{C}^n)_\nu$ is defined by $u^\mathrm{T}(t) \coloneqq [u(t)]^\mathrm{T}$ for all $t \in \mathbb{R}$. \hfill $\lozenge$
\end{remark}

\subsection{Generalized period-doubling bifurcation}
Since the critical multipliers at the generalized period-doubling bifurcation are simple, there exist $T$-antiperiodic (adjoint) eigenfunctions $\varphi$ and $\varphi^\star$ satisfying
\begin{equation*}
    \mathcal{A}\varphi = 0, \quad \mathcal{A}^\star \varphi^\star = 0, \quad \langle \varphi, \varphi \rangle_T = 1, \quad \langle \varphi^\star, \varphi \rangle_T = 1.
\end{equation*}
The 2-dimensional center manifold $\mathcal{W}_\beta^c(\Gamma)$ can be parametrized locally by $(\tau,\xi) \in \mathbb{R} \times \mathbb{R}$ as
\begin{equation*}
    \mathcal{H}(\tau,\xi,\beta) = \gamma(\tau) + \xi \varphi(\tau) + H(\tau,\xi,\beta),
\end{equation*}
where $H$ is $2T$-periodic in the first component and admits formally the expansion
\begin{equation} \label{eq:GPDHexp}
    H(\tau,\xi,\beta) = H_{010}(\tau) \beta_1 + H_{001}(\tau) \beta_2 + \sum_{j + | \mu | \geq 2} \frac{1}{j! \mu!}H_{j \mu}(\tau)\xi^j \beta^\mu,
\end{equation}
where $H_{j\mu}$ is $T$-periodic when $j$ is even and $T$-antiperiodic when $j$ is odd.

\subsubsection{GPD critical coefficients}
We start by rederiving the critical normal form coefficients from \cite[Section 3.1.2]{Witte2013} for the sake of readability and to ensure consistency of notation. Collecting the $\xi^2$-terms in \eqref{eq:HOM} yields the singular equation
\begin{equation*}
    -\mathcal{A}H_{200} = B(\varphi,\varphi) - 2a_{100}\dot{\gamma},
\end{equation*}
since $\dot{\gamma}$ is in the kernel of $\mathcal{A}$ defined on $C_T^1(\mathbb{R},\mathbb{R}^n)$. The \eqref{eq:FSC} requires that
\begin{equation*}
    a_{100} = \frac{1}{2} \langle \psi^\star,B(\varphi,\varphi) \rangle_T,
\end{equation*}
where $\psi^\star \in C_T^1(\mathbb{R},\mathbb{R}^{n \star})$ is an adjoint eigenfunction satisfying $\mathcal{A}^\star \psi^\star = 0$ and $\langle \psi^\star, \dot{\gamma} \rangle_T = 1$. Hence, $H_{200}$ can be determined by an application of the bordered operator inverse $\mathcal{A}_0^{\inv}$. Collecting the $\xi^3$-terms, we obtain the singular equation
\begin{equation*}
    -\mathcal{A} H_{300} = C(\varphi,\varphi,\varphi) + 3B(H_{200},\varphi) -6a_{100}\dot{\varphi}
\end{equation*}
as $\varphi$ is in the kernel of $\mathcal{A}$ defined on $C_{\flipT}^1(\mathbb{R},\mathbb{R}^n)$, which can be solved by applying the bordered operator inverse $\mathcal{A}_{0}^{\inv}$. Collecting the $\xi^4$-terms, we obtain the singular equation
\begin{equation*}
    -\mathcal{A}H_{400} = D(\varphi,\varphi,\varphi,\varphi) + 6 C(H_{200},\varphi,\varphi) + 4 B(H_{300},\varphi) + 3 B(H_{200},H_{200}) - 12 a_{100} \dot{H}_{200} - 24 a_{200} \dot{\gamma},
\end{equation*}
since $\dot{\gamma}$ is in the kernel of $\mathcal{A}$ defined on $C_T^1(\mathbb{R},\mathbb{R}^n)$. Applying \eqref{eq:FSC} yields
\begin{equation*}
    a_{200} = \frac{1}{24} \langle \psi^\star, D(\varphi,\varphi,\varphi,\varphi) + 6 C(H_{200},\varphi,\varphi) + 4 B(H_{300},\varphi) + 3 B(H_{200},H_{200}) - 12 a_{100} \dot{H}_{200}\rangle_T,
\end{equation*}
and so $H_{400}$ can be found by applying the bordered operator inverse $\mathcal{A}_0^{\inv}$. Finally, collecting the $\xi^5$-terms produces a singular equation. Applying \eqref{eq:FSC} then gives
\begin{align*}
    b_{100} &= \frac{1}{120} \langle \varphi^\star,E(\varphi,\varphi,\varphi,\varphi,\varphi) + 10D(H_{200},\varphi,\varphi,\varphi) + 10 C(H_{300},\varphi,\varphi) + 15 C(H_{200},H_{200},\varphi) \\
    &+ 5 B(H_{400},\varphi) + 10 B(H_{200},H_{300}) - 20 a_{100} \dot{H}_{300} - 120 a_{200} \dot{\varphi}\rangle_T,
\end{align*}
and thus the degeneracy of the GPD bifurcation can be determined.

\subsubsection{GPD parameter-related coefficients} \label{subsub:GPDparameter}
Next, we compute the parameter-related coefficients required for a linear approximation of the parameter transformation $K$. For the GPD bifurcation, working directly in $\alpha$-coordinates within the homological setup is significantly more efficient. Indeed, because $\beta_2$ enters the normal form \eqref{eq:genflip} at cubic order $\mathcal{O}(\xi^3)$ rather than at linear order $\mathcal{O}(\xi)$, unlike the other four bifurcations considered here, computing $K_{10}$ and $K_{01}$ in $\beta$-coordinates requires solving \eqref{eq:HOM} up to order $\mathcal{O}(\xi^3 \beta_2)$. In $\beta$-coordinates, the contribution of $\beta_2$ cannot be isolated at order $\mathcal{O}(\xi\beta)$, since its defining term ($\xi^3\beta_2$) has simply not yet appeared. Consequently, unresolved terms must be carried through up to order $\mathcal{O}(\xi^3\beta)$ before the system can be solved. By contrast, working in $\alpha$-coordinates bypasses these issues, as the linear part of the normal form coefficients $\gamma_1(\alpha)$ and $\gamma_2(\alpha)$ from \eqref{eq:GPDalpha} can be determined independently through an application of \eqref{eq:FSC} at orders $\mathcal{O}(\xi\alpha)$ and $\mathcal{O}(\xi^3\alpha)$, respectively. We therefore recall from \cref{sec:appendixgenflip} that the periodic parameter-dependent normal form expressed in $\alpha$-coordinates is given by
\begin{equation} \label{eq:GPDalpha}
    \begin{dcases}
        \dot{\tau} = 1 + a_0(\alpha) + a_1(\alpha) \xi^2 + a_2(\alpha)\xi^4 + \mathcal{O}(\xi^6), \\
        \dot{\xi} = \gamma_{1}(\alpha) \xi + \gamma_2(\alpha)\xi^3 + {b}_1(\alpha)\xi^5 + \mathcal{O}(\xi^7),
    \end{dcases}
\end{equation}
where the $\mathcal{O}$-terms are $2T$-periodic in $\tau$ and depend smoothly on $\alpha$, and $\gamma_j(\alpha) = \gamma_{j10} \alpha_1 + \gamma_{j01} \alpha_2 + \mathcal{O}(\| \alpha \|^2)$ for $j \in \{1,2\}$. Hence, the parameters $\alpha$ and $\beta$ are related by $\alpha = K(\beta)$ as in \eqref{eq:alphaKbeta}, where
\begin{equation*}
    K_{10} = \frac{1}{\gamma_{110} \gamma_{201} - \gamma_{101} \gamma_{210}}
    \begin{pmatrix}
        \phantom{-}\gamma_{201} \\
        -\gamma_{210}
    \end{pmatrix}, \quad 
    K_{01} = \frac{1}{\gamma_{110} \gamma_{201} - \gamma_{101} \gamma_{210}}
    \begin{pmatrix}
        -\gamma_{101} \\
        \phantom{-}\gamma_{110}
    \end{pmatrix}.
\end{equation*}
In this setting, the homological equation \eqref{eq:HOM} becomes
\begin{equation} \label{eq:HOMalpha} \tag{HOM$_\alpha$}
    D_\tau \mathcal{H}(\tau,\xi,\alpha) \dot{\tau} + D_\xi \mathcal{H}(\tau,\xi,\alpha) \dot{\xi} = f(\mathcal{H}(\tau,\xi,\alpha),\alpha),
\end{equation}
where $\dot{\tau}$ and $\dot{\xi}$ must be replaced by the expressions from \eqref{eq:GPDalpha}. Here, the periodic parameter-dependent center manifold parametrization $\mathcal{H}$ admits formally the expansion
\begin{equation} \label{eq:GPDexpansionalpha}
    \mathcal{H}(\tau,\xi,\alpha) = \gamma(\tau) + \xi \varphi(\tau) + H_{010}(\tau) \alpha_1 + H_{001}(\tau) \alpha_2 + \sum_{j + | \mu | \geq 2} \frac{1}{j! \mu!}H_{j \mu}(\tau)\xi^j \alpha^\mu.
\end{equation}
Note that the coefficients $H_{j00}$ in \eqref{eq:GPDexpansionalpha} coincide with those in the expansion from \eqref{eq:GPDHexp}. Collecting the parameter-related linear terms in \eqref{eq:HOMalpha} give the singular equations
\begin{equation*}
    - \mathcal{A} H_{0\mu} = J_1 v_\mu - a_{0 \mu} \dot{\gamma},
\end{equation*}
as $\dot{\gamma}$ is a null function of $\mathcal{A}$ defined on $C_T^1(\mathbb{R},\mathbb{R}^n)$ with $\mu \in \{(10),(01)\}$, where $v_{10} = (1,0)^{\mathrm{T}}$ and $v_{01} = (0,1)^{\mathrm{T}}$. Consider now $\Gamma \coloneqq (\Gamma_1, \Gamma_2) \in \mathbb{R}^{1 \times 2}$ defined by $\Gamma_i \coloneqq \langle \psi^\star,J_1 e_i \rangle_T$, where $e_i$ denotes the $i$th basis vector of $\mathbb{R}^2$ for $i \in \{1,2\}$. Applying \eqref{eq:FSC} yields $a_{0\mu} = \Gamma v_{\mu}$. Collecting the $\xi \alpha$-terms in \eqref{eq:HOMalpha} yields the singular equations
\begin{equation*}
    - \mathcal{A} H_{1\mu} = B(H_{0\mu},\varphi) + A_1(\varphi,v_\mu) - a_{0\mu} \dot{\varphi} - \gamma_{1 \mu} \varphi,
\end{equation*}
since $\varphi$ is in the kernel of $\mathcal{A}$ defined on $C_{\flipT}^1(\mathbb{R},\mathbb{R}^n)$. The \eqref{eq:FSC} tells us that
\begin{equation*}
    \gamma_{1\mu} = \langle \varphi^\star,B(H_{0\mu},\varphi) + A_{1}(\varphi,v_\mu) - a_{0\mu} \dot{\varphi} \rangle_T.
\end{equation*}
This allows us to solve these singular equations for $H_{0 \mu}$ and $H_{1 \mu}$ via the bordered operator inverse $\mathcal{A}_0^{\inv}$ for $\mu \in \{(10),(01)\}$. To determine $\gamma_{2 \mu}$, we start by collecting the $\xi^2 \alpha$-terms in \eqref{eq:HOMalpha} yielding the singular equations
\begin{align*}
    -\mathcal{A}H_{2\mu} &= C(H_{0\mu},\varphi,\varphi) + 2B(H_{1\mu},\varphi) + B(H_{200},H_{0\mu}) + B_1(\varphi,\varphi,v_{\mu}) + A_1(H_{200},v_\mu) \\
    &- 2a_{1\mu}\dot{\gamma} - 2a_{100} \dot{H}_{0\mu} - a_{0\mu} \dot{H}_{200} - 2 \gamma_{1\mu}H_{200},
\end{align*}
as $\dot{\gamma}$ is a null function of $\mathcal{A}$ defined on $C_T^1(\mathbb{R},\mathbb{R}^n)$. Recalling \eqref{eq:FSC} shows that
\begin{align*}
    a_{1 \mu} &= \frac{1}{2} \langle \psi^\star, C(H_{0\mu},\varphi,\varphi) + 2B(H_{1\mu},\varphi) + B(H_{200},H_{0\mu}) + B_1(\varphi,\varphi,v_{\mu}) + A_1(H_{200},v_\mu) \\
    & - 2a_{100} \dot{H}_{0\mu} - a_{0\mu} \dot{H}_{200} - 2 \gamma_{1\mu}H_{200}\rangle_T,
\end{align*}
Next, we collect the $\xi^3 \alpha$-terms in \eqref{eq:HOMalpha} providing us the singular equations
\begin{align*}
    -\mathcal{A}H_{3\mu} &= D(H_{0\mu},\varphi,\varphi,\varphi) + 3C(H_{200},H_{0\mu},\varphi) + 3C(H_{1\mu},\varphi,\varphi) + 3 B(H_{200},H_{1\mu}) + 3 B(H_{2\mu},\varphi) \\
    &+B(H_{300},H_{0\mu}) + C_1(\varphi,\varphi,\varphi,v_\mu) + 3 B_1(H_{200},\varphi,v_\mu) + A_1(H_{300},v_\mu)\\
    &-a_{0\mu} \dot{H}_{300} - 6a_{100} \dot{H}_{1\mu} - 6 a_{1\mu} \dot{\varphi} - 6 \gamma_{2\mu} \varphi - 3 \gamma_{1\mu} H_{300},
\end{align*}
since $\varphi$ is in the kernel of $\mathcal{A}$ defined on $C_{\flipT}^1(\mathbb{R},\mathbb{R}^n)$. Finally, applying \eqref{eq:FSC} results in
\begin{align*}
    \gamma_{2 \mu} &= \frac{1}{6} \langle \varphi^\star, D(H_{0\mu},\varphi,\varphi,\varphi) + 3C(H_{200},H_{0\mu},\varphi) + 3C(H_{1\mu},\varphi,\varphi) + 3 B(H_{200},H_{1\mu}) + 3 B(H_{2\mu},\varphi) \\
    & +B(H_{300},H_{0\mu}) + C_1(\varphi,\varphi,\varphi,v_\mu) + 3 B_1(H_{200},\varphi,v_\mu) + A_1(H_{300},v_\mu)\\
    &-a_{0\mu} \dot{H}_{300} - 6a_{100} \dot{H}_{1\mu} - 6 a_{1\mu} \dot{\varphi} - 3 \gamma_{1\mu} H_{300} \rangle_T,
\end{align*}
which shows that coefficients of $K_\mu$ are computed for $\mu \in \{(10),(01)\}$. Hence, $K$ is well-defined whenever $\gamma_{110} \gamma_{201} - \gamma_{101} \gamma_{210} \neq 0$. Computing $DK(0)$, we eventually obtain $\det DK(0) = 1/(\gamma_{110} \gamma_{201} - \gamma_{101} \gamma_{210})$. Therefore, the transversality condition at the GPD bifurcation is given by $\gamma_{110} \gamma_{201} - \gamma_{101} \gamma_{210} \neq 0$.

\subsubsection{GPD predictors} \label{subsubsec:GPDpred}
To approximate the secondary fold (LP2) curve in the parameter plane, we substitute the expressions for $\beta$ from \eqref{eq:GPDxibetaexp} into the second equation of \eqref{eq:alphaKbeta}:
\begin{equation} \label{eq:alphaLP2}
    \alpha_{\text{LP2}}^\varepsilon = -2b_{100} K_{01} \varepsilon^2 + \mathcal{O}(\varepsilon^4).
\end{equation}
To obtain the secondary cycle $\gamma_{\text{LP2}}^\varepsilon$ in state space on LP2, we evaluate \eqref{eq:GPDexpansionalpha} at $(\xi,\alpha)$ specified in \eqref{eq:GPDxibetaexp} using \eqref{eq:alphaLP2}:
\begin{align*}
    \gamma_{\text{LP2}}^\varepsilon(\tau) = \gamma(\tau) + \varphi(\tau) \varepsilon + \bigg[ \frac{1}{2} H_{200}(\tau) + \frac{2b_{100}}{\gamma_{110}\gamma_{201} - \gamma_{101} \gamma_{210}}\bigg(\gamma_{101} H_{010}(\tau) - \gamma_{110} H_{001}(\tau)\bigg)\bigg] \varepsilon^2  + \mathcal{O}(\varepsilon^3).
\end{align*}
Note that the expression of $\gamma_{\text{LP2}}^\varepsilon$ is given in terms of the phase coordinate $\tau$ of the primary cycle $\gamma$. To obtain $\gamma_{\text{LP2}}^\varepsilon$ in the original time $t$ of \eqref{eq:ODE}, we note that the relation between $\tau$ and $t$ on LP2 can be expressed by the first component of \eqref{eq:GPDalpha}. Solving this equation for the variable $t$ yields 
\begin{equation*}
    t_\text{LP2}^\varepsilon(\tau) = \tau \bigg[ 1 - \bigg(a_{100} + \frac{2 b_{100}}{\gamma_{110} \gamma_{201} - \gamma_{101} \gamma_{210}}\bigg( \gamma_{101} a_{010} - \gamma_{110} a_{001}\bigg)\bigg) \varepsilon^2\bigg] + \mathcal{O}(\varepsilon^4), \quad \tau \in [0,2T].
\end{equation*}
By truncating these expansions after second order, we obtain an approximation of $\alpha_{\text{LP2}}^\varepsilon$ and $\gamma_{\text{LP2}}^\varepsilon(t)$ for $t \in [0, T_{\text{LP2}}^\varepsilon]$ with period $T_{\text{LP2}}^\varepsilon = t_{\text{LP2}}^\varepsilon(2T)$.

\subsection{1:2 Resonance bifurcation} \label{subsec:R2}
Since there is a double nonsemisimple critical multiplier $-1$ at the R2 bifurcation, there exist $T$-antiperiodic (generalized) (adjoint) eigenfunctions $\varphi_{1,2}$ and $\varphi_{1,2}^\star$ satisfying
\begin{alignat*}{4}
    \mathcal{A}\varphi_1 &= 0, \quad \mathcal{A}\varphi_2 &= \varphi_1, \quad \langle \varphi_1,\varphi_1 \rangle_T &=1, \quad \langle \varphi_2,\varphi_1 \rangle_T &= 0, \\
    \mathcal{A}^\star \varphi_2^\star &= 0, \quad \mathcal{A}^\star\varphi_1^\star &= \varphi_2^\star, \quad \langle \varphi_2^\star,\varphi_2 \rangle_T &=1, \quad \langle \varphi_1^\star,\varphi_2 \rangle_T &= 0.
\end{alignat*}
Using these four normalization conditions, one derives easily $\langle \varphi_1^\star,\varphi_1 \rangle_T = 1$ and $\langle \varphi_2^\star,\varphi_1 \rangle_T = 0$. The 3-dimensional center manifold $\mathcal{W}_\beta^c(\Gamma)$ can be parametrized locally by $(\tau,\xi) \in \mathbb{R} \times \mathbb{R}^2$ as
\begin{equation} \label{eq:R2H}
    \mathcal{H}(\tau,\xi,\beta) = \gamma(\tau) + \xi_1 \varphi_1(\tau) + \xi_2 \varphi_2(\tau) + H(\tau,\xi,\beta),
\end{equation}
where $H$ is $2T$-periodic in the first component and admits formally the expansion
\begin{equation*}
    H(\tau,\xi,\beta) = H_{0010}(\tau) \beta_1 + H_{0001}(\tau) \beta_2 + \sum_{j + k + | \mu | \geq 2} \frac{1}{j! k! \mu!}H_{jk \mu}(\tau)\xi_1^j \xi_2^k \beta^\mu,
\end{equation*}
where $H_{jk \mu}$ is $T$-periodic when $j+k$ is even and $T$-antiperiodic when $j+k$ is odd.

\subsubsection{R2 critical coefficients}
We start by rederiving the critical normal form coefficients from \cite[Section 3.2.3]{Witte2013} for the sake of readability and to ensure consistency of notation. Collecting the quadratic terms in \eqref{eq:HOM} yields the singular equations
\begin{align*}
    -\mathcal{A}H_{2000} = B(\varphi_1,\varphi_1) - 2a_{100}\dot{\gamma}, \quad -\mathcal{A}H_{1100} = B(\varphi_1,\varphi_2) - H_{2000}, \quad -\mathcal{A}H_{0200} = B(\varphi_2,\varphi_2) - 2H_{1100},
\end{align*}
since $\dot{\gamma}$ is in the kernel of $\mathcal{A}$ defined on $C_T^1(\mathbb{R},\mathbb{R}^n)$. The \eqref{eq:FSC} provides an explicit formula for $a_{100}$ together with the following normalization conditions
\begin{equation*}
    a_{100} = \frac{1}{2}\langle \psi^\star, B(\varphi_1,\varphi_1) \rangle_T, \quad \langle \psi^\star,H_{2000} \rangle_T = \langle \psi^\star,B(\varphi_1,\varphi_2) \rangle_T, \quad \langle \psi^\star,H_{1100} \rangle_T = \frac{1}{2} \langle \psi^\star,B(\varphi_2,\varphi_2) \rangle_T,
\end{equation*}
where $\psi^\star \in C_T^1(\mathbb{R},\mathbb{R}^{n\star})$ is an adjoint eigenfunction satisfying $\mathcal{A}^\star \psi^\star = 0$ and $\langle \psi^\star, \dot{\gamma} \rangle_T = 1$. The solvability conditions determine $a_{100}$ and fix the components of $H_{2000}$ and $H_{1100}$ along $\dot\gamma$. Their complementary components, as well as $H_{0200}$ after imposing the derived normalization conditions, can be determined using the periodic bordered operator inverse $\mathcal A_0^{\inv}$. The $\xi_1^3$-terms yield the singular equation
\begin{equation*}
    -\mathcal{A}H_{3000} = C(\varphi_1,\varphi_1,\varphi_1) + 3B(H_{2000},\varphi_1) - 6b_{100} \varphi_2 -6a_{100} \dot{\varphi}_1.
\end{equation*}
since $\varphi_{1}$ is in the kernel of $\mathcal{A}$ defined on $C_{\flipT}^1(\mathbb{R},\mathbb{R}^n)$. Recalling the normalization identities, \eqref{eq:FSC} tells us that
\begin{equation*}
    b_{100} = \frac{1}{6} \langle \varphi_2^\star, C(\varphi_1,\varphi_1,\varphi_1) + 3 B(H_{2000},\varphi_1) - 6 a_{100} \dot{\varphi}_1\rangle_T.
\end{equation*}
It is important to note that $H_{3000}=\hat{H}_{3000} + \varrho \varphi_1$ for some $\varrho \in \mathbb{R}$. Collecting the $\xi_1^2 \xi_2$-terms yield
\begin{equation*}
    - \mathcal{A}H_{2100} = C(\varphi_2,\varphi_1,\varphi_1) + B(H_{2000},\varphi_2) + 2 B(H_{1100},\varphi_1) - 2b_{200}\varphi_2 - 2 a_{100} \dot{\varphi}_2 - 2a_{100} \varphi_1 - H_{3000}.
\end{equation*}
Note that this term in the R2 normal form is resonant, as we cannot use the freedom in $H_{3000}$ to make the normal form parameter $b_{200}$ zero since $\langle \varphi_2^\star, H_{3000} \rangle_T = \langle \varphi_2^\star,\hat{H}_{3000} \rangle_T$ due to the normalization identities. The \eqref{eq:FSC} gives
\begin{align*}
    b_{200} &= \frac{1}{2} \langle \varphi_2^\star, C(\varphi_2,\varphi_1,\varphi_1) + B(H_{2000},\varphi_2) + 2 B(H_{1100},\varphi_1) - 2 a_{100} \dot{\varphi}_2 \rangle_T - \frac{1}{2} \langle \varphi_2^\star, H_{3000} \rangle_T \\
    &= \frac{1}{2} \langle \varphi_2^\star, C(\varphi_2,\varphi_1,\varphi_1) + B(H_{2000},\varphi_2) + 2 B(H_{1100},\varphi_1) - 2 a_{100} \dot{\varphi}_2 \rangle_T \\
    &+ \frac{1}{2} \langle \varphi_1^\star, C(\varphi_1,\varphi_1,\varphi_1) + 3 B(H_{2000},\varphi_1)-6a_{100} \dot{\varphi}_1 \rangle_T,
\end{align*}
where we used in the last identity the fact that $\langle \varphi_2^\star,H_{3000} \rangle_T = \langle \mathcal{A}^\star \varphi_1^\star, H_{3000}\rangle_T = \langle \varphi_1^\star,\mathcal{A}H_{3000} \rangle_T$. This allows us to compute $b_{200}$ without explicitly computing $H_{3000}$. Since $b_{100}$ and $b_{200}$ are computed, the degeneracy of the R2 bifurcation can be determined.

\subsubsection{R2 parameter-related coefficients}
The parameter-related linear terms in \eqref{eq:HOM} give the singular equation
\begin{equation} \label{eq:R2H0mu}
     - \mathcal{A}H_{0\mu} = J_1 K_{\mu} - a_{0\mu} \dot{\gamma},
\end{equation}
as $\dot{\gamma}$ is a null function of $\mathcal{A}$ defined on $C_T^1(\mathbb{R},\mathbb{R}^n)$ with $\mu \in \{(10),(01)\}$. Consider now $\Gamma \coloneqq (\Gamma_1, \Gamma_2) \in \mathbb{R}^{1 \times 2}$ defined by $\Gamma_i \coloneqq \langle \psi^\star,J_1 e_i \rangle_T$, where $e_i$ denotes the $i$th basis vector of $\mathbb{R}^2$ for $i \in \{1,2\}$. Recalling \eqref{eq:FSC} shows that $\Gamma K_{\mu} = a_{0 \mu}$ and so we obtain 
\begin{equation} \label{eq:Kmu}
    K_{\mu} = a_{0\mu} s_1 +\delta_\mu s_2, \quad s_1 \coloneqq \frac{1}{\Gamma_1^2 + \Gamma_2^2 }\begin{pmatrix} \Gamma_1 \\ \Gamma_2 \\
    \end{pmatrix}, \quad s_2 \coloneqq \begin{pmatrix} -\Gamma_2 \\ \phantom{-}\Gamma_1 \\
    \end{pmatrix},
\end{equation}
where $\delta_{\mu} \in \mathbb{R}$ are constants and $\{s_1,s_2\}$ is an orthogonal frame of $\mathbb{R}^2$. This allows us to solve \eqref{eq:R2H0mu} as
\begin{equation} \label{eq:R2H0muborder}
    H_{0\mu} = a_{0\mu}\mathcal{A}_0^{\inv}(J_1 s_1-\dot{\gamma}) + \delta_\mu \mathcal{A}_0^{\inv} J_1 s_2.
\end{equation}
Collecting the $\xi_1 \beta$-terms yield the singular equations
\begin{align}
\begin{split} \label{eq:R2H10mu}
    -\mathcal{A}H_{1010} &= B(H_{0010},\varphi_1) + A_1(\varphi_1,K_{10}) - a_{010} \dot{\varphi}_1 - \varphi_2,\\
    -\mathcal{A}H_{1001} &= B(H_{0001},\varphi_1) + A_{1}(\varphi_1,K_{01}) - a_{001}\dot{\varphi}_1,
\end{split}
\end{align}
as $\varphi_1$ is a null function of $\mathcal{A}$ defined on $C_{\flipT}^1(\mathbb{R},\mathbb{R}^n)$. To reduce the length of the upcoming expressions, it is convenient to define the linear operators $\Omega_{1,2}: C_{\flipT}^1(\mathbb{R},\mathbb{R}^n) \to C_{\flipT}(\mathbb{R},\mathbb{R}^n)$ by
\begin{equation} \label{eq:Omega12}
    \Omega_1(\phi) \coloneqq B(\mathcal{A}_0^{\inv}(J_1s_1-\dot{\gamma}),\phi) + A_1(\phi,s_1) - \dot{\phi}, \quad \Omega_2(\phi) \coloneqq B(\mathcal{A}_0^{\inv}J_1s_2,\phi) + A_1(\phi,s_2),
\end{equation}
and let us also consider $Q \coloneqq (Q_1,Q_2) \in \mathbb{R}^{1 \times 2}$ defined by $Q_j \coloneqq \langle \varphi_2^\star, \Omega_j(\varphi_1) \rangle_T$. Then, \eqref{eq:R2H10mu} is solvable whenever $Q U_{10} = 1$ and $QU_{01} = 0$, where $U_\mu = (a_{0\mu}, \delta_\mu)^{\mathrm{T}} \in \mathbb{R}^{2 \times 1}$ for $\mu \in \{(10),(01)\}$. Note that any solution to this system must be of the form
\begin{equation} \label{eq:R2adeltasigma}
    a_{010} = \frac{Q_1}{Q_1^2 + Q_2^2} - \sigma_{10} Q_2, \quad \delta_{10} = \frac{Q_2}{Q_1^2 + Q_2^2} + \sigma_{10} Q_1, \quad a_{001} = -\sigma_{01} Q_2, \quad \delta_{01} = \sigma_{01} Q_1,
\end{equation}
for constants $\sigma_{\mu} \in \mathbb{R}$ that will be determined later. This allows us to solve \eqref{eq:R2H10mu} as
\begin{align*}
    H_{1010} &=  a_{010}\mathcal{A}_0^{\inv} \Omega_1(\varphi_1)+ \delta_{10} \mathcal{A}_0^{\inv} \Omega_2(\varphi_1) - \mathcal{A}_0^{\inv} \varphi_2, \\
    H_{1001} &= a_{001}\mathcal{A}_0^{\inv}\Omega_1(\varphi_1) + \delta_{01} \mathcal{A}_0^{\inv} \Omega_2(\varphi_1).
\end{align*}
For a nonsemisimple double Floquet multiplier $-1$ in the $T$-antiperiodic setting, the extended bordered operator $\mathcal{A}_0$, with $[\mathcal{A}_0]_{12} \coloneqq \varphi_2$ and $ [\mathcal{A}_0]_{21} \coloneqq \langle\varphi_1^\star,\cdot\rangle_T$, is boundedly invertible by a direct adaptation of the proof of \cref{prop:Asigma}, using the normalization identities. In the remainder of this subsection, the function space on which $\mathcal A_0^{\inv}$ acts is determined by its argument. In particular, periodic arguments use the simple periodic bordered operator inverse, whereas antiperiodic arguments use the extended bordered operator inverse defined above. To determine the remaining constants $\sigma_{\mu}$, we collect the $\xi_2 \beta$-terms to obtain the singular equations
\begin{align*}
    -\mathcal{A}H_{0110} &= B(H_{0010},\varphi_2) + A_{1}(\varphi_2,K_{10}) - a_{010}(\varphi_1 + \dot{\varphi}_2) - H_{1010},\\
    -\mathcal{A}H_{0101} &= B(H_{0001},\varphi_2) + A_{1}(\varphi_2,K_{01}) - a_{001}(\varphi_1 + \dot{\varphi}_2) - \varphi_2 - H_{1001},
\end{align*}
as $\varphi_1$ is a null function of $\mathcal{A}$ defined on $C_{\flipT}^1(\mathbb{R},\mathbb{R}^n)$. Note that these equations can be rewritten as
\begin{align*}
    -\mathcal{A}H_{0110} &= a_{010}[\Omega_1(\varphi_2) - \mathcal{A}_0^{\inv}\Omega_1(\varphi_1)- \varphi_1 ] + \delta_{10}[\Omega_2(\varphi_2) - \mathcal{A}_0^{\inv}\Omega_2(\varphi_1)] + \mathcal{A}_0^{\inv} \varphi_2,\\
    -\mathcal{A}H_{0101} &= a_{001}[\Omega_1(\varphi_2) - \mathcal{A}_0^{\inv}\Omega_1(\varphi_1)- \varphi_1 ] + \delta_{01}[\Omega_2(\varphi_2) - \mathcal{A}_0^{\inv}\Omega_2(\varphi_1)] - \varphi_2.
\end{align*}
Applying \eqref{eq:FSC} to these two equations, we eventually obtain 
\begin{equation*}
    \begin{pmatrix}
        Q_1 & Q_2 \\ R_1 & R_2
    \end{pmatrix}
    \begin{pmatrix}
        a_{010} & a_{001} \\ \delta_{10} & \delta_{01}
    \end{pmatrix} = 
    \begin{pmatrix}
        1 & 0 \\
        0 & 1
    \end{pmatrix},
\end{equation*}
where $R_j \coloneqq \langle \varphi_2^\star, \Omega_j (\varphi_2) - \mathcal{A}_0^{\inv} \Omega_j(\varphi_1) \rangle_T$ for $j \in \{1,2\}$. Here, we used the fact that $\langle \varphi_2^\star,\mathcal{A}_0^{\inv} \varphi_2 \rangle_T = \langle \mathcal{A}^\star\varphi_1^\star,\mathcal{A}_0^{\inv}\varphi_2 \rangle_T = 0$ due to the normalization identities. Since $a_{0\mu}$ and $\delta_\mu$ can be expressed in terms of $\sigma_\mu$ due to \eqref{eq:R2adeltasigma}, we get
\begin{equation*}
    \sigma_{10} = -\frac{Q_1R_1 + Q_2 R_2}{(Q_1^2 + Q_2^2)(Q_1R_2 - Q_2R_1)}, \quad\sigma_{01} = \frac{1}{Q_1 R_2 - Q_2 R_1}.
\end{equation*}
Assuming $\Gamma_1^2+\Gamma_2^2\neq 0$, so that the orthogonal frame in \eqref{eq:Kmu} is well-defined, the coefficients $\sigma_{\mu}$ are uniquely determined whenever $Q_1R_2-Q_2R_1\neq 0$, which also implies $Q_1^2+Q_2^2\neq 0$. Since $\det DK(0)=\sigma_{01}$, the transversality condition at the R2 bifurcation, under this assumption, is precisely $Q_1R_2-Q_2R_1\neq 0$.

\subsubsection{R2 predictors}
To approximate the secondary Neimark-Sacker (NS2) curve in the parameter plane, we substitute the expressions for $\beta$ from \eqref{eq:R2xibetaexp} into the second equation of \eqref{eq:alphaKbeta}:
\begin{equation*}
    \alpha_{\text{NS2}}^\varepsilon = \bigg(K_{10} + \frac{b_{200}}{b_{100}}K_{01} \bigg) \varepsilon + \mathcal{O}(\varepsilon^2).
\end{equation*}
To obtain the secondary cycle $\gamma_{\text{NS2}}^\varepsilon$ in state space on NS2, we evaluate \eqref{eq:R2H} at $(\xi,\beta)$ specified in \eqref{eq:R2xibetaexp}: 
\begin{align*}
    \gamma_{\text{NS2}}^\varepsilon(\tau) &= \gamma(\tau) + \sqrt{-\frac{1}{b_{100}}}\varphi_1(\tau)\varepsilon^{1/2} \\
    &+ \bigg( H_{0010}(\tau) + \frac{b_{200}}{b_{100}}H_{0001}(\tau) - \frac{1}{2b_{100}}H_{2000}(\tau) \bigg)\varepsilon + \mathcal{O}(\varepsilon^{3/2}),
\end{align*}
where the relation between $\tau$ and $t$ on NS2 is given by
\begin{equation*}
    t_\text{NS2}^\varepsilon(\tau) = \tau\bigg[1 - \bigg(a_{010} + \frac{a_{001}b_{200}}{b_{100}} - \frac{a_{100}}{b_{100}}\bigg) \varepsilon\bigg] + \mathcal{O}(\varepsilon^2), \quad \tau \in [0,2T].
\end{equation*}
By truncating these expansions after first order, we obtain an approximation of $\alpha_{\text{NS2}}^\varepsilon$ and $\gamma_{\text{NS2}}^\varepsilon(t)$ for $t \in [0, T_{\text{NS2}}^\varepsilon]$ with period $T_{\text{NS2}}^\varepsilon = t_{\text{NS2}}^\varepsilon(2T)$.

\subsection{1:4 Resonance bifurcation} \label{subsec:R4}
Since the critical multipliers at the R4 bifurcation are simple, there exist $(T,i)$-periodic (adjoint) eigenfunctions $\varphi$ and $\varphi^\star$ (\cref{remark:Tzperiodic}) satisfying
\begin{equation*}
    \mathcal{A} \varphi = 0, \quad \mathcal{A}^\star\varphi^\star = 0, \quad \langle \varphi^\star,\varphi \rangle_T = 1, \quad \langle \varphi,\varphi \rangle_T = 1.
\end{equation*}
Here the factor $i$ is incorporated into the $(T, i)$-boundary condition, so that the corresponding shifted Floquet exponent is represented by zero. The 3-dimensional center manifold $\mathcal{W}_\beta^c(\Gamma)$ can be parametrized locally by $(\tau,\xi) \in \mathbb{R} \times \mathbb{C}$ as
\begin{equation} \label{eq:R4H}
    \mathcal{H}(\tau,\xi,\overline{\xi},\beta) = \gamma(\tau) + \xi \varphi(\tau) + \overline{\xi} \overline{\varphi}(\tau) + H(\tau,\xi,\overline{\xi},\beta),
\end{equation}
where $H$ is $4T$-periodic in the first component and admits formally the expansion
\begin{equation*}
    H(\tau,\xi,\overline{\xi},\beta) = H_{0010}(\tau) \beta_1 + H_{0001}(\tau) \beta_2 + \sum_{j + k + |\mu| \geq 2} \frac{1}{j!k!\mu!}H_{jk\mu}(\tau) \xi^j \bar{\xi}^k \beta^\mu,
\end{equation*}
where $H_{jk\mu}$ is $(T,i^{j-k})$-periodic and $H_{jk \mu} = \overline{H_{kj \mu}}$ so that $H_{jj \mu}$ is real and $T$-periodic.

\subsubsection{R4 critical coefficients}
We start by rederiving the critical normal form coefficients from \cite[Section 3.2.5]{Witte2013} for the sake of readability and to ensure consistency of notation. Collecting the $\xi^2$- or $\bar{\xi}^2$-terms in \eqref{eq:HOM} yields
\begin{equation*}
    -\mathcal{A} H_{2000} = B(\varphi,\varphi)
\end{equation*}
or its complex conjugate. This equation is nonsingular since $0$ is not an eigenvalue for $\mathcal{A}$ defined on $C_{\flipT}^1(\mathbb{R},\mathbb{C}^n)$, meaning that $H_{2000}$ is uniquely determined. Collecting the $|\xi|^2$-terms, we obtain the singular equation
\begin{equation*}
    - \mathcal{A} H_{1100} = B(\varphi,\overline{\varphi}) - a_{100} \dot{\gamma}
\end{equation*}
since $\dot{\gamma}$ is in the kernel of $\mathcal{A}$ defined on $C_T^{1}(\mathbb{R},\mathbb{R}^n)$. The \eqref{eq:FSC} tells us that
\begin{equation*}
    a_{100} = \langle \psi^\star, B(\varphi,\overline{\varphi}) \rangle_T,
\end{equation*}
where $\psi^\star \in C_T^1(\mathbb{R},\mathbb{R}^{n\star})$ is an adjoint eigenfunction satisfying $\mathcal{A}^\star \psi^\star = 0$ and $\langle \psi^\star, \dot{\gamma} \rangle_T = 1$. This allows us to uniquely solve $H_{1100}$ via the bordered operator inverse $\mathcal{A}_0^{\inv}$. Collecting the $\xi\bar{\xi}^2$-terms yield the singular equation
\begin{equation*}
    -\mathcal{A}H_{1200} = C(\varphi,\overline{\varphi},\overline{\varphi}) + B(H_{0200},\varphi) + 2 B(H_{1100},\overline{\varphi})-2\overline{b_{100}} \overline{\varphi} -2 a_{100} \dot{\overline{\varphi}},
\end{equation*}
since $\overline{\varphi}$ is in the kernel of $\mathcal{A}$ defined on $C_T^1(\mathbb{R},\mathbb{C}^n)_{-i}$, or equivalently, $-i$ is a Floquet multiplier. The \eqref{eq:FSC} implies
\begin{equation*}
    \overline{b_{100}} = \frac{1}{2} \langle \overline{\varphi}^\star, C(\varphi,\overline{\varphi},\overline{\varphi}) + B(H_{0200},\varphi) + 2 B(H_{1100},\overline{\varphi}) - 2 a_{100} \dot{\overline{\varphi}} \rangle_T.
\end{equation*}
By collecting the $\bar{\xi}^3$-terms, we obtain a singular equation. Applying \eqref{eq:FSC} to this equation yields
\begin{equation*}
    b_{200} = \frac{1}{6} \langle \varphi^\star, C(\overline{\varphi},\overline{\varphi},\overline{\varphi}) + 3 B(H_{0200},\overline{\varphi}) \rangle_T,
\end{equation*}
and thus the degeneracy of the R4 bifurcation can be determined.

\subsubsection{R4 parameter-related coefficients}
The parameter-related linear terms in \eqref{eq:HOM} give the singular equations
\begin{equation*}
    -\mathcal{A} H_{00 \mu} = J_{1} K_\mu - a_{0 \mu} \dot{\gamma},
\end{equation*}
since $\dot{\gamma}$ is a null function of $\mathcal{A}$ defined on $C_T^1(\mathbb{R},\mathbb{R}^n)$ with $\mu \in \{(10),(01) \}$. Consider now $\Gamma \coloneqq (\Gamma_1, \Gamma_2) \in \mathbb{R}^{1 \times 2}$ defined by $\Gamma_i \coloneqq \langle \psi^\star,J_1 e_i \rangle_T$, where $e_i$ denotes the $i$th basis vector of $\mathbb{R}^2$ for $i \in \{1,2\}$. Recalling \eqref{eq:FSC} shows that $\Gamma K_{\mu} = a_{0 \mu}$, and so we obtain $K_\mu$ and $H_{00 \mu}$ as in \eqref{eq:Kmu} and \eqref{eq:R2H0muborder}. Collecting the $\xi\beta$-terms give the singular equations
\begin{align}
\begin{split} \label{eq:R4H10mu}
    -\mathcal{A}H_{1010} &= B(H_{0010},\varphi) + A_{1}(\varphi,K_{10}) - a_{010}\dot{\varphi} - \varphi, \\
    -\mathcal{A}H_{1001} &= B(H_{0001},\varphi) + A_{1}(\varphi,K_{01}) - a_{001}\dot{\varphi} - i \varphi,
\end{split}
\end{align}
as $\varphi$ is a null function of $\mathcal{A}$ defined on $C_T^1(\mathbb{R},\mathbb{C}^n)_{i}$. Introduce the linear operators $\Omega_{1,2} : C_T^1(\mathbb{R},\mathbb{C}^n)_{i} \to C_T(\mathbb{R},\mathbb{C}^n)_{i}$ with action specified in \eqref{eq:Omega12}. Consider now $Q \coloneqq (Q_1,Q_2) \in \mathbb{C}^{1 \times 2}$ defined by $Q_j \coloneqq \langle \varphi^\star, \Omega_j(\varphi) \rangle_T$. Then, \eqref{eq:R4H10mu} is solvable whenever $Q U_{10} = 1$ and $QU_{01} = i$, where $U_\mu = (a_{0\mu}, \delta_\mu)^{\mathrm{T}} \in \mathbb{R}^{2 \times 1}$ for $\mu \in \{(10),(01)\}$. Separating $Q_j$ into its real and imaginary components, we see that the unique solution to this system is given by
\begin{equation*}
    a_{010} = \eta \Im(Q_2), \quad \delta_{10} = - \eta \Im(Q_1), \quad a_{001} = - \eta \Re(Q_2), \quad \delta_{01} = \eta \Re(Q_1),
\end{equation*}
where $\eta \coloneqq 1/({\Re(Q_1) \Im(Q_2) - \Re(Q_2) \Im(Q_1)})$. Assuming $\Gamma_1^2+\Gamma_2^2\neq 0$, so that the orthogonal frame in \eqref{eq:Kmu} is well-defined, the coefficients $a_{0\mu}$ and $\delta_\mu$ are uniquely determined whenever $\Re(Q_1)\Im(Q_2)-\Re(Q_2)\Im(Q_1)\neq 0$. Since $\det DK(0)=\eta$, the transversality condition at the R4 bifurcation, under this assumption, is precisely $\Re(Q_1)\Im(Q_2)-\Re(Q_2)\Im(Q_1)\neq 0$.

\subsubsection{R4 predictors}
To approximate the secondary fold (LP4$_\pm$) and Neimark-Sacker (NS4) curves in the parameter plane, we substitute the expressions for $\beta$ \eqref{eq:R4LP4} and \eqref{eq:R4NS4} into the second equation of \eqref{eq:alphaKbeta}:
\begin{align*}
    \alpha_{\text{LP4}_\pm}^{\varepsilon} &= \bigg(\frac{-a\Delta_1 \mp b \sqrt{\Delta_1}}{a^2 + b^2}K_{10}+ \frac{-b \Delta_1 \pm a \sqrt{\Delta_1}}{a^2+b^2} K_{01}\bigg) \varepsilon + \mathcal{O}(\varepsilon^2), \\
    \alpha_{\text{NS4}}^\varepsilon &= -\big(2aK_{10} + \big(b-\text{sign}(b)\sqrt{1-a^2}\big)K_{01}\big)\varepsilon + \mathcal{O}(\varepsilon^2) .
\end{align*}
To obtain the associated secondary cycles $\gamma_{\text{LP4}_\pm}^\varepsilon$ and $\gamma_{\text{NS4}}^\varepsilon$ in state space on LP4$_\pm$ and NS4, we evaluate \eqref{eq:R4H} at $(\xi,\beta)$-values specified in \cref{subsec:R4NF}, respectively. To obtain an asymptotic expansion of these cycles, let us introduce the following notation
\begin{equation*}
    \theta_{\text{LP4}_\pm} \coloneqq \frac{1}{4} \bigg( \arg(b_{200}) + \mbox{atan2} \big(b \pm a\sqrt{\Delta_1}, -a \pm b \sqrt{\Delta_1} \big) \bigg), \quad \theta_{\text{NS4}} \coloneqq \frac{1}{4}\bigg( \arg(b_{200}) + \text{sign}(b) \arccos(a)\bigg).
\end{equation*}
First, we evaluate \eqref{eq:R4H} at $(\xi,\beta)$ specified in \eqref{eq:R4LP4}:
\begin{equation*}
    \gamma_{\text{LP4}_\pm}^\varepsilon(\tau) = \gamma(\tau) + \frac{2}{\sqrt{|b_{200}|}}  \Re \big(e^{i \theta_{\text{LP4}_\pm}}  \varphi(\tau) \big) \varepsilon^{1/2} + \mathcal{O}(\varepsilon) ,
\end{equation*}
where the relation between $\tau$ and $t$ on LP4$_\pm$ is given by
\begin{equation*}
    t_{\text{LP4}_\pm}^\varepsilon(\tau) = \tau \bigg[1 - \bigg(\frac{a_{100}}{|b_{200}|} - \frac{(a_{010}a + a_{001}b)\Delta_1 + ( \mp a_{001}a \pm a_{010}b )\sqrt{\Delta_1}}{a^2 + b^2} \bigg) \varepsilon \bigg] + \mathcal{O}(\varepsilon^2), \quad \tau \in [0,4T].
\end{equation*}
Second, we evaluate \eqref{eq:R4H} at $(\xi,\beta)$ specified in \eqref{eq:R4NS4}:
\begin{equation*}
    \gamma_{\text{NS4}}^\varepsilon(\tau) = \gamma(\tau) + \frac{2}{\sqrt{|b_{200}|}} \Re \big(e^{i \theta_{\text{NS4}}}  \varphi(\tau) \big) \varepsilon^{1/2} + \mathcal{O}(\varepsilon),
\end{equation*}
where the relation between $\tau$ and $t$ on NS4 is given by
\begin{equation*}
    t_{\text{NS4}}^\varepsilon(\tau) = \tau \bigg[ 1 - \bigg(\frac{a_{100}}{|b_{200}|} - 2a_{010}a - a_{001}(b-\text{sign}(b)\sqrt{1-a^2}) \bigg) \varepsilon \bigg] + \mathcal{O}(\varepsilon^2), \quad \tau \in [0,4T].
\end{equation*}
By truncating the expansion for $\gamma_{j}^\varepsilon$ after $1/2$ order, and $\alpha_{j}^\varepsilon$ and $t_{j}^\varepsilon$ after first order, we obtain an approximation of $\gamma_{j}^\varepsilon(t)$ for $t \in [0,T_{j}^\varepsilon]$ with period $T_{j}^\varepsilon = t_{j}^\varepsilon(4T)$ for $j \in \{\text{LP4$_\pm$},\text{NS4}\}$.

\subsection{Fold-flip bifurcation} \label{subsec:foldflip}
Since the trivial multiplier is double nonsemisimple and the remaining critical multiplier $-1$ is simple at the LPPD bifurcation, there exist $T$-periodic (generalized) (adjoint) eigenfunctions $\varphi_{0,1}$ and $\varphi_{0,1}^\star$, and $T$-antiperiodic (adjoint) eigenfunctions $\varphi_2$ and $\varphi_2^\star$ satisfying
\begin{equation}\label{eq:LPPDeigenfunctions}
\begin{alignedat}{5}
    \mathcal{A} \varphi_0 &= 0, \quad & \mathcal{A} \varphi_1 &= -\varphi_0, \quad & \mathcal{A} \varphi_2 &= 0, \quad & \langle \varphi_1, \varphi_0 \rangle_T &= 0, \quad & \langle \varphi_2, \varphi_2 \rangle_T &= 1, \\
    \mathcal{A}^\star \varphi_1^\star &= 0, \quad & \mathcal{A}^\star \varphi_0^\star &= -\varphi_1^\star, \quad & \mathcal{A}^\star \varphi_2^\star &= 0, \quad & \langle \varphi_1^\star, \varphi_1 \rangle_T &= 1, \quad & \langle \varphi_0^\star, \varphi_1 \rangle_T &= 0, \quad \langle \varphi_2^\star, \varphi_2 \rangle_T = 1.
\end{alignedat}
\end{equation}
where we recall that $\varphi_0 = \dot{\gamma}$. Here, $\varphi_1$ is minus the generalized eigenfunction of \eqref{eq:ODEeig}, as a consequence of the substitution $\xi_1 \mapsto -\xi_1$ in \cref{sec:appendixfoldflip}. Using these normalization identities, one derives easily
\begin{equation*}
    \langle \varphi_1^\star, \varphi_0 \rangle_T = \langle \varphi_1^\star,\varphi_2 \rangle_T = \langle \varphi_0^\star,\varphi_2 \rangle_T = \langle \varphi_2^\star,\varphi_1 \rangle_T = \langle \varphi_2^\star,\varphi_0 \rangle_T= 0, \quad \langle \varphi_0^\star,\varphi_0 \rangle_T = 1.
\end{equation*}
The 3-dimensional center manifold $\mathcal{W}_\beta^c(\Gamma)$ can be parametrized locally by $(\tau,\xi_1,\xi_2) \in \mathbb{R} \times \mathbb{R}^2$ as
\begin{equation} \label{eq:LPPDH}
    \mathcal{H}(\tau,\xi_1,\xi_2,\beta) = \gamma(\tau) + \xi_1 \varphi_1(\tau) + \xi_2 \varphi_2(\tau) + H(\tau,\xi_1,\xi_2,\beta),
\end{equation}
where $H$ is $2T$-periodic in the first component and admits formally the expansion
\begin{equation*}
    H(\tau,\xi_1,\xi_2,\beta) = H_{0010}(\tau) \beta_1 + H_{0001}(\tau) \beta_2 + \sum_{j + k + |\mu| \geq 2} \frac{1}{j!k!\mu!}H_{jk\mu}(\tau) \xi_1^j \xi_2^k \beta^\mu,
\end{equation*}
where $H_{jk \mu}$ is $T$-periodic when $k$ is even and $T$-antiperiodic when $k$ is odd.

\subsubsection{LPPD critical coefficients}
We start by rederiving the critical normal form coefficients from \cite[Section 3.2.6]{Witte2013} for the sake of readability and to ensure consistency of notation. Collecting the $\xi_1^2$-terms in \eqref{eq:HOM}, we obtain the singular equation
\begin{equation} \label{eq:LPPDAH2000}
    -\mathcal{A} H_{2000} = B(\varphi_1,\varphi_1) - 2b_{2000}\varphi_1 - 2 a_{2000} \dot{\gamma} + 2 \dot{\varphi}_1
\end{equation}
since $\dot{\gamma}$ is in the kernel of $\mathcal{A}$ defined on $C_T^1(\mathbb{R},\mathbb{R}^n)$. The \eqref{eq:FSC} implies that
\begin{equation*}
    b_{2000} = \frac{1}{2} \langle \varphi_1^\star, B(\varphi_1,\varphi_1) + 2 \dot{\varphi}_1 \rangle_T,
\end{equation*}
meaning that \eqref{eq:LPPDAH2000} is solvable for any value of $a_{2000}$. As we are free to choose this parameter, we impose the gauge choice $a_{2000} = 0$. Note that this freedom, and similar choices made below, corresponds to a choice of normal form coordinates and does not affect the resulting bifurcation invariants. Since the Floquet exponent $0$ is double nonsemisimple in the $T$-periodic setting, we use the bordered inverse technique from \cref{subsec:R2} with $\varphi_1$ and $\varphi_0^\star$ to fix $H_{2000}$. Collecting the $\xi_1 \xi_2$-terms, we obtain the singular equation
\begin{equation*}
    -\mathcal{A} H_{1100} = B(\varphi_1,\varphi_2) - c_{1100} \varphi_2 + \dot{\varphi}_2
\end{equation*}
as $\varphi_2$ is in the kernel of $\mathcal{A}$ defined on $C_{\flipT}^1(\mathbb{R},\mathbb{R}^n)$. The \eqref{eq:FSC} tells us that
\begin{equation*}
    c_{1100} = \langle \varphi_2^\star,B(\varphi_1,\varphi_2) + \dot{\varphi}_2 \rangle_T,
\end{equation*}
and thus $H_{1100}$ can be determined uniquely via the bordered operator inverse $\mathcal{A}_0^{\inv}$. Collecting the $\xi_2^2$-terms yield the singular equation
\begin{equation} \label{eq:LPPDAH0200}
    -\mathcal{A} H_{0200} = B(\varphi_2,\varphi_2) - 2b_{0200} \varphi_1 - 2 a_{0200} \dot{\gamma}
\end{equation}
as $\dot{\gamma}$ is in the kernel of $\mathcal{A}$ defined on $C_T^1(\mathbb{R},\mathbb{R}^n)$. The \eqref{eq:FSC} gives
\begin{equation*}
    b_{0200} = \frac{1}{2} \langle \varphi_1^\star,B(\varphi_2,\varphi_2) \rangle_T,
\end{equation*}
and thus \eqref{eq:LPPDAH0200} is solvable for any value of $a_{0200}$. As we are free to choose this parameter, we impose the gauge choice $a_{0200} = 0$. Collecting the $\xi_2^3$-terms yield a singular equation for which \eqref{eq:FSC} tells us that
\begin{align*}
    c_{0300}= \frac{1}{6}\langle \varphi_2^\star, C(\varphi_2,\varphi_2,\varphi_2) + 3 B(H_{0200},\varphi_2) - 6b_{0200} H_{1100} \rangle_T,
\end{align*}
and thus the degeneracy of the LPPD bifurcation can be determined. To determine the degeneracy and criticality of the secondary Neimark-Sacker bifurcation (NS2), we additionally need to compute $b_{3000}, b_{1200}$, and $c_{2100}$. To do this, we collect the terms of order $\xi_1^3,\xi_1 \xi_2^2$ and $\xi_1^2 \xi_2$ in \eqref{eq:HOM} to obtain three singular equations. Applying \eqref{eq:FSC} eventually yields
\begin{align*}
    b_{3000} &= \frac{1}{6} \langle \varphi_1^\star,  C(\varphi_1,\varphi_1,\varphi_1) + 3 B(H_{2000},\varphi_1) - 6 b_{2000} H_{2000} + 3 \dot{H}_{2000} -6 a_{2000} \dot{\varphi}_1 \rangle_T,\\
    b_{1200} &= \frac{1}{2} \langle \varphi_1^\star, 
    C(\varphi_1,\varphi_2,\varphi_2) + 2 B(H_{1100},\varphi_2) + B(H_{0200},\varphi_1) -2c_{1100}H_{0200} -2b_{0200}H_{2000}  + \dot{H}_{0200}\rangle_T, \\
    c_{2100} &= \frac{1}{2} \langle \varphi_2^\star, C(\varphi_1,\varphi_1,\varphi_2) + 2B(H_{1100},\varphi_1) + B(H_{2000},\varphi_2) -2c_{1100}H_{1100} - 2 b_{2000}H_{1100} + 2 \dot{H}_{1100} \rangle_T,
\end{align*}
and thus the critical normal form coefficient $C_{\text{NS2}}$ of NS2 can be determined.

\subsubsection{LPPD parameter-related coefficients}
The parameter-related linear terms in \eqref{eq:HOM} give the singular equations
\begin{equation} \label{eq:LPPD0mu}
    -\mathcal{A}H_{0010} = J_1 K_{10} - a_{0010} \dot{\gamma} - \varphi_1, \quad
    -\mathcal{A}H_{0001} = J_1 K_{01} - a_{0001} \dot{\gamma},
\end{equation}
since $\dot{\gamma}$ is in the kernel of $\mathcal{A}$ defined on $C_T^1(\mathbb{R},\mathbb{R}^n)$. Consider $\Gamma \coloneqq (\Gamma_1, \Gamma_2) \in \mathbb{R}^{1 \times 2}$ defined by $\Gamma_i \coloneqq \langle \varphi_1^\star,J_1 e_i \rangle_T$, where $e_i$ denotes the $i$th basis vector of $\mathbb{R}^2$ for $i \in \{1,2\}$. Recalling \eqref{eq:FSC} shows that $\Gamma K_{10} = 1$ and $\Gamma K_{01} = 0$, and so we obtain
\begin{equation*}
    K_{10} = s_1 + \delta_{10}s_2, \quad
    K_{01} = \delta_{01} s_2, \quad s_1 \coloneqq \frac{1}{\Gamma_1^2 + \Gamma_2^2 }\begin{pmatrix} \Gamma_1 \\ \Gamma_2 \\
    \end{pmatrix}, \quad s_2 \coloneqq \begin{pmatrix} -\Gamma_2 \\ \phantom{-}\Gamma_1 \\
    \end{pmatrix},
\end{equation*}
where $\delta_{\mu} \in \mathbb{R}$ are constants for $\mu \in \{(10),(01)\}$ and $\{s_1,s_2 \}$ is an orthogonal frame of $\mathbb{R}^2$. Note that, applying \eqref{eq:FSC} onto \eqref{eq:LPPD0mu} yields in particular $\langle \varphi_1^\star,\dot{\gamma}\rangle_T = 0$, meaning that this equation is solvable for any value of $a_{00\mu}$. We will fix this coefficient at a later stage in this derivation. Note also that any multiple of $\dot{\gamma}$ can be added to $H_{00\mu}$. To fix this solution, we will impose the condition $\langle \varphi_0^\star,H_{00\mu}\rangle_T = 0$, which has already been used to fix $H_{2000}$. With this choice, recalling the relations in \eqref{eq:LPPDeigenfunctions}, we obtain the following expressions
\begin{align*}
    H_{0010} &= \mathcal{A}_{0}^{\inv}(J_1 K_{10} - \varphi_1) - a_{0010}\varphi_1,
    & H_{0001} &= \mathcal{A}_{0}^{\inv}J_1 K_{01} - a_{0001}\varphi_1, \\
    & = r_{1} + \delta_{10} r_2 - a_{0010}\varphi_1,
    & & = \delta_{01} r_2 - a_{0001}\varphi_1,
\end{align*}
where $r_{1} \coloneqq \mathcal{A}_0^{\inv} (J_1 s_1 - \varphi_1)$ and $r_2 \coloneqq \mathcal{A}_0^{\inv} J_1 s_2$. Collecting the $\xi_1\beta$- and $\xi_2 \beta$-terms yield the singular equations
\begin{align}
\begin{split} \label{eq:LPPDHmu}
    -\mathcal{A}H_{1010} &= B(H_{0010},\varphi_1) + A_1(\varphi_1,K_{10}) - a_{1010} \dot{\gamma} + \dot{H}_{0010} - a_{0010}\dot{\varphi}_1 - H_{2000}, \\
    -\mathcal{A}H_{1001} &= B(H_{0001},\varphi_1) + A_1(\varphi_1,K_{01}) - a_{1001} \dot{\gamma} + \dot{H}_{0001} - a_{0001}\dot{\varphi}_1 - \varphi_1, \\
    -\mathcal{A}H_{0110} &= B(H_{0010},\varphi_2) + A_1(\varphi_2,K_{10}) - H_{1100} - a_{0010}\dot{\varphi}_2, \\
    -\mathcal{A}H_{0101} &= B(H_{0001},\varphi_2) + A_1(\varphi_2,K_{01}) - a_{0001}\dot{\varphi}_2,
\end{split}
\end{align}
since $\dot{\gamma}$ and $\varphi_2$ are in the kernel of $\mathcal{A}$ defined on $C_T^1(\mathbb{R},\mathbb{R}^n)$ and $C_{\flipT}^1(\mathbb{R},\mathbb{R}^n)$, respectively. The $\dot{H}_{00 \mu}$-terms in the first two equations take the form
\begin{align*}
      \dot{H}_{0010} &= (A\mathcal{A}_{0}^{\inv} + I)(J_1K_{10} - \varphi_1) - a_{0010}\dot{\varphi}_1, & \dot{H}_{0001} &=  (A\mathcal{A}_{0}^{\inv} + I)J_1K_{01} - a_{0001}\dot{\varphi}_1, \\
      & = \hat{r}_{1} + \delta_{10} \hat{r}_2 - a_{0010}\dot{\varphi}_1,
      &\quad & = \delta_{01} \hat{r}_2 - a_{0001}\dot{\varphi}_1,
\end{align*}
where $\hat{r}_{1} \coloneqq (A\mathcal{A}_{0}^{\inv} + I) (J_1 s_1 - \varphi_1)$ and $\hat{r}_2 \coloneqq (A\mathcal{A}_{0}^{\inv} + I) J_1 s_2$. To determine $\delta_\mu$ and $a_{00\mu}$, we substitute the above expressions into \eqref{eq:LPPDHmu} and apply \eqref{eq:FSC} to these four equations yielding
\begin{align*}
    &\begin{pmatrix}
        \langle \varphi_1^\star,
        B(\varphi_1,r_2) + A_1(\varphi_1,s_2) + \hat{r}_2
        \rangle_T
        &
        -2b_{2000}
        \\
        \langle \varphi_2^\star,
        B(\varphi_2,r_2) + A_1(\varphi_2,s_2)
        \rangle_T
        &
        -c_{1100}
    \end{pmatrix}
    \begin{pmatrix}
        \delta_{10} & \delta_{01} \\
        a_{0010} & a_{0001}
    \end{pmatrix}
    \\
    & \hspace{100pt} =
    \begin{pmatrix}
        - \langle \varphi_1^\star, B(\varphi_1,r_{1}) + A_1(\varphi_1,s_1) + \hat{r}_{1} - H_{2000} \rangle_T & 1  \\
        - \langle \varphi_2^\star, B(\varphi_2,r_{1}) + A_1(\varphi_2,s_1) - H_{1100} \rangle_T& 0 
    \end{pmatrix}.
\end{align*}
Let $L \in \mathbb{R}^{2 \times 2}$ denote the first matrix on the left-hand side of the equation above. Assuming $\Gamma_1^2+\Gamma_2^2\neq 0$, so that the orthogonal frame in \eqref{eq:Kmu} is well-defined, the coefficients $\delta_\mu$ and $a_{00\mu}$ are uniquely determined whenever $\det(L)\neq 0$. Since $\det DK(0)=\delta_{01}=-c_{1100}/\det(L)$ and $c_{1100}\neq 0$ by the LPPD nondegeneracy condition, the transversality condition at the LPPD bifurcation, under these assumptions, is precisely $\det(L)\neq 0$.

\subsubsection{LPPD predictors}
To approximate the secondary Neimark-Sacker (NS2) curve in the parameter plane, we substitute the expressions for $\beta$ from \eqref{eq:LPPDNSpred} into the second equation of \eqref{eq:alphaKbeta}:
\begin{equation*}
    \alpha_{\text{NS2}}^\varepsilon = \bigg[-b_{0200}K_{10} + \bigg(2 c_{0300} \bigg[ \frac{b_{2000}}{c_{1100}} - 1\bigg]-b_{1200} \bigg)K_{01} \bigg] \varepsilon^2 + \mathcal{O}(\varepsilon^4) .
\end{equation*}
To obtain the secondary cycle $\gamma_{\text{NS2}}$ in state space on NS2, we evaluate \eqref{eq:LPPDH} at $(\xi,\beta)$ specified in \eqref{eq:LPPDNSpred}:
\begin{align*}
    \gamma_{\text{NS2}}^\varepsilon(\tau) &= \gamma(\tau) + \varphi_2(\tau) \varepsilon + \bigg(-\frac{c_{0300}}{c_{1100}} \varphi_1(\tau) + \frac{1}{2}H_{0200}(\tau) \\ 
    &- b_{0200}H_{0010}(\tau) + \bigg(2c_{0300}\bigg[\frac{b_{2000}}{c_{1100}} - 1 \bigg] - b_{1200}\bigg)H_{0001}(\tau)\bigg)\varepsilon^2 + \mathcal{O}(\varepsilon^{3}),
\end{align*}
where the relation between $\tau$ and $t$ on NS2 is given by
\begin{equation*}
    t_{\text{NS2}}^\varepsilon(\tau) = \tau \bigg[1 - \bigg(\frac{c_{0300}}{c_{1100}} + a_{0001}\bigg(2 c_{0300} \bigg[\frac{b_{2000}}{c_{1100}} - 1 \bigg] - b_{1200}\bigg) - a_{0010}b_{0200}\bigg)\varepsilon^2 \bigg] +\mathcal{O}(\varepsilon^4), \quad \tau \in [0,2T].
\end{equation*}
By truncating these expansions after second order, we obtain an approximation of $\alpha_{\text{NS2}}^\varepsilon$ and $\gamma_{\text{NS2}}^\varepsilon(t)$ for $t \in [0, T_{\text{NS2}}^\varepsilon]$ with period $T_{\text{NS2}}^\varepsilon = t_{\text{NS2}}^\varepsilon(2T)$.

\subsection{Flip-Neimark-Sacker bifurcation} \label{subsec:PDNSnormalization}
Since the critical multipliers at the PDNS bifurcation are simple, there exist $T$-antiperiodic (adjoint) eigenfunctions $\varphi_1$ and $\varphi^\star_1$, and $T$-periodic (adjoint) eigenfunctions $\varphi_2$ and $\varphi_2^\star$ satisfying
\begin{alignat*}{5}
    \mathcal{A} \varphi_1 &= 0, \quad & \mathcal{A}^\star \varphi_1^\star &= 0, \quad & \langle \varphi_1, \varphi_1 \rangle_T &= 1, \quad & \langle \varphi_1^\star, \varphi_1 \rangle_T &= 1, \\
    \mathcal{A} \varphi_2 &= i\omega_0 \varphi_2, \quad & \mathcal{A}^\star \varphi_2^\star &= - i\omega_0 \varphi_2^\star, \quad & \langle \varphi_2, \varphi_2 \rangle_T &= 1, \quad & \langle \varphi_2^\star, \varphi_2 \rangle_T &= 1.
\end{alignat*}
The 4-dimensional center manifold $\mathcal{W}_\beta^c(\Gamma)$ can be parametrized locally by $(\tau , \xi_1,\xi_2) \in \mathbb{R} \times \mathbb{R} \times \mathbb{C}$ as
\begin{equation} \label{eq:PDNSH}
    \mathcal{H}(\tau,\xi_1,\xi_2,\overline{\xi_2},\beta) = \gamma(\tau) + \xi_1 \varphi_1(\tau) + \xi_2 \varphi_2(\tau) + \overline{\xi_2} \overline{\varphi}_2(\tau) + H(\tau,\xi_1,\xi_2,\overline{\xi_2},\beta),
\end{equation}
where $H$ is $2T$-periodic in the first component and admits formally the expansion
\begin{equation*}
    H(\tau,\xi_1,\xi_2,\overline{\xi_2},\beta) = H_{0010}(\tau) \beta_1 + H_{0001}(\tau) \beta_2 + \sum_{j + k + l + |\mu| \geq 2} \frac{1}{j!k!l!\mu!}H_{jkl\mu}(\tau) \xi_1^j \xi_2^k \bar{\xi}_2^l \beta^\mu,
\end{equation*}
where $H_{jkl \mu}$ is $T$-periodic when $j$ is even and $T$-antiperiodic when $j$ is odd. Moreover, $H_{jkl\mu} = \overline{H_{jlk\mu}}$ so that $H_{jkk\mu}$ is real.

\subsubsection{PDNS critical coefficients}
We start by rederiving the critical normal form coefficients from \cite[Section 3.2]{Witte2014} for the sake of readability and to ensure consistency of notation. Collecting the $\xi_1^2$-terms in \eqref{eq:HOM}, we obtain the singular equation
\begin{equation} \label{eq:PDNSH20000}
    -\mathcal{A} H_{20000} = B(\varphi_1,\varphi_1) - 2 a_{20000}\dot{\gamma}
\end{equation}
since $\dot{\gamma}$ is in the kernel of $\mathcal{A}$ defined on $C_T^1(\mathbb{R},\mathbb{R}^n)$. The \eqref{eq:FSC} implies that
\begin{equation*}
    a_{20000} = \frac{1}{2} \langle \psi^\star, B(\varphi_1,\varphi_1) \rangle_T,
\end{equation*}
where $\psi^\star \in C_T^1(\mathbb{R},\mathbb{R}^{n\star})$ is an adjoint eigenfunction satisfying $\mathcal{A}^\star \psi^\star = 0$ and $\langle \psi^\star,\dot{\gamma} \rangle_T = 1$. This allows us to uniquely solve \eqref{eq:PDNSH20000} for $H_{20000}$ via the bordered operator inverse $\mathcal{A}_0^{\inv}$ with $\psi^\star$. Collecting the $\xi_2^2$-terms (or $\bar{\xi}_2^2$-terms), we obtain
\begin{equation*}
    (2i\omega_0 I-\mathcal{A}) H_{02000} = B(\varphi_2,\varphi_2)
\end{equation*}
or its complex conjugate. Since we are in the absence of strong resonances, $2i\omega_0$ is not a Floquet exponent and thus this equation can be uniquely solved for $H_{02000}$, and an expression for its complex conjugate $H_{00200}$ follows. Collecting now the $\xi_1\xi_2$-terms, we obtain
\begin{equation*}
    (i \omega_0 I - \mathcal{A})H_{11000} = B(\varphi_1,\varphi_2),
\end{equation*}
which can be uniquely solved for $H_{11000}$ as $i\omega_0$ is not a Floquet exponent in the $T$-antiperiodic setting. The $|\xi_2|^2$-terms lead to the singular equation
\begin{equation*}
    -\mathcal{A} H_{01100} = B(\varphi_2,\overline{\varphi}_2) - a_{01100} \dot{\gamma},
\end{equation*}
since $\dot{\gamma}$ is in the kernel of $\mathcal{A}$ defined on $C_T^1(\mathbb{R},\mathbb{R}^n)$. The \eqref{eq:FSC} tells us that
\begin{equation*}
    a_{01100} = \langle \psi^\star, B(\varphi_2,\overline{\varphi}_2) \rangle_T,
\end{equation*}
and so $H_{01100}$ can be uniquely determined via the bordered operator inverse $\mathcal{A}_0^{\inv}$ with $\psi^\star$. We have now examined all critical quadratic terms, and continue with the critical third-order terms. The $\xi_1^3$-terms lead to the singular equation
\begin{equation*}
    -\mathcal{A} H_{30000} = C(\varphi_1,\varphi_1,\varphi_1) + 3 B(H_{20000},\varphi_1) - 6b_{30000}\varphi_1 - 6 a_{20000} \dot{\varphi}_1
\end{equation*}
since $\varphi_1$ is in the kernel of $\mathcal{A}$ defined on $C_{\flipT}^1(\mathbb{R},\mathbb{R}^n)$. The \eqref{eq:FSC} tells us that
\begin{equation*}
    b_{30000} = \frac{1}{6} \langle \varphi_1^\star, C(\varphi_1,\varphi_1,\varphi_1) + 3 B(H_{20000},\varphi_1) - 6 a_{20000}  \dot{\varphi}_1 \rangle_T,
\end{equation*}
and so $H_{30000}$ can be uniquely determined via the bordered operator inverse $\mathcal{A}_0^{\inv}$ with $\varphi_1^\star$. 
Collecting the terms of order $\xi_1^2 \xi_2, \xi_1 |\xi_2|^2$ and $\xi_2 |\xi_2|^2$ produce three singular equations. Applying \eqref{eq:FSC} yields
\begin{align*}
    c_{21000} &= \frac{1}{2} \langle \varphi_2^\star, C(\varphi_1,\varphi_1,\varphi_2) + 2B(H_{11000},\varphi_1) +B(H_{20000},\varphi_2) - 2a_{20000} \dot{\varphi}_2\rangle_T, \\
    b_{11100} &= \langle \varphi_1^\star, C(\varphi_1,\varphi_2,\overline{\varphi}_2) + B(H_{01100},\varphi_1) + 2 \Re (B(H_{10100},\varphi_2)) - a_{01100}\dot{\varphi}_1 \rangle_T,\\
    c_{02100} &= \frac{1}{2}\langle \varphi_2^\star, C(\varphi_2,\varphi_2,\overline{\varphi}_2) + 2B(H_{01100},\varphi_2) + B(H_{02000},\overline{\varphi}_2) - 2a_{01100} \dot{\varphi}_2 \rangle_T.
\end{align*}
Note that these coefficients slightly differ from the corresponding coefficients in \cite[Section 3.2]{Witte2014}, where the transverse normal form is written with respect to $\tau$ rather than $t$. 

\subsubsection{PDNS parameter-related coefficients}
The parameter-related linear terms in \eqref{eq:HOM} give the singular equations
\begin{equation*}
    -\mathcal{A}H_{000\mu} = J_{1} K_\mu - a_{000 \mu} \dot{\gamma}
\end{equation*}
as $\dot{\gamma}$ is a null function of $\mathcal{A}$ defined on $C_T^1(\mathbb{R},\mathbb{R}^n)$ with $\mu \in \{(10),(01)\}$. Consider now $\Gamma \coloneqq (\Gamma_1, \Gamma_2) \in \mathbb{R}^{1 \times 2}$ defined by $\Gamma_i \coloneqq \langle \psi^\star,J_1 e_i \rangle_T$, where $e_i$ denotes the $i$th basis vector of $\mathbb{R}^2$ for $i \in \{1,2\}$. Recalling \eqref{eq:FSC} shows that $\Gamma K_{\mu} = a_{000 \mu}$, and so we obtain $K_\mu$ and $H_{000 \mu}$ as in \eqref{eq:Kmu} and \eqref{eq:R2H0muborder}. Collecting the $\xi_1 \beta$-terms give the singular equations
\begin{align}
\begin{split} \label{eq:PDNSH100mu}
    -\mathcal{A}H_{10010} &= B(H_{00010},\varphi_1) + A_1(\varphi_1,K_{10}) - a_{00010}\dot{\varphi}_1 - \varphi_1, \\
    -\mathcal{A}H_{10001} &= B(H_{00001},\varphi_1) + A_1(\varphi_1,K_{01}) - a_{00001} \dot{\varphi}_1,
\end{split}
\end{align}
as $\varphi_1$ is a null function of $\mathcal{A}$ defined on $C_{\flipT}^1(\mathbb{R},\mathbb{R}^n)$. Introduce the linear operators $\Omega_{1,2}$ as in \eqref{eq:Omega12} and consider $Q \coloneqq (Q_1,Q_2) \in \mathbb{R}^{1 \times 2}$ with $Q_j \coloneqq \langle \varphi_1^\star, \Omega_j(\varphi_1) \rangle_T$. Then, \eqref{eq:PDNSH100mu} is solvable whenever $Q U_{10} = 1$ and $QU_{01} = 0$, where $U_\mu = (a_{000\mu}, \delta_\mu)^{\mathrm{T}} \in \mathbb{R}^{2 \times 1}$ for $\mu \in \{(10),(01)\}$. Note that any solution to this system must be of the form \eqref{eq:R2adeltasigma} for constants $\sigma_{\mu} \in \mathbb{R}$ that will be determined later. This allows us to solve \eqref{eq:PDNSH100mu} as
\begin{align*}
    H_{10010} &=  a_{00010}\mathcal{A}_0^{\inv} \Omega_1(\varphi_1)+ \delta_{10} \mathcal{A}_0^{\inv} \Omega_2(\varphi_1) - \mathcal{A}_0^{\inv} \varphi_1, \\
    H_{10001} &= a_{00001}\mathcal{A}_0^{\inv}\Omega_1(\varphi_1) + \delta_{01} \mathcal{A}_0^{\inv} \Omega_2(\varphi_1).
\end{align*}
To determine the remaining constants, we collect the $\xi_2 \beta$-terms yielding the singular equations
\begin{align*}
    (i\omega_0 I - \mathcal{A})H_{01010} &= B(H_{00010},\varphi_2) + A_{1}(\varphi_2,K_{10}) - a_{00010} \dot{\varphi}_2 - i \omega_{10}\varphi_2, \\
    (i\omega_0 I - \mathcal{A})H_{01001} &= B(H_{00001},\varphi_2) + A_{1}(\varphi_2,K_{01}) - a_{00001} \dot{\varphi}_2 - (1+i\omega_{01}) \varphi_2,
\end{align*}
as $\varphi_2$ is a null function of $i\omega_0 - \mathcal{A}$ defined on $C_T^1(\mathbb{R},\mathbb{C}^n)$. Note that these equations can be written as
\begin{align*}
    (i\omega_0 I - \mathcal{A})H_{01010} &= a_{00010}\Omega_1(\varphi_2) + \delta_{10} \Omega_2(\varphi_2) - i \omega_{10} \varphi_2, \\
    (i\omega_0 I - \mathcal{A})H_{01001} &= a_{00001}\Omega_1(\varphi_2) + \delta_{01} \Omega_2(\varphi_2) - (1+i \omega_{01}) \varphi_2.
\end{align*}
The \eqref{eq:FSC} implies that
\begin{align*}
    \omega_{10} &= - (a_{00010}\langle \varphi_2^\star,\Omega_1(\varphi_2) \rangle_T + \delta_{10} \langle \varphi_2^\star,\Omega_2(\varphi_2) \rangle_T) i, \\
    \omega_{01} &= - (a_{00001}\langle \varphi_2^\star,\Omega_1(\varphi_2) \rangle_T + \delta_{01} \langle \varphi_2^\star,\Omega_2(\varphi_2) \rangle_T - 1) i.
\end{align*}
Separating $\omega_\mu$ into its real and imaginary part and recalling that $\omega_\mu \in \mathbb{R}$, we obtain
\begin{align*}
    a_{00010} \Re \langle \varphi_2^\star,\Omega_1(\varphi_2) \rangle_T + \delta_{10} \Re \langle \varphi_2^\star,\Omega_2(\varphi_2) \rangle_T &= 0, \\
    a_{00001} \Re\langle \varphi_2^\star,\Omega_1(\varphi_2) \rangle_T + \delta_{01} \Re \langle \varphi_2^\star,\Omega_2(\varphi_2) \rangle_T&= 1.
\end{align*}
Recalling \eqref{eq:R2adeltasigma} and solving the system above for $\sigma_\mu$, we eventually obtain
\begin{equation*}
    \sigma_{10} = -\frac{Q_1R_1 + Q_2 R_2}{(Q_1^2 + Q_2^2)(Q_1R_2 - Q_2R_1)}, \quad \sigma_{01} = \frac{1}{Q_1 R_2 - Q_2 R_1},
\end{equation*}
where $R_j \coloneqq \Re \langle \varphi_2^\star,\Omega_j(\varphi_2) \rangle_T$ for $j \in \{1,2\}$. Assuming $\Gamma_1^2+\Gamma_2^2\neq 0$, so that the orthogonal frame in \eqref{eq:Kmu} is well-defined, the coefficients $\sigma_\mu$ are uniquely determined whenever $Q_1R_2-Q_2R_1\neq 0$, which also implies $Q_1^2+Q_2^2\neq 0$. Since $\det DK(0)=\sigma_{01}$, the transversality condition at the PDNS bifurcation, under this assumption, is precisely $Q_1R_2-Q_2R_1\neq 0$.

\subsubsection{PDNS predictors}
To approximate the secondary Neimark-Sacker (NS2) curve in the parameter plane, we substitute the expressions for $\beta$ from \eqref{eq:PDNSNSpred} into the second equation in \eqref{eq:alphaKbeta}:
\begin{equation*}
    \alpha_{\text{NS2}}^\varepsilon = -(b_{30000}K_{10} + \Re(c_{21000}) K_{01})\varepsilon + \mathcal{O}(\varepsilon^2).
\end{equation*}
To obtain the secondary cycle $\gamma_{\text{NS2}}$ in state space on NS2, we evaluate \eqref{eq:PDNSH} at $(\xi,\beta)$ specified in \eqref{eq:PDNSNSpred}:
\begin{equation*}
    \gamma_{\text{NS2}}^\varepsilon(\tau) = \gamma(\tau) + \varphi_1(\tau) \varepsilon^{1/2} + \bigg( \frac{1}{2}H_{20000}(\tau) - b_{30000}H_{00010}(\tau) - \Re(c_{21000})H_{00001}(\tau)  \bigg)\varepsilon + \mathcal{O}(\varepsilon^{3/2}),
\end{equation*}
where the relation between $\tau$ and $t$ on NS2 is given by
\begin{equation*}
      t_{\text{NS2}}^\varepsilon(\tau) = \tau\big[1 - (a_{20000} - a_{00010}b_{30000} - \Re(c_{21000})a_{00001})\varepsilon\big] + \mathcal{O}(\varepsilon^2), \quad \tau \in [0,2T].
\end{equation*}
By truncating these expansions after first order, we obtain an approximation of $\alpha_{\text{NS2}}^\varepsilon$ and $\gamma_{\text{NS2}}^\varepsilon(t)$ for $t \in [0, T_{\text{NS2}}^\varepsilon]$ with period $T_{\text{NS2}}^\varepsilon = t_{\text{NS2}}^\varepsilon(2T)$.

\section{Implementation and examples} \label{sec:implementationandexamples}
The numerical implementation of the formulas derived in the previous section involves evaluating integrals of scalar functions over the interval $[0, T]$ and solving boundary-value problems with integral constraints. These tasks can be performed using standard continuation software such as \verb|MatCont| or \verb|BifurcationKit|. In particular, these packages compute periodic solutions of \eqref{eq:ODE} via orthogonal collocation with piecewise-polynomial approximations applied to the resulting BVPs \cite{Boor1973, Ascher1995}.

In our computational scheme, the five codim 2 points are detected along primary codim 1 branches with prescribed accuracy, after which the critical and parameter-related normal form coefficients are computed to numerically verify the nondegeneracy and transversality conditions. Provided these conditions are satisfied, the resulting asymptotic unfolding constructs a branch switching predictor $(\alpha^\varepsilon, T^\varepsilon, \gamma^\varepsilon) \in \mathbb{R}^2 \times \mathbb{R}_+\times C^{k}([0, T^\varepsilon], \mathbb{R}^n) $ parameterized by a small parameter $\varepsilon > 0$. Discretizing the $T^\varepsilon$-periodic cycle $\gamma^\varepsilon$ via orthogonal collocation yields a proper finite-dimensional approximation $\gamma_N^\varepsilon \in \mathbb{R}^N$ for some sufficiently large $N \in \mathbb{N}$. For a suitable $\varepsilon > 0$, the discretized predictor $(\alpha^\varepsilon, T^\varepsilon, \gamma_N^\varepsilon)$ falls within the local basin of attraction of the Newton corrector of the associated discretized (minimally) extended system \cite{Govaerts2005}. Newton iterations then converge to a discretization of the secondary bifurcation branch within the preselected tolerance, providing a valid starting point for tracing the secondary codim 1 branch using standard techniques such as pseudo-arclength or Moore-Penrose continuation.
All cycle bifurcations in the following examples were initially computed using 40 mesh intervals and 4 collocation points per interval, and the corresponding nondegeneracy and transversality conditions were verified numerically. Setting the predictor parameter to $\varepsilon=0.01$ led to immediate convergence of the Newton corrector in all cases.

\subsection{The Lorenz-84 System}
In 1984, Lorenz proposed a meteorological model to describe atmospheric circulation \cite{Lorenz1984}:
\begin{equation} \label{eq:Lorenz84}
    \begin{dcases}
        \dot{x} = -y^2-z^2 - ax + aF, \\
        \dot{y} = xy - bxz -y + G, \\
        \dot{z} = bxy + xz - z,
    \end{dcases}
\end{equation}
where $(a,b,F,G) \in \mathbb{R}^4$ are parameters. We fix $(a,b) = (1/4,4)$ so that $(G,F)$ are the unfolding parameters. Here, $x$ models the intensity of a baroclinic wave, and $y$ and $z$ are the sine and cosine coefficients of this wave. An extensive bifurcation analysis of equilibria and cycles of \eqref{eq:Lorenz84} was carried out in \cite{Shilnikov1995, Veen2003, Witte2013}, where several codim 1 bifurcation curves of equilibria and cycles were continued, and where some codim 2 bifurcation points of equilibria and cycles were analyzed using critical normal form analysis.

\begin{figure}[H]
    \centering
    \includegraphics[width=0.95\textwidth]{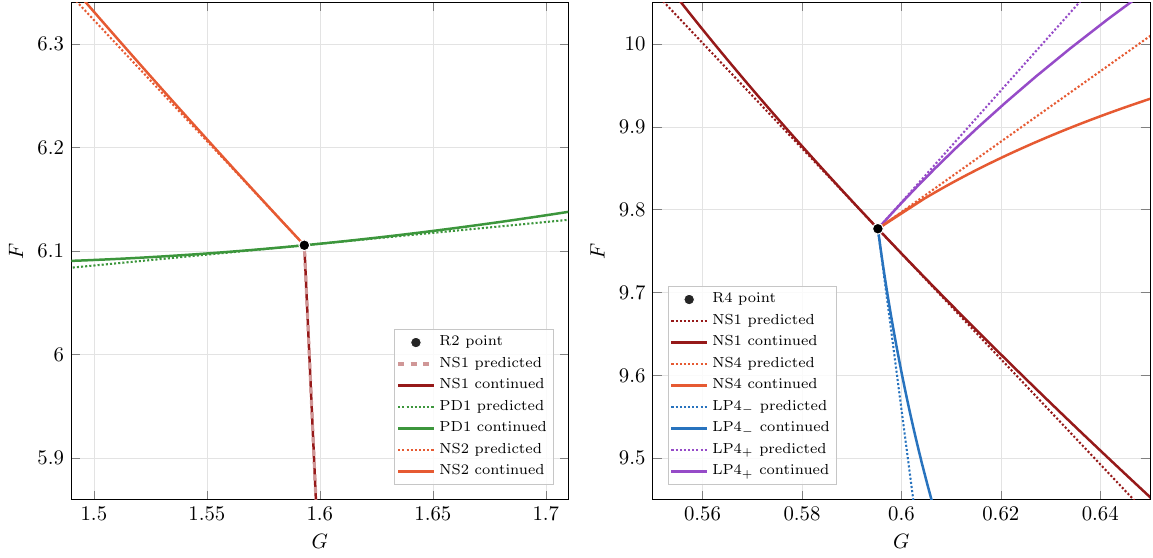}
    \caption{Bifurcations diagram of \eqref{eq:Lorenz84} with unfolding parameters $(G,F)$ near two strong resonances. Left, predicted and continued primary Neimark-Sacker (NS1) and period-doubling (PD1) curves, along with the secondary double-period Neimark-Sacker (NS2) curve emanating from the R2 point. Right, a predicted and continued primary Neimark-Sacker (NS1) curve, alongside secondary quadruple-period fold (LP4$_{\pm}$) and Neimark-Sacker (NS4) curves emanating from the R4 point.}
    \label{fig:R2R4}
\end{figure}

The analysis of local bifurcations in \eqref{eq:Lorenz84} typically starts with the computation of a fold and Hopf bifurcation curve of equilibria. For this particular system, these curves can be determined explicitly, and intersect at a generic zero-Hopf (ZH) point at $(G, F) \approx (1.684, 1.683)$; see \cite[Example 8.4]{Kuznetsov2023a} for further details. An analysis of the normal form coefficients at this ZH point reveals the existence of a subcritical primary NS curve (NS1) that can be continued using the predictors developed in \cite[Section 2.3.2]{Kuznetsov2008}. Along this curve, the critical complex conjugate Floquet multipliers on the unit circle eventually coalesce at \(-1\), giving rise to a nondegenerate R2 bifurcation at $(G, F) \approx (1.593, 6.106)$ since the critical normal form coefficients read $b_{100} \approx -0.633 \neq 0$ and $b_{200} \approx 0.179 \neq 0$. Following \cref{subsec:R2}, an inspection of the parameter-related coefficients at the R2 point shows that the transversality condition holds, and thus this bifurcation unfolds as described in \cref{subsec:R2NF}. Since $b_{100} < 0$, it follows that a secondary NS curve (NS2) emanates from the R2 point. Using the predictors derived in \cref{subsec:R2}, we can continue this curve in the parameter plane and simultaneously track the corresponding nonhyperbolic cycle in state space. The computed results are further validated by observing that the predictors for the NS1 curve and the transversally intersecting PD1 curve emanating from the same R2 point are indeed tangent to their continuations; see the left panel in \cref{fig:R2R4}. 

\begin{figure}[ht!]
    \centering
    \includegraphics[width=0.95\textwidth]{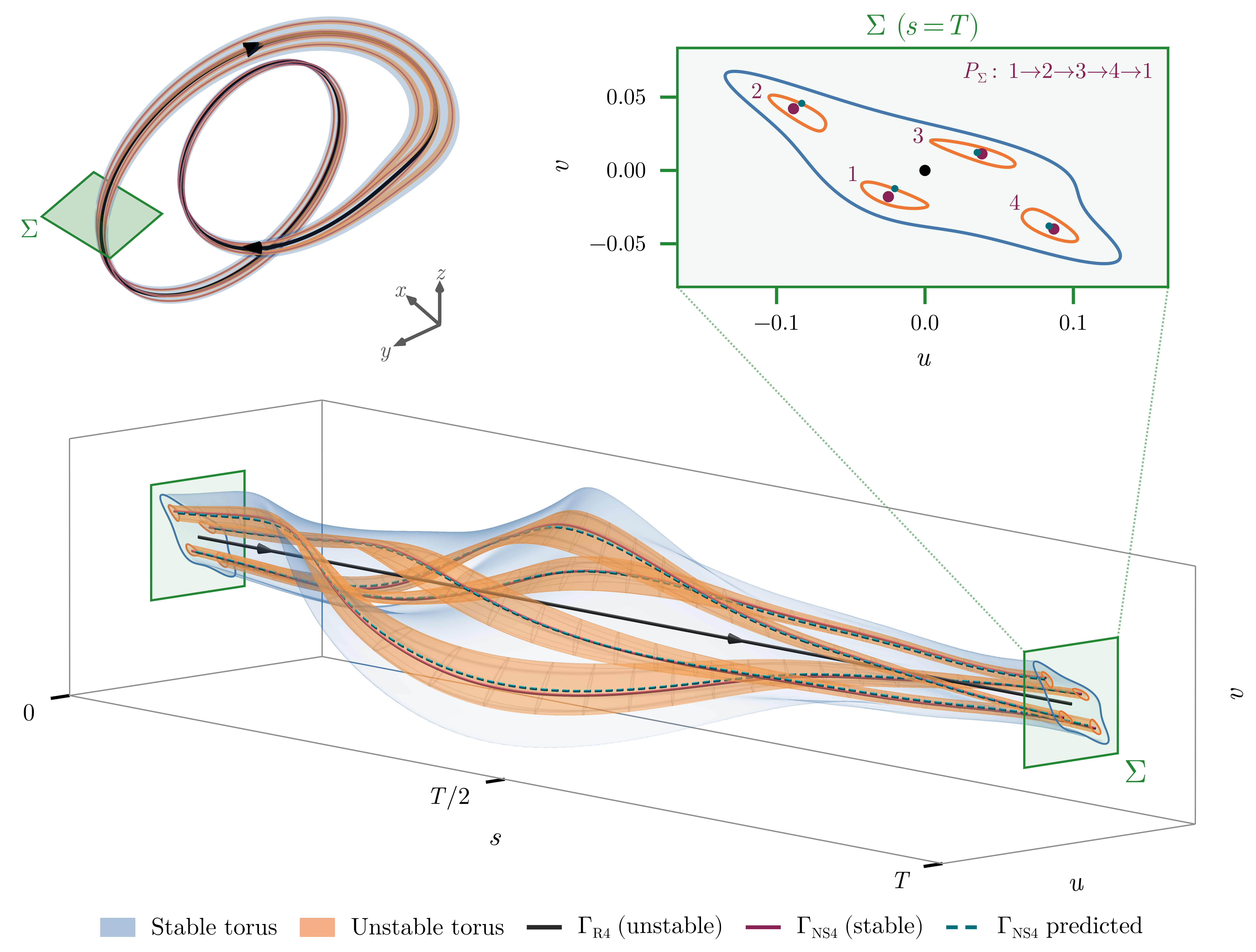}
    \caption{Invariant sets of \eqref{eq:Lorenz84} at $(G,F)\approx(0.599,9.792)$, in the vicinity of the R4 point and close to both the NS1 and NS4 bifurcation curves. The continuation of the critical R4 cycle $\Gamma$ to these parameter values yields an unstable cycle $\Gamma_{\mathrm{R4}}$ with period $T \approx 2.797$. The quadruple-period cycle $\Gamma_{\mathrm{NS4}}$ of approximated period $4T \approx 11.208$ is stable and surrounded by an unstable invariant torus, while a stable invariant torus encloses both. The dashed green curve represents a prediction of $\Gamma_{\mathrm{NS4}}$ obtained by evaluating $\gamma_{\mathrm{NS4}}^{\varepsilon}$ from \cref{subsec:R4} at $\varepsilon=2\cdot10^{-3}$. Top left: the four invariant sets in state space, with the section $\Sigma$ normal to $\Gamma_{\mathrm{R4}}$; the arrows indicate the direction of the flow. Top right: the intersections with $\Sigma$ in orthonormal coordinates $(u,v)$ centered around $\Gamma_{\mathrm{R4}}$, together with the predicted points $\gamma_{\text{NS4}}^\varepsilon(lT)$ for $l \in \{1,2,3,4\}$. The Poincaré map $P_\Sigma$ permutes these four points as $1 \to 2 \to 3 \to 4 \to 1$. Bottom: the same sets unrolled along $\Gamma_{\mathrm{R4}}$, where $s$ is the phase along $\Gamma_{\mathrm{R4}}$ in time units, and $(u,v)$ are the coordinates in the plane normal to $\Gamma_{\mathrm{R4}}$ at phase $s$. Both end faces lie in $\Sigma$, and the face $s = T$ is the section shown top right.}
    \label{fig:NS4torus}
\end{figure}

Continuing the established NS2 curve uncovers various strong resonance bifurcations. Specifically, a nondegenerate R4 point is detected along this curve at $(G,F) \approx (0.595, 9.777)$ with critical normal form coefficients $b_{100} \approx -0.015 - 0.135i \neq 0$ and $b_{200} \approx -0.027 - 0.041 i \neq 0$. This gives $A(0) \approx -0.308 - 2.753i$, resulting in $\Delta_1 \approx 6.674 > 0$ and $\Delta_2 \approx 1.602 > 0$. Following \cref{subsec:R4}, an inspection of the parameter-related coefficients at the R4 point shows that the transversality condition holds, and thus this bifurcation unfolds as described in \cref{subsec:R4NF}. Consequently, there exist two secondary fold half-lines (LP4$_{\pm}$) and a secondary subcritical ($\mathrm{Re}(A(0)) < 0$) Neimark-Sacker curve (NS4), both corresponding to quadruple-period cycles. These results are further validated by observing that the predictor for the supercritical NS1 curve (the continued NS2 curve from the R2 point) is indeed tangent to its continuation; see the right panel in \cref{fig:R2R4}. To illustrate the resulting dynamics in state space, \cref{fig:NS4torus} shows the invariant sets at $(G,F)\approx(0.599,9.792)$, in the vicinity of the R4 point and close to both the NS1 and NS4 bifurcation curves. The stable and unstable invariant tori in this figure were numerically approximated by forward and backward numerical integration, respectively.

\subsection{Four-dimensional Lorenz-like system}
We consider the following four-dimensional extension of the classical Lorenz system: 
\begin{equation} \label{eq:LorenzLike} 
\begin{dcases} 
    \dot{x} = \sigma(y-x), \\ 
    \dot{y} = x(\rho-z)-y, \\ 
    \dot{z} = xy-\beta z+\mu w, \\
    \dot{w} = -\mu z-\beta w, 
\end{dcases} 
\end{equation} 
where $(\sigma,\beta,\rho,\mu) \in \mathbb{R}^4$ are nonnegative parameters. System \eqref{eq:LorenzLike} extends the classic three-dimensional Lorenz system \cite{Lorenz1963} by including the additional parameter $\mu$ and variable $w$, as proposed by Shilnikov et al. in \cite{Shilnikov2001}. We fix $(\sigma,\beta)=(10,8/3)$ at their classical Lorenz values, so that $(\rho,\mu)$ are the unfolding parameters. An extensive bifurcation analysis of \eqref{eq:LorenzLike} was carried out in \cite{PatinoEcheverria2026, PatinoEcheverria2026a}, where several codim 1 bifurcation curves of symmetric and asymmetric cycles were continued, and various codim 2 cycle bifurcation points were detected. 

\begin{figure}[H]
    \centering
    \includegraphics[width=0.95\textwidth]{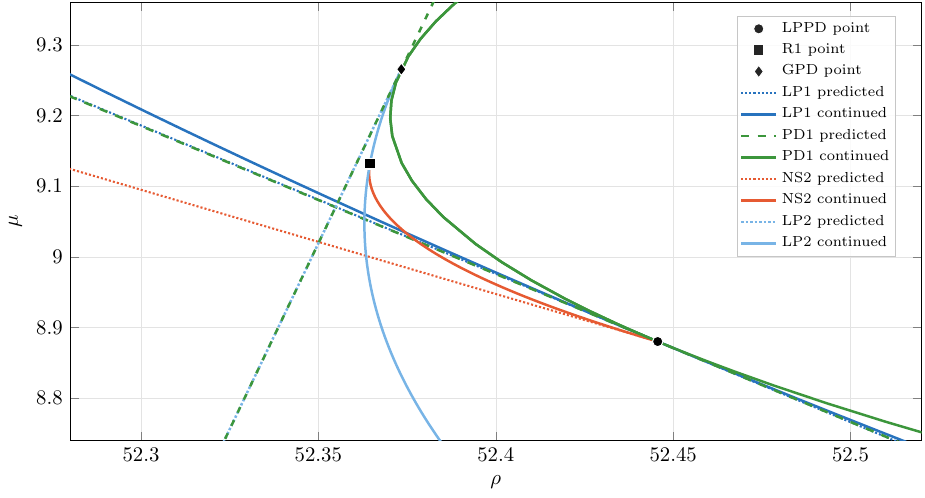}
    \caption{Bifurcation diagram of \eqref{eq:LorenzLike} with unfolding parameters $(\rho,\mu)$ near a LPPD and GPD point. Predicted and continued primary fold (LP1) and period-doubling (PD1) curves, alongside the secondary double-period supercritical Neimark-Sacker (NS2) curve emanating from the LPPD point and the secondary double-period fold (LP2) curve emanating from the GPD point.}
    \label{fig:LPPD}
\end{figure}

In particular, an asymmetric cycle undergoing a nondegenerate LPPD bifurcation was detected in \cite[Section 3.2]{PatinoEcheverria2026a} at $(\rho,\mu) \approx (52.446,8.880)$ since $b_{2000} \approx 5.882 \neq 0, b_{0200} \approx -1.2910 \cdot 10^{-5} \neq 0$ and $c_{1100} \approx 39.625 \neq 0$. Following \cref{subsec:foldflip}, an inspection of the parameter-related coefficients at the LPPD point shows that the transversality condition holds, and thus this bifurcation unfolds as described in \cref{sec:LPPDNF}. Since $b_{0200}c_{1100} < 0$ and $C_{\text{NS2}} \approx -0.284 < 0$, it follows that a supercritical secondary NS curve (NS2) emanates from the LPPD point. Using the predictors derived in \cref{subsec:foldflip}, we can continue this curve in the parameter plane and track the corresponding nonhyperbolic cycle in state space. The computed results are further validated by observing that the predictors for the LP1 curve and the tangential PD1 curve emanating from the same LPPD point are indeed tangent to their continuations; see \cref{fig:LPPD}. 

The continued NS2 curve terminates at a 1:1 resonance point (R1) of the double-period cycle at $(\rho,\mu) \approx (52.365, 9.132)$, where its critical complex conjugate Floquet multipliers on the unit circle coalesce at $1$. A fold curve of double-period cycles (LP2) passes through this R1 point and ends on PD1 at a GPD point at $(\rho,\mu) \approx (52.373, 9.265)$. This GPD point can also be detected by tracking the critical normal form coefficient along the computed PD1 curve and observing where it vanishes. Using a refined discretization with 60 mesh intervals, we obtain $b_{100}\approx-3.138\cdot10^{-6}$, with consistent results upon further refinement to 80 mesh intervals, providing numerical evidence that the GPD point is nondegenerate. An inspection of the parameter-dependent coefficients at this point confirms that the transversality condition is satisfied, so the bifurcation unfolds as described in \cref{subsec:GPDNF}. Consequently, a secondary fold bifurcation curve of double-period cycles emanates from the GPD point, which is precisely LP2. This identification is further supported by the tangency of the LP2 predictor derived in \cref{subsubsec:GPDpred} to the numerically continued LP2 curve. Likewise, the predictors for the PD1 curve emanating from the GPD point are tangent to the corresponding numerical continuation; see \cref{fig:LPPD}.

\subsection{Six-dimensional hyperchaotic system of a memristor}
Recently, Yu et al. proposed a six-dimensional multistable memristive hyperchaotic system \cite{Yu2025}:
\begin{equation} \label{eq:6DMemristor}
\begin{dcases}
\dot{z}_1 = a(z_2 - z_1) + z_2 z_3 + z_4, \\
\dot{z}_2 = z_1(b - z_3) + c z_4, \\
\dot{z}_3 = z_1^2 + z_1 z_2 - d z_3, \\
\dot{z}_4 = -z_2 + z_6, \\
\dot{z}_5 = z_6 - z_5 + k (m + 3n z_6^2) z_4, \\
\dot{z}_6 = -z_4,
\end{dcases}
\end{equation}
\begin{figure}[b!]
    \centering
    \includegraphics[width=0.95\textwidth]{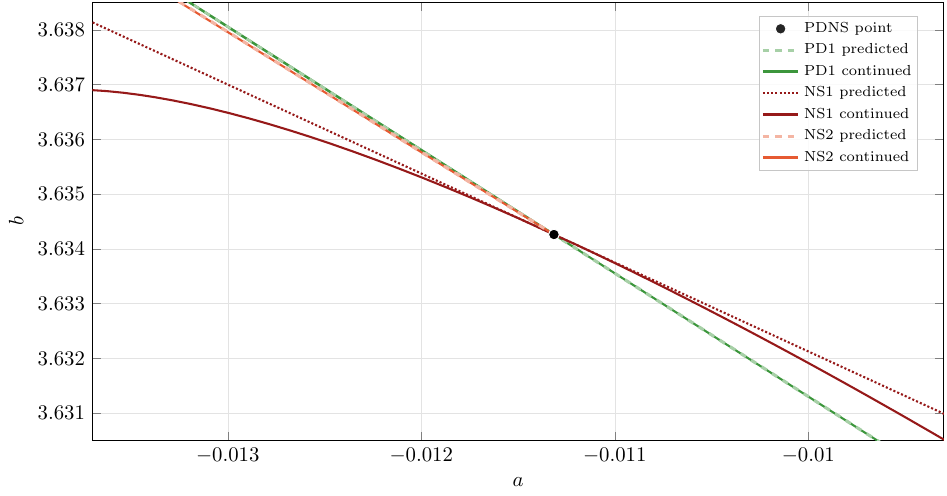}
    \caption{Bifurcation diagram of \eqref{eq:6DMemristor} with unfolding parameters $(a,b)$ near a PDNS point. Predicted and continued primary period-doubling (PD1) and Neimark-Sacker (NS1) curves, alongside the secondary double-period subcritical Neimark-Sacker (NS2) curve emanating from the PDNS point.}
    \label{fig:PDNS}
\end{figure}
where $(a,b,c,d) \in \mathbb{R}^4$ are the primary control parameters, and the memductance parameters $(k,m,n) = (1,0.1,0.01)$ are fixed. Here, $z_1, \dots, z_4$ denote the state variables of the core oscillator system, while $z_5$ and $z_6$ represent the internal variable and the flux coupling of the memristive device, respectively. We fix $(c,d) = (2,5)$ so that $(a,b)$ are the unfolding parameters. A preliminary bifurcation analysis of \eqref{eq:6DMemristor} was conducted in \cite{Yu2025}, where the equilibrium points, Lyapunov exponents, and coexisting multistable hyperchaotic attractors were investigated. In particular, a primary period-doubling (PD1) and Neimark-Sacker (NS1) bifurcation curve intersect transversally, leading to a PDNS point at $(a,b) \approx (-0.011, 3.634)$ without strong resonances since the critical cycle has period $T \approx 2.401$ and angular frequency $\omega_0 \approx 0.219$. This bifurcation is nondegenerate since $b_{30000} \approx 0.397 \neq 0$, $b_{11100} \approx 0.023 \neq 0$, $\Re(c_{21000}) \approx -0.393 \neq 0$ and $\Re(c_{02100}) \approx 0.002 \neq 0$. Following \cref{subsec:PDNSnormalization}, an inspection of the parameter-related coefficients at the PDNS point shows that the transversality condition holds, and thus this bifurcation unfolds as described in \cref{subsec:PDNSNF}. Since $C_{\text{NS2}} \approx 2.457 \cdot 10^{-2} > 0$, it follows that a subcritical secondary NS curve (NS2) emanates from the PDNS point. Using the predictors derived in \cref{subsec:PDNSnormalization}, we can continue this curve in the parameter plane and track the corresponding nonhyperbolic cycle in state space. The computed results are further validated by observing that the predictors for the PD1 curve and the transversally intersecting NS1 curve emanating from the same PDNS point are indeed tangent to their continuations; see \cref{fig:PDNS}.

\section{Conclusion and outlook}
We derived and implemented explicit computational formulas for the normal form coefficients needed to initialize all secondary codim 1 cycle bifurcation curves emanating from the generic codim 2 generalized period-doubling (GPD), 1:2 resonance (R2), 1:4 resonance (R4), fold-flip (LPPD), and flip-Neimark-Sacker (PDNS) points in \eqref{eq:ODE}. This paper completes the development of efficient methods for all local codim 1 and 2 bifurcations of limit cycles in finite-dimensional ODEs. The effectiveness of our methods has been demonstrated through applications on various models. Our derived formulas are implemented in the well-known \verb|MATLAB| numerical bifurcation analysis package \verb|MatCont| \cite{Dhooge2003, Dhooge2008, Liessi2026}, but also in the open-source \verb|Julia| package \verb|PeriodicSwitchingODEs| \cite{PeriodicSwitchingODEs} that is compatible with \verb|BifurcationKit| \cite{Veltz2020}. 

We note that, unlike the five codim 2 cycle bifurcations in this paper, the 1:3 resonance (R3) generically gives rise to a secondary curve of triple-period hyperbolic cycles of saddle type (neutral saddles); see \cite[Section 3.3.3]{Kuznetsov2019}. Although this curve does not correspond to a codim 1 bifurcation, its continuation may provide a route to a genuine Neimark-Sacker bifurcation curve, for instance, via an R1 or R2 bifurcation. The present work does not derive a predictor for this neutral-saddle curve. However, such a predictor can be constructed within the same periodic normalization framework, and implemented in a manner analogous to the predictors for the secondary NS curves considered here. We now turn to three important directions for future research:

(1) Along a Neimark-Sacker bifurcation curve, the critical Floquet multipliers $\exp(\pm 2\pi \mu(\alpha)i)$ move continuously along the unit circle as the parameter $\alpha$ varies. If $\mu(\alpha)=p/q\in(0,1/2]$ is rational, with $p$
and $q$ coprime, then the Neimark-Sacker bifurcation at $\alpha$ is said to be \emph{$p\!:\!q$-resonant}. We focused in this paper on the primary and secondary cycles emanating from two strongly resonant bifurcation points $(q\in\{1,2,3,4\})$, namely the 1:2-resonant (R2) and 1:4-resonant (R4) cases. For $q\geq 5$, the Neimark-Sacker bifurcation is \emph{weakly resonant}. Although such bifurcations are often treated in the literature as special cases of the codim 1 Neimark-Sacker
bifurcation, a proper unfolding in fact requires two parameters
\cite{Arnold1988, Kuznetsov2019, Broer2010}. As in the R4 case, two nondegenerate secondary fold curves (LP$q_{\pm}$) of $q$-tuple period emanate from the weakly $p\!:\!q$-resonant bifurcation point, forming a so-called \emph{Arnold tongue}
\cite{Arnold1988,Broer2003}. Within this tongue, phase locking occurs, a phenomenon with numerous applications across the sciences. Consequently, it would be of interest to derive the corresponding analytical formulas and implement predictors for such Arnold tongues in \eqref{eq:ODE}, although several technical difficulties remain.

(2) A natural next step is to extend this work to infinite-dimensional dynamical systems for which a periodic finite-dimensional center manifold theorem applies. For example, in the context of classical delay differential equations (DDEs) \cite{Diekmann1995, Hale1993, Bosschaert2020}, it was recently shown in \cite{Article1} that a critical periodic smooth finite-dimensional center manifold exists near a nonhyperbolic cycle. Based on this result, critical normal forms were derived in \cite{Article2} and explicit computational formulas for all codim 1 cycle bifurcations (fold, period-doubling, and Neimark-Sacker) were derived in \cite{Article3}. These formulas are implemented in the open-source \verb|Julia| software package \verb|PeriodicNormalizationDDEs| \cite{Bosschaert2024c}, which is compatible with \verb|BifurcationKit| \cite{Veltz2020}.

(3) To extend two-parameter bifurcation analysis of ODEs (and DDEs) beyond local bifurcations of equilibria and limit cycles, one needs special methods to switch towards codim 1 bifurcation curves of tori, homo- and heteroclinic orbits rooted at certain codim 2 points. Very recently, this task has been accomplished for switching towards the saddle homoclinic curve rooted at the generic and transcritical codim 2 Bogdanov-Takens (BT) point \cite{Bosschaert2024, Bosschaert2024a}. The next natural step in this direction is to derive a predictor for the saddle homoclinic curve rooted at the codim 2 zero-Hopf (ZH) and Hopf-Hopf (HH) point; see \cite{Champneys2004, Dumortier2013, Baldoma2020, Gaspard1993} for some results in this direction. Similar remarks apply to quasiperiodic bifurcations of invariant tori, although their treatment is more involved and requires the development of new computational techniques \cite{Moore2008, Jorba2001, Schilder2005, Schilder2006}.

\section*{Acknowledgments}
The authors would like to thank Dr. Hil Meijer (University of Twente) and Prof. Peter de Maesschalck (Hasselt University) for helpful discussions and suggestions.

\appendix
\crefalias{section}{appendix}
\crefalias{subsection}{appendix}

\section{Derivation of the periodic parameter-dependent normal forms} \label{appendix:derivation periodic}

In this section of the appendix, we derive the periodic parameter-dependent normal forms for the five codim 2 cycle bifurcations discussed in \cref{sec:normal forms codim 2}. This is achieved by successively applying \cref{thm:normalformI} and \cref{thm:normalformII} to each bifurcation under consideration. To carry out these derivations, we impose nondegeneracy and transversality conditions on the system, which are necessary to enable the required transformations. These conditions precisely define which systems are considered \emph{generic}. Let us remark that the derivation of the critical normal forms for these bifurcations has already been carried out in \cite[Section III.2]{Iooss1999} and \cite[Appendix A]{DellaRossa2011}, which is an extended arXiv version of \cite{Witte2013}.

\subsection{GPD normal form} \label{sec:appendixgenflip}
At the GPD bifurcation, it follows that $\tilde{M}_0 = 0$. \cref{thm:normalformI} tells us that the maps $p$ and $P$, that are $2T$-periodic in the first component, must satisfy
\begin{alignat*}{3}
        \frac{\partial}{\partial \tau} p(\tau,\xi,\alpha) &= 0, \quad \quad  p(\tau+T,\xi,\alpha) &&= p(\tau,-\xi,\alpha), \\
        \frac{\partial}{\partial \tau} P(\tau,\xi,\alpha) &= 0,  \quad P(\tau+T,-\xi,\alpha) &&= -P(\tau,\xi,\alpha).
\end{alignat*}
Hence, $p$ is an even polynomial in $\xi$, $P$ is an odd polynomial in $\xi$, and both are independent of $\tau$:
\begin{align*}
    p(\xi,\alpha) = a_0(\alpha) + a_1(\alpha) \xi^2 + a_2(\alpha)\xi^4 + \mathcal{O}(\xi^6), \quad P(\xi,\alpha) = \tilde{b}_1(\alpha) \xi + \tilde{b}_2(\alpha)\xi^3 + \tilde{b}_3(\alpha)\xi^5 + \mathcal{O}(\xi^7).
\end{align*}
To express $\xi$ as a function of $t$ instead of $\tau$, we apply the chain rule and obtain eventually
\begin{equation*}
    \begin{dcases}
        \dot{\tau} = 1 + a_0(\alpha) + a_1(\alpha) \xi^2 + a_2(\alpha)\xi^4 + \mathcal{O}(\xi^6), \\
        \dot{\xi} = {\beta}_1(\alpha) \xi + {\beta}_2(\alpha)\xi^3 + {b}_1(\alpha)\xi^5 + \mathcal{O}(\xi^7),
    \end{dcases}
\end{equation*}
where the $\mathcal{O}$-terms are $2T$-periodic in $\tau$ and depend smoothly on $\alpha$. If we repeat the calculations above at criticality ($\alpha = 0$), we obtain that $a_0(0) = \beta_1(0) = \beta_2(0) = 0$. This bifurcation is nondegenerate if $b_{1}(0) \neq 0$ and the transversality condition is satisfied when the map $\alpha \mapsto (\beta_1(\alpha),\beta_2(\alpha))$ is regular at $\alpha = 0$. In that case, we can introduce new unfolding parameters $\beta = (\beta_1,\beta_2)$ to obtain \eqref{eq:genflip}.

\subsection{R2 normal form} \label{sec:appendixR2}
At the R2 bifurcation, it follows that $[\tilde{M}_0]_{12} = 1$ while all other entries of $\tilde{M}_0 \in \mathbb{R}^{2 \times 2}$ are zero. \cref{thm:normalformI} tells us that the maps $p$ and $P = (P^{(1)},P^{(2)})$, that are $2T$-periodic in the first component, must satisfy
\begin{alignat*}{3}
        \frac{\partial}{\partial \tau} p(\tau,\xi,\alpha) - \frac{\partial}{\partial \xi}p(\tau,\xi,\alpha) \tilde{M}_0 ^\star\xi &= 0, \quad \quad  p(\tau+T,\xi,\alpha) &&= p(\tau,-\xi,\alpha), \\
        \frac{\partial}{\partial \tau} P(\tau,\xi,\alpha) + \tilde{M}_0^\star P(\tau,\xi,\alpha) - \frac{\partial}{\partial \xi} P(\tau,\xi,\alpha)\tilde{M}_0^\star \xi &= 0,  \quad P(\tau+T,-\xi,\alpha) &&= -P(\tau,\xi,\alpha).
\end{alignat*}
Expanding these $2T$-periodic maps in Fourier series with
frequencies $\pi l/T$ and coefficients $p_l(\xi,\alpha)$
and $P_l(\xi,\alpha)$, respectively, we obtain for any $l \in \mathbb{Z}$ the following system of differential equations:
\begin{gather*}
    \frac{\partial}{\partial \xi_2}p_l(\xi_1,\xi_2,\alpha) = \frac{\pi l i}{T \xi_1} p_l(\xi_1,\xi_2,\alpha), \qquad 
    \frac{\partial}{\partial \xi_2}P_l^{(1)}(\xi_1,\xi_2,\alpha) = \frac{\pi l i}{T \xi_1} P_l^{(1)}(\xi_1,\xi_2,\alpha), \\
    \frac{\partial}{\partial \xi_2}P_l^{(2)}(\xi_1,\xi_2,\alpha) = \frac{1}{\xi_1} \bigg(\frac{\pi l i}{T} P_l^{(2)}(\xi_1,\xi_2,\alpha) + P_l^{(1)}(\xi_1,\xi_2,\alpha) \bigg).
\end{gather*}
Since $p_l,P_l^{(1)}$ and $P_l^{(2)}$ are polynomials for all $l \in \mathbb{Z}$, it is clear that these are trivial whenever $l \neq 0$. Hence, it follows from the Fourier expansions that the polynomials are independent of $\tau$, and the polynomials $p_0$ and $P_{0}^{(1)}$ are independent of $\xi_2$. From the conditions above, it follows that the polynomial $p_0$ is even in $\xi_1$, while the polynomials $P_0^{(1)}$ and $P_0^{(2)}$ are odd. Hence, these take the form
\begin{equation*}
    p_0(\xi_1,\alpha) = \phi_0(\xi_1^2,\alpha), \quad  P_0^{(1)}(\xi_1,\alpha) = \xi_1\chi(\xi_1^2,\alpha), \quad P_0^{(2)}(\xi_1,\xi_2,\alpha) = \xi_2 \chi(\xi_1^2,\alpha) + \xi_1\psi(\xi_1^2,\alpha),   
\end{equation*}
where $\phi_0, \chi$ and $\psi$ are appropriate polynomials. Since the homological operator associated with $\tilde{M}_0$ has a two-dimensional kernel, we can further simplify the normal form by a near-identity change of coordinates that eliminates $P_0^{(1)}$, while preserving the polynomial structure of $P_0^{(2)}$ with modified coefficients; see \cite[Section I.1]{Iooss1999}. Hence, we can write $\tilde{P}_0^{(1)}(\xi_1,\alpha) = 0$ and $\tilde{P}_{0}^{(2)}(\xi_1,\xi_2,\alpha) = \xi_2 \phi_1(\xi_1^2,\alpha) + \xi_1\phi_2(\xi_1^2,\alpha)$, where $\phi_0, \phi_1$ and $\phi_2$ are polynomials that are at least linear in $\xi_1^2$ and $\alpha$. To express $\xi_1$ and $\xi_2$ as a function of $t$ instead of $\tau$, we apply the chain rule to obtain eventually
\begin{equation*}
    \begin{dcases}
        \dot{\tau} = 1 + a_0(\alpha) + a_1(\alpha)\xi_1^2 + \mathcal{O}(\|\xi\|^4), \\
        \dot{\xi}_1 = \xi_2 + a_0(\alpha) \xi_2 + a_1(\alpha) \xi_1^2 \xi_2 + \mathcal{O}(\|\xi\|^4), \\
        \dot{\xi}_2 = \beta_1(\alpha)\xi_1 + \beta_2(\alpha)\xi_2 + b_1(\alpha)\xi_1^3 + b_2(\alpha)\xi_1^2 \xi_2 + \mathcal{O}(\|\xi\|^4),
    \end{dcases}
\end{equation*}
where the $\mathcal{O}$-terms are $2T$-periodic in $\tau$ and depend smoothly on $\alpha$. If we repeat the calculations above at criticality ($\alpha = 0$), we obtain that $a_0(0) = \beta_1(0) = \beta_2(0) = 0$. This bifurcation is nondegenerate if $b_{1}(0) b_{2}(0) \neq 0$ and the transversality condition is satisfied when the map $\alpha \mapsto (\beta_1(\alpha),\beta_2(\alpha))$ is regular at $\alpha = 0$. In that case, we can introduce new unfolding parameters $\beta = (\beta_1,\beta_2)$ to obtain \eqref{eq:resonance2}.

\subsection{R4 normal form} \label{sec:appendixR4}
At the R4 bifurcation, it follows that $\tilde{M}_0 = \text{diag}(\frac{\pi i}{2T},- \frac{\pi i}{2T})$. 
\cref{thm:normalformI} tells us that the maps $p$ and $P$, that are $T$-periodic in the first component, must satisfy
\begin{equation*}
    \frac{\partial}{\partial \tau} p(\tau,z,\alpha) - \frac{\partial}{\partial z} p(\tau,z,\alpha) \tilde{M}_0^\star z = 0, \quad
    \frac{\partial}{\partial \tau} P(\tau,z,\alpha) + \tilde{M}_0^\star P(\tau,z,\alpha) - \frac{\partial}{\partial z} P(\tau,z,\alpha) \tilde{M}_0^\star z = 0,
\end{equation*}
with appropriate (symmetry) conditions, where $z = (z_1,\overline{z_1})$. Defining a new variable $\xi = e^{-i\frac{\pi \tau}{2T}}z_1$, it follows from \cite[Section III.3.6]{Iooss1999} that
\begin{equation*}
    \frac{\mathrm{d} \tau}{\mathrm{d}t} = \phi_0(|\xi|^2,\xi^4,\bar{\xi}^4,\alpha), \quad \frac{\mathrm{d} \xi}{\mathrm{d} \tau} = \xi \phi_1(|\xi|^2,\xi^4,\alpha) + \bar{\xi}^3 \phi_2(|\xi|^2,\bar{\xi}^4,\alpha),
\end{equation*}
where $\phi_0, \phi_1$ and $\phi_2$ are appropriate polynomials. To express $\xi$ as a function of $t$, we apply the chain rule to obtain
\begin{equation*}
    \begin{dcases}
        \dot{\tau} = 1+a_{0}(\alpha) + a_{1}(\alpha)|\xi|^2 + a_{2}(\alpha) \xi^4 + \overline{a_2}(\alpha) \bar{\xi}^4 + a_{3}(\alpha)|\xi|^4 + \mathcal{O}(|\xi|^5), \\
        \dot{\xi} = (\beta_1(\alpha) + i \beta_2(\alpha)) \xi + b_1(\alpha) \xi |\xi|^2 + b_2(\alpha) \bar{\xi}^3 + \mathcal{O}(|\xi|^5),
    \end{dcases}
\end{equation*}
where the $\mathcal{O}$-terms are $T$-periodic in $\tau$ and depend smoothly on $\alpha$. If we repeat the calculations above at criticality $(\alpha = 0)$, we obtain $a_0(0) = \beta_1(0) = \beta_2(0) = 0$. This bifurcation is nondegenerate if $b_{1}(0)b_{2}(0) \neq 0$ and the transversality condition is satisfied when the map $\alpha \mapsto (\beta_1(\alpha),\beta_2(\alpha))$ is regular at $\alpha = 0$. In that case, we can introduce new unfolding parameters $\beta = (\beta_1,\beta_2)$ to obtain \eqref{eq:R4NF}.

\subsection{LPPD normal form} \label{sec:appendixfoldflip}
At the LPPD bifurcation, it follows that $\tilde{M}_0 \in \mathbb{R}^{2 \times 2}$ is the zero matrix. \cref{thm:normalformII} tells us that the maps $p$ and $P = (P^{(1)},P^{(2)})$, that are $2T$-periodic in the first component, must satisfy
\begin{align*}
    \frac{\partial}{\partial \tau}p(\tau,\xi_1,\xi_2,\alpha) &= 0, &  p(\tau+T,\xi_1,\xi_2,\alpha) &= p(\tau,\xi_1,-\xi_2,\alpha), \\
    \frac{\partial}{\partial \tau}P^{(1)}(\tau,\xi_1,\xi_2,\alpha) &= 0, & P^{(1)}(\tau+T,\xi_1,-\xi_2,\alpha) &= P^{(1)}(\tau,\xi_1,\xi_2,\alpha), \\
    \frac{\partial}{\partial \tau}P^{(2)}(\tau,\xi_1,\xi_2,\alpha) &= 0, & P^{(2)}(\tau+T,\xi_1,-\xi_2,\alpha) &= -P^{(2)}(\tau,\xi_1,\xi_2,\alpha).
\end{align*}
Hence, the maps $p, P^{(1)}$ and $P^{(2)}$ are independent of $\tau$ and of the form
\begin{align*}
    p(\xi_1,\xi_2,\alpha) &= \tilde{a}_{00}(\alpha) + \tilde{a}_{10}(\alpha)\xi_1 + \tilde{a}_{20}(\alpha)\xi_1^2 + \tilde{a}_{02}(\alpha)\xi_2^2 + \mathcal{O}(\|\xi\|^3), \\
    P^{(1)}(\xi_1,\xi_2,\alpha) &= \tilde{b}_{00}(\alpha) + \tilde{b}_{10}(\alpha)\xi_1 + \tilde{b}_{20}(\alpha)\xi_1^2 + \tilde{b}_{02}(\alpha)\xi_2^2 + \tilde{b}_{30}(\alpha) \xi_1^3 + \tilde{b}_{12}(\alpha) \xi_1\xi_2^2 + \mathcal{O}(\|\xi\|^4), \\
    P^{(2)}(\xi_1,\xi_2,\alpha) &= \tilde{c}_{01}(\alpha)\xi_2 + \tilde{c}_{11}(\alpha)\xi_1\xi_2 + \tilde{c}_{21}(\alpha)\xi_1^2\xi_2 + \tilde{c}_{03}(\alpha) \xi_2^3 + \mathcal{O}(\|\xi\|^4).
\end{align*}
To express $\xi_1$ and $\xi_2$ as a function of $t$ instead of $\tau$, we apply the chain rule and perform the substitution $\xi_1 \mapsto - \xi_1$ to obtain eventually
\begin{equation} \label{eq:LPPDNFc01}
    \begin{dcases}
        \dot{\tau} = 1 + \tilde{a}_{00}(\alpha) + (\tilde{a}_{10}(\alpha)-1)\xi_1 + \tilde{a}_{20}(\alpha)\xi_1^2 + \tilde{a}_{02}(\alpha)\xi_2^2 + \mathcal{O}(\|\xi\|^3), \\
        \dot{\xi}_1 = \hat{b}_{00}(\alpha) + \hat{b}_{10}(\alpha)\xi_1 + \hat{b}_{20}(\alpha)\xi_1^2 + \hat{b}_{02}(\alpha)\xi_2^2 + \hat{b}_{30}(\alpha) \xi_1^3 + \hat{b}_{12}(\alpha) \xi_1\xi_2^2 + \mathcal{O}(\|\xi\|^4), \\
        \dot{\xi}_2 = \hat{c}_{01}(\alpha)\xi_2 + \hat{c}_{11}(\alpha)\xi_1\xi_2 + \hat{c}_{21}(\alpha)\xi_1^2\xi_2 + \hat{c}_{03}(\alpha) \xi_2^3 + \mathcal{O}(\|\xi\|^4), \\
    \end{dcases}
\end{equation}
where the $\mathcal{O}$-terms are $2T$-periodic in $\tau$ and depend smoothly on $\alpha$. This sign change is performed to ensure consistency with the standard critical normal form conventions established in \cite[Section 2]{Witte2013}. If we repeat the calculations above at criticality ($\alpha = 0$), we obtain $\tilde{a}_{00}(0) = \tilde{a}_{10}(0) = \hat{b}_{00}(0) = \hat{b}_{10}(0) = \hat{c}_{01}(0) = 0$. This bifurcation is nondegenerate if $\hat{b}_{20}(0)\hat{b}_{02}(0)\hat{c}_{11}(0) \neq 0$. It turns out that we can simplify \eqref{eq:LPPDNFc01} by getting rid of the $\hat{c}_{01}(\alpha)\xi_2$-term, which greatly simplifies the derivation of the NS2 predictor in \cref{subsec:foldflip}.

\begin{lemma}
The parameter-dependent normal form \eqref{eq:LPPDNFc01} can be transformed by an invertible parameter-dependent change of coordinates for sufficiently small $\|\alpha\|$ into
\begin{equation} \label{eq:LPPDNF1}
    \begin{dcases}
        \dot{\tau} = 1 + a_{00}(\alpha)  + (a_{10}(\alpha)-1)\xi_1 + a_{20}(\alpha)\xi_1^2 + a_{02}(\alpha)\xi_2^2 + \mathcal{O}(\|\xi\|^3), \\
        \dot{\xi}_1 = \beta_1(\alpha) + \beta_2(\alpha)\xi_1 + b_{20}(\alpha)\xi_1^2 + b_{02}(\alpha)\xi_2^2 + b_{30}(\alpha) \xi_1^3 + b_{12}(\alpha) \xi_1\xi_2^2 + \mathcal{O}(\|\xi\|^4), \\
        \dot{\xi}_2 = c_{11}(\alpha)\xi_1\xi_2 + c_{21}(\alpha)\xi_1^2\xi_2 + c_{03}(\alpha) \xi_2^3 + \mathcal{O}(\|\xi\|^4), \\
    \end{dcases}
\end{equation}
where the $\mathcal{O}$-terms are $2T$-periodic in $\tau$ and depend smoothly on $\alpha$. Moreover, the coefficients at criticality read ${a}_{00}(0) = {a}_{10}(0) = \beta_1(0) = \beta_2(0) = 0$.
\end{lemma}

\begin{proof}
Consider \eqref{eq:LPPDNFc01} and introduce the parameter-dependent translation $(\eta_1,\eta_2)=(\xi_1+\delta,\xi_2)$, where $\delta=\delta(\alpha)$ will be determined later. Translating the $\mathcal{O}(\|\xi\|^4)$ remainders generates lower-order $\tau$-dependent terms that vanish when $\delta=0$. Their nonzero Fourier modes can be removed up to cubic order by a $2T$-periodic, $\tilde{S}_0$-equivariant near-identity transformation, since the corresponding homological operators are invertible at $(\alpha,\delta)=(0,0)$ and remain so nearby. The zero Fourier modes are absorbed into the normal form coefficients, leaving a uniform $\mathcal{O}(\|\eta\|^4)$ remainder. The resulting system has the form \eqref{eq:LPPDNF1}, with an additional term $c_{01}(\alpha,\delta)\eta_2$ in the last equation, where
\begin{equation*}
    c_{01}(\alpha,\delta)=\hat{c}_{01}(\alpha)-\hat{c}_{11}(\alpha)\delta+\mathcal{O}(\delta^2).
\end{equation*}
Since $c_{01}(0,0)=0$ and $D_\delta c_{01}(0,0)=-\hat{c}_{11}(0)\neq0$, the implicit function theorem yields a unique smooth function $\delta=\delta(\alpha)$ satisfying $\delta(0)=0$ and $c_{01}(\alpha,\delta(\alpha))=0$. Since the transformations reduce to the identity at $\alpha=0$, the critical coefficients remain unchanged. Renaming $\eta$ as $\xi$ completes the proof.
\end{proof}

In the light of the normal form \eqref{eq:LPPDNF1}, this bifurcation is nondegenerate if $b_{20}(0)b_{02}(0)c_{11}(0) \neq 0$ and the transversality condition is satisfied when the map $\alpha \mapsto (\beta_1(\alpha),\beta_2(\alpha))$ is regular at $\alpha = 0$. In that case, we can introduce new unfolding parameters $\beta = (\beta_1,\beta_2)$ to obtain \eqref{eq:LPPDNF}.

\subsection{PDNS normal form} \label{sec:appendixflipNS}
At the PDNS bifurcation, it follows that $\tilde{M}_0 = \text{diag}(0,i\omega_0,-i\omega_0)$. \cref{thm:normalformII} tells us that the maps $p$ and $P = (P^{(1)},P^{(2)})$, that are $2T$-periodic in the first component, must satisfy
\begin{gather*}
    \frac{\partial}{\partial \tau} p(\tau,\xi,\alpha) - \frac{\partial}{\partial \xi}p(\tau,\xi,\alpha) \tilde{M}_0 ^\star\xi = 0, \quad
    \frac{\partial}{\partial \tau} P(\tau,\xi,\alpha) + \tilde{M}_0^\star P(\tau,\xi,\alpha) - \frac{\partial}{\partial \xi} P(\tau,\xi,\alpha)\tilde{M}_0^\star \xi = 0, \\
    p(\tau+T,\xi_1,\xi_2,\overline{\xi_2},\alpha) = p(\tau,-\xi_1,\xi_2,\overline{\xi_2},\alpha), \ P^{(1)}(\tau+T,-\xi_1,\xi_2,\overline{\xi_2},\alpha) = -P^{(1)}(\tau,\xi_1,\xi_2,\overline{\xi_2},\alpha), \\
    P^{(2)}(\tau+T,-\xi_1,\xi_2,\overline{\xi_2},\alpha) = P^{(2)}(\tau,\xi_1,\xi_2,\overline{\xi_2},\alpha).
\end{gather*}
Similar to the computations performed in \cref{sec:appendixR2}, the nonresonance conditions imply that the Taylor polynomials of $p$ and $P$ up to third order in $\xi$ are independent of $\tau$. Moreover, to this order, $p$ and $P^{(2)}$ are even in $\xi_1$, whereas $P^{(1)}$ is odd in $\xi_1$:
\begin{align*}
    p(\xi_1,\xi_2,\overline{\xi_2},\alpha) &= a_{000}(\alpha) + a_{200}(\alpha)\xi_1^2 + a_{011}(\alpha)|\xi_2|^2 + \mathcal{O}(\|\xi\|^4), \\
    P^{(1)}(\xi_1,\xi_2,\overline{\xi_2},\alpha) &= \beta_1(\alpha) \xi_1 + b_{300}(\alpha)\xi_1^3 + b_{111}(\alpha) \xi_1 |\xi_2|^2 + \mathcal{O}(\|\xi\|^4), \\
     P^{(2)}(\xi_1,\xi_2,\overline{\xi_2},\alpha) &= (\beta_2(\alpha) + i \omega(\alpha))\xi_2 + \tilde{c}_{210}(\alpha) \xi_1^2 \xi_2 + \tilde{c}_{021}(\alpha) \xi_2|\xi_2|^2 + \mathcal{O}(\|\xi\|^4).
\end{align*}
To express $\xi$ as a function of $t$, we apply the chain rule to obtain
\begin{equation*}
    \begin{dcases}
        \dot{\tau} = 1+a_{000}(\alpha) + a_{200}(\alpha)\xi_1^2 + a_{011}(\alpha)|\xi_2|^2 + \mathcal{O}(\|\xi\|^4), \\
        \dot{\xi}_1 = \beta_1(\alpha) \xi_1 + b_{300}(\alpha)\xi_1^3 + b_{111}(\alpha) \xi_1 |\xi_2|^2 + \mathcal{O}(\|\xi\|^4), \\
        \dot{\xi}_2 = (\beta_2(\alpha) +i\omega(\alpha))\xi_2 + c_{210}(\alpha)\xi_1^2 \xi_2 + c_{021}(\alpha) \xi_2 |\xi_2|^2 + \mathcal{O}(\|\xi\|^4), \\
    \end{dcases}
\end{equation*}
where the $\mathcal{O}$-terms are $2T$-periodic in $\tau$ and depend smoothly on $\alpha$. If we repeat the calculations above at criticality $(\alpha = 0)$, we obtain $a_{000}(0) = \beta_1(0) = \beta_2(0) = 0$ and $\omega(0) = \omega_0$. This bifurcation is nondegenerate if $b_{300}(0)b_{111}(0) \Re (c_{210}(0)) \Re(c_{021}(0)) \neq 0$ and the transversality condition is satisfied when the map $\alpha \mapsto (\beta_1(\alpha),\beta_2(\alpha))$ is regular at $\alpha = 0$. In that case, we can introduce new unfolding parameters $\beta = (\beta_1,\beta_2)$ to obtain \eqref{eq:PDNSNF}.

\section{Properties of the linear operator \texorpdfstring{$\mathcal{A}_\sigma$}{A sigma}} \label{appendix:Asigma}
Let $\sigma$ be a simple Floquet exponent, and let $\varphi$ and $\varphi^\star$ be the associated $T$-periodic eigenfunction and adjoint eigenfunction satisfying $\mathcal{A} \varphi = \sigma \varphi$ and $\mathcal{A}^\star \varphi^\star = \overline{\sigma} \varphi^\star$, and the normalization condition $\langle \varphi^\star,\varphi \rangle_T = 1$. Furthermore, consider the linear operator $\mathcal{A}_\sigma : \mathcal{D}(\mathcal{A}_\sigma) \subseteq C_T(\mathbb{R},\mathbb{C}^n) \times \mathbb{C} \to C_T(\mathbb{R},\mathbb{C}^n) \times \mathbb{C}$ defined as in the bordered system \eqref{eq:bordered_system}, that is 
\begin{equation*}
    \mathcal{D}(\mathcal{A}_\sigma) \coloneqq C_T^1(\mathbb{R},\mathbb{C}^n) \times \mathbb{C}, \quad 
    \mathcal{A}_\sigma 
    \begin{pmatrix}
        v \\
        s
    \end{pmatrix} \coloneqq
    \begin{pmatrix}
        (\sigma I - \mathcal{A})v + s \varphi\\
        \langle \varphi^\star,v\rangle_T
    \end{pmatrix}.
\end{equation*}

\begin{proposition} \label{prop:Asigma}
The linear operator $\mathcal{A}_\sigma$ is closed and has a bounded inverse $\mathcal{A}_\sigma^{-1}$.
\end{proposition}

\begin{proof}
To prove the closedness of $\mathcal{A}_{\sigma}$, let $((v_m, s_m))_m$ be a sequence in $\mathcal{D}(\mathcal{A}_\sigma)$ such that $(v_m, s_m) \to (v, s)$ and $\mathcal{A}_\sigma (v_m, s_m) \to (w,d)$ in norm as $m \to \infty$. We have to show that $(v,s) \in \mathcal{D}(\mathcal{A}_\sigma)$ and $\mathcal{A}_\sigma (v,s) = (w,d)$. To prove this, note that $(\sigma I - \mathcal{A})v_m +s_m \varphi \to w$ and $s_m \to s$ in norm as $m \to \infty$. Thus, a direct computation yields $(\sigma I - \mathcal{A})v_m \to w - s\varphi$ as $m \to \infty$. Because $\mathcal{A}$ is closed and $I$ is bounded, it follows that $\sigma I - \mathcal{A}$ is closed. Hence, $v \in \mathcal{D}(\sigma I - \mathcal{A}) = C_T^1(\mathbb{R},\mathbb{C}^n)$ due to \eqref{eq:actionA} and $(\sigma I - \mathcal{A})v = w - s \varphi$, and we obtain $(v,s) \in \mathcal{D}(\mathcal{A}_\sigma)$. Since the pairing $\langle \cdot,\cdot \rangle_T$ from \eqref{eq:pairing} is continuous, we obtain that $\langle \varphi^\star,v_m\rangle_T \to \langle \varphi^\star,v\rangle_T=d$ as $m \to \infty$, proving that $\mathcal{A}_\sigma (v,s) = (w,d)$. We conclude that $\mathcal{A}_\sigma$ is closed.

Next, we show that $\mathcal{A}_\sigma$ is bijective. To this end, suppose that $\mathcal{A}_\sigma (v,s) = 0$. Then, $(\sigma I - \mathcal{A})v = -s\varphi$ and $\langle \varphi^\star,v \rangle_T = 0$. Pairing the first equation with $\varphi^\star$ yields $s=0$ as $\langle \varphi^\star,\varphi \rangle_T = 1$, meaning that $v \in \mathcal{N}(\sigma I - \mathcal{A})$. Because $\sigma$ is simple, $v = c \varphi$ for some $c \in \mathbb{C}$. As $\langle \varphi^\star,v \rangle_T = 0$ by assumption, we obtain $c=0$, and thus $v=0$. This proves the injectivity of $\mathcal{A}_\sigma$. To prove the surjectivity of this map, 
let $(w, d) \in C_T(\mathbb{R},\mathbb{C}^n) \times \mathbb{C}$ be given.  Pairing $(\sigma I - \mathcal{A})v + s\varphi = w$ with $\varphi^\star$ uniquely determines $s = \langle \varphi^\star, w \rangle_T$. Thus, $(\sigma I - \mathcal{A})v = \Pi w \coloneqq w - \langle \varphi^\star, w \rangle_T \varphi$. Because $\langle \varphi^\star,\Pi w\rangle_T = 0$, it satisfies \eqref{eq:FSC} and thus \cref{prop:FSC} tells us that $v = v_0 + c \varphi$ for some $v_0 \in C_T^1(\mathbb{R},\mathbb{C}^n)$ and $c \in \mathbb{C}$. Since $\langle \varphi^\star,v \rangle_T = d$, we obtain $c =d - \langle \varphi^\star,v_0\rangle_T$, which proves the surjectivity of $\mathcal{A}_\sigma$.

Finally, since $\mathcal{A}_\sigma$ is closed and bijective, and
$C_T^1(\mathbb{R},\mathbb{C}^n)$ is continuously embedded in
$C_T(\mathbb{R},\mathbb{C}^n)$, the inverse $\mathcal{A}_\sigma^{-1} :
C_T(\mathbb{R},\mathbb{C}^n)\times\mathbb{C}
\to C_T^1(\mathbb{R},\mathbb{C}^n)\times\mathbb{C}$ is an everywhere-defined closed linear operator between Banach
spaces. Hence, the closed graph theorem implies that
$\mathcal{A}_\sigma^{-1}$ is bounded.
\end{proof}

\bibliographystyle{siamplain}
\bibliography{references}

@article{Govaerts2007,
  author  = {Govaerts, Willy and Khoshsiar Ghaziani, Reza and Kuznetsov, {\mbox{Yu}}. A. and Meijer, Hil G. E.},
  title   = {Numerical methods for two-parameter local bifurcation analysis of maps},
  journal = {{SIAM} Journal on Scientific Computing},
  year    = {2007},
  volume  = {29},
  number  = {6},
  pages   = {2644--2667},
  doi     = {10.1137/060653858},
}

@article{Lorenz1963,
  author  = {Lorenz, Edward N.},
  title   = {Deterministic nonperiodic flow},
  journal = {Journal of the Atmospheric Sciences},
  year    = {1963},
  volume  = {20},
  number  = {2},
  pages   = {130--141},
  doi     = {10.1175/1520-0469(1963)020<0130:DNF>2.0.CO;2},
}

@article{PatinoEcheverria2026a,
  author    = {Patiño-Echeverría, Juan and Krauskopf, Bernd and Osinga, Hinke M.},
  title     = {Bifurcations of symmetric periodic orbits in a four-dimensional {Lorenz}-like system and their relation to wild chaos},
  journal   = {Chaos: An Interdisciplinary Journal of Nonlinear Science},
  year      = {2026},
  volume    = {36},
  number    = {11},
  eid       = {113116},
  publisher = {AIP Publishing},
  issn      = {1089-7682},
  month     = nov,
  doi       = {10.1063/5.0352615},
}

@book{Shilnikov2001,
  author    = {Shilnikov, Leonid P. and Shilnikov, Andrey L. and Turaev, Dmitry V. and Chua, Leon O.},
  title     = {Methods of Qualitative Theory in Nonlinear Dynamics},
  subtitle  = {Part II},
  year      = {2001},
  volume    = {5},
  series    = {World Scientific Series on Nonlinear Science, Series A},
  publisher = {World Scientific},
  location  = {Singapore},
  isbn      = {978-981-02-4072-1},
  doi       = {10.1142/4221},
}

@article{PatinoEcheverria2026,
  author  = {Patiño-Echeverría, Juan and Krauskopf, Bernd and Osinga, Hinke M.},
  title   = {Global bifurcation structure of a four-dimensional {Lorenz}-like system with a wild chaotic attractor},
  journal = {Nonlinearity},
  year    = {2026},
  volume  = {39},
  number  = {6},
  eid     = {065010},
  doi     = {10.1088/1361-6544/ae7172},
}

@book{Kuznetsov2023a,
  author    = {Kuznetsov, {\mbox{Yu}}. A.},
  title     = {Elements of Applied Bifurcation Theory},
  year      = {2023},
  edition   = {4},
  volume    = {112},
  series    = {Applied Mathematical Sciences},
  publisher = {Springer},
  location  = {Cham},
  isbn      = {978-3-031-22006-7},
  doi       = {10.1007/978-3-031-22007-4},
}

@misc{PeriodicSwitchingODEs,
  author = {Bosschaert, Maikel M. and Lentjes, Bram and Kuznetsov, {\mbox{Yu}}. A.},
  title  = {{PeriodicSwitchingODEs}},
  year   = {2026},
  url    = {https://github.com/mmbosschaert/PeriodicSwitchingODEs},
}

@article{Broer2010,
  author  = {Broer, Henk W. and Holtman, Sijbo J. and Vegter, Gert and Vitolo, Renato},
  title   = {Dynamics and geometry near resonant bifurcations},
  journal = {Regular and Chaotic Dynamics},
  year    = {2011},
  volume  = {16},
  number  = {1--2},
  pages   = {39--50},
  doi     = {10.1134/S1560354710520023},
}

@article{Liessi2026,
  author  = {Liessi, Davide and Santi, Enrico and Vermiglio, Rossana and Thakur, Mayank and Meijer, Hil G. E. and Scarabel, Francesca},
  title   = {New functionalities in {MatCont}: delay equations and {Lyapunov} exponents},
  journal = {Applied Numerical Mathematics},
  year    = {2027},
  volume  = {231},
  pages   = {1--17},
  doi     = {10.1016/j.apnum.2026.09.004},
}

@article{Kuznetsov2008,
  author  = {Kuznetsov, {\mbox{Yu}}. A. and Meijer, Hil G. E. and Govaerts, Willy and Sautois, Bart},
  title   = {Switching to nonhyperbolic cycles from codim 2 bifurcations of equilibria in {ODEs}},
  journal = {Physica D: Nonlinear Phenomena},
  year    = {2008},
  volume  = {237},
  number  = {23},
  pages   = {3061--3068},
  doi     = {10.1016/j.physd.2008.06.006},
}

@article{Witte2014,
  author  = {De Witte, Virginie and Govaerts, Willy and Kuznetsov, {\mbox{Yu}}. A. and Meijer, Hil G. E.},
  title   = {Analysis of bifurcations of limit cycles with {Lyapunov} exponents and numerical normal forms},
  journal = {Physica D: Nonlinear Phenomena},
  year    = {2014},
  volume  = {269},
  pages   = {126--141},
  doi     = {10.1016/j.physd.2013.12.002},
}

@article{LentjesCMODE,
  author  = {Lentjes, Bram and Windmolders, Mattias and Kuznetsov, {\mbox{Yu}}. A.},
  title   = {Periodic center manifolds for nonhyperbolic limit cycles in {ODEs}},
  journal = {International Journal of Bifurcation and Chaos},
  year    = {2023},
  volume  = {33},
  number  = {15},
  eid     = {2350184},
  doi     = {10.1142/S0218127423501845},
}

@article{Kuznetsov2005,
  author  = {Kuznetsov, {\mbox{Yu}}. A. and Govaerts, Willy and Doedel, Eusebius J. and Dhooge, Annick},
  title   = {Numerical periodic normalization for codim 1 bifurcations of limit cycles},
  journal = {{SIAM} Journal on Numerical Analysis},
  year    = {2005},
  volume  = {43},
  number  = {4},
  pages   = {1407--1435},
  doi     = {10.1137/040611306},
}

@article{Kuznetsov1999,
  author  = {Kuznetsov, {\mbox{Yu}}. A.},
  title   = {Numerical normalization techniques for all codim 2 bifurcations of equilibria in {ODE's}},
  journal = {{SIAM} Journal on Numerical Analysis},
  year    = {1999},
  volume  = {36},
  number  = {4},
  pages   = {1104--1124},
  doi     = {10.1137/S0036142998335005},
}

@article{Bosschaert2024a,
  author  = {Bosschaert, Maikel M. and Kuznetsov, {\mbox{Yu}}. A.},
  title   = {Bifurcation analysis of {Bogdanov--Takens} bifurcations in delay differential equations},
  journal = {{SIAM} Journal on Applied Dynamical Systems},
  year    = {2024},
  volume  = {23},
  number  = {1},
  pages   = {553--591},
  doi     = {10.1137/22M1527532},
}

@book{Hale1993,
  author    = {Hale, Jack K. and Verduyn Lunel, Sjoerd M.},
  title     = {Introduction to Functional Differential Equations},
  year      = {1993},
  volume    = {99},
  series    = {Applied Mathematical Sciences},
  publisher = {Springer},
  location  = {New York},
  doi       = {10.1007/978-1-4612-4342-7},
}

@misc{Bosschaert2024c,
  author = {Bosschaert, Maikel M. and Lentjes, Bram and Spek, Len and Kuznetsov, {\mbox{Yu}}. A.},
  title  = {{PeriodicNormalizationDDEs}},
  year   = {2024},
  url    = {https://github.com/mmbosschaert/PeriodicNormalizationDDEs},
}

@book{Diekmann1995,
  author    = {Diekmann, Odo and van Gils, Stephan A. and Verduyn Lunel, Sjoerd M. and Walther, Hans-Otto},
  title     = {Delay Equations: Functional-, Complex-, and Nonlinear Analysis},
  year      = {1995},
  volume    = {110},
  series    = {Applied Mathematical Sciences},
  publisher = {Springer},
  location  = {New York},
  doi       = {10.1007/978-1-4612-4206-2},
}

@article{Article1,
  author  = {Lentjes, Bram and Spek, Len and Bosschaert, Maikel M. and Kuznetsov, {\mbox{Yu}}. A.},
  title   = {Periodic center manifolds for {DDEs} in the light of suns and stars},
  journal = {Journal of Dynamics and Differential Equations},
  year    = {2025},
  volume  = {37},
  number  = {1},
  pages   = {815--858},
  doi     = {10.1007/s10884-023-10289-9},
}

@article{Broer2003,
  author  = {Broer, Henk W. and Golubitsky, Martin and Vegter, Gert},
  title   = {The geometry of resonance tongues: a singularity theory approach},
  journal = {Nonlinearity},
  year    = {2003},
  volume  = {16},
  number  = {4},
  pages   = {1511--1538},
  doi     = {10.1088/0951-7715/16/4/319},
}

@article{Bosschaert2024,
  author  = {Bosschaert, Maikel M. and Kuznetsov, {\mbox{Yu}}. A.},
  title   = {Interplay between normal forms and center manifold reduction for homoclinic predictors near {Bogdanov--Takens} bifurcation},
  journal = {{SIAM} Journal on Applied Dynamical Systems},
  year    = {2024},
  volume  = {23},
  number  = {1},
  pages   = {410--439},
  doi     = {10.1137/22M151354X},
}

@article{Dhooge2003,
  author  = {Dhooge, Annick and Govaerts, Willy and Kuznetsov, {\mbox{Yu}}. A.},
  title   = {{MatCont}: a {MATLAB} package for numerical bifurcation analysis of {ODEs}},
  journal = {{ACM} Transactions on Mathematical Software},
  year    = {2003},
  volume  = {29},
  number  = {2},
  pages   = {141--164},
  doi     = {10.1145/779359.779362},
}

@misc{Veltz2020,
  author  = {Veltz, Romain},
  title   = {{BifurcationKit.jl}},
  year    = {2020},
  version = {1},
  url     = {https://hal.science/hal-02902346},
}

@book{Arnold1988,
  author    = {Arnold, Vladimir I.},
  title     = {Geometrical Methods in the Theory of Ordinary Differential Equations},
  year      = {1988},
  edition   = {2},
  volume    = {250},
  series    = {Grundlehren der mathematischen Wissenschaften},
  publisher = {Springer},
  location  = {New York},
  isbn      = {978-1-4612-1037-5},
  doi       = {10.1007/978-1-4612-1037-5},
}

@book{Guckenheimer1983,
  author    = {Guckenheimer, John and Holmes, Philip},
  title     = {Nonlinear Oscillations, Dynamical Systems, and Bifurcations of Vector Fields},
  year      = {1983},
  volume    = {42},
  series    = {Applied Mathematical Sciences},
  publisher = {Springer},
  location  = {New York},
  doi       = {10.1007/978-1-4612-1140-2},
}

@article{Neirynck2016,
  author  = {Neirynck, Niels and Al-Hdaibat, Bashir and Govaerts, Willy and Kuznetsov, {\mbox{Yu}}. A. and Meijer, Hil G. E.},
  title   = {Using {MatContM} in the study of a nonlinear map in economics},
  journal = {Journal of Physics: Conference Series},
  year    = {2016},
  volume  = {692},
  number  = {1},
  eid     = {012013},
  doi     = {10.1088/1742-6596/692/1/012013},
}

@book{Ascher1995,
  author    = {Ascher, Uri M. and Mattheij, Robert M. M. and Russell, Robert D.},
  title     = {Numerical Solution of Boundary Value Problems for Ordinary Differential Equations},
  year      = {1995},
  volume    = {13},
  series    = {Classics in Applied Mathematics},
  publisher = {Society for Industrial and Applied Mathematics},
  location  = {Philadelphia, PA},
  isbn      = {978-0-89871-354-1},
  doi       = {10.1137/1.9781611971231},
}

@article{Boor1973,
  author  = {de Boor, Carl and Swartz, Blair},
  title   = {Collocation at {Gaussian} points},
  journal = {{SIAM} Journal on Numerical Analysis},
  year    = {1973},
  volume  = {10},
  number  = {4},
  pages   = {582--606},
  doi     = {10.1137/0710052},
}

@manual{Meijer2017,
  author = {Meijer, Hil G. E. and Govaerts, Willy and Kuznetsov, {\mbox{Yu}}. A. and Khoshsiar Ghaziani, Reza and Neirynck, Niels},
  title  = {{MatContM}: a toolbox for continuation and bifurcation of cycles of maps: command line use},
  year   = {2017},
  month  = nov,
  url    = {https://sourceforge.net/projects/matcont/files/Documentation/MatContMAP/docMatContMNov2017.pdf/download},
}

@article{Moore2008,
  author    = {Moore, Gerald},
  title     = {From {Hopf} to {Neimark--Sacker} bifurcation: a computational algorithm},
  journal   = {International Journal of Computing Science and Mathematics},
  year      = {2008},
  volume    = {2},
  number    = {1--2},
  pages     = {132--180},
  publisher = {Inderscience Publishers},
  issn      = {1752-5063},
  doi       = {10.1504/IJCSM.2008.019726},
}

@incollection{Meijer2013,
  author    = {Meijer, Hil G. E. and Dercole, Fabio and Oldeman, Bart},
  title     = {Numerical bifurcation analysis},
  booktitle = {Encyclopedia of Complexity and Systems Science},
  year      = {2013},
  pages     = {1--36},
  publisher = {Springer},
  location  = {New York},
  doi       = {10.1007/978-3-642-27737-5\_373-3},
}

@incollection{Beyn2002,
  author    = {Beyn, Wolf-Jürgen and Champneys, Alan R. and Doedel, Eusebius J. and Govaerts, Willy and Kuznetsov, {\mbox{Yu}}. A. and Sandstede, Björn},
  editor    = {Fiedler, Bernold},
  title     = {Numerical continuation, and computation of normal forms},
  booktitle = {Handbook of Dynamical Systems},
  year      = {2002},
  volume    = {2},
  pages     = {149--219},
  publisher = {Elsevier},
  location  = {Amsterdam},
  doi       = {10.1016/S1874-575X(02)80025-X},
}

@article{Jorba2001,
  author  = {Jorba, {\`A}ngel},
  title   = {Numerical computation of the normal behaviour of invariant curves of $n$-dimensional maps},
  journal = {Nonlinearity},
  year    = {2001},
  volume  = {14},
  number  = {5},
  pages   = {943--976},
  doi     = {10.1088/0951-7715/14/5/303},
}

@article{Schilder2005,
  author  = {Schilder, Frank and Osinga, Hinke M. and Vogt, Werner},
  title   = {Continuation of quasi-periodic invariant tori},
  journal = {{SIAM} Journal on Applied Dynamical Systems},
  year    = {2005},
  volume  = {4},
  number  = {3},
  pages   = {459--488},
  doi     = {10.1137/040611240},
}

@article{Schilder2006,
  author  = {Schilder, Frank and Vogt, Werner and Schreiber, Stephan and Osinga, Hinke M.},
  title   = {{Fourier} methods for quasi-periodic oscillations},
  journal = {International Journal for Numerical Methods in Engineering},
  year    = {2006},
  volume  = {67},
  number  = {5},
  pages   = {629--671},
  doi     = {10.1002/nme.1632},
}

@article{Kuznetsov2005a,
  author  = {Kuznetsov, {\mbox{Yu}}. A. and Meijer, Hil G. E.},
  title   = {Numerical normal forms for codim 2 bifurcations of fixed points with at most two critical eigenvalues},
  journal = {{SIAM} Journal on Scientific Computing},
  year    = {2005},
  volume  = {26},
  number  = {6},
  pages   = {1932--1954},
  doi     = {10.1137/030601508},
}

@article{Dhooge2008,
  author  = {Dhooge, Annick and Govaerts, Willy and Kuznetsov, {\mbox{Yu}}. A. and Meijer, Hil G. E. and Sautois, Bart},
  title   = {New features of the software {MatCont} for bifurcation analysis of dynamical systems},
  journal = {Mathematical and Computer Modelling of Dynamical Systems},
  year    = {2008},
  volume  = {14},
  number  = {2},
  pages   = {147--175},
  doi     = {10.1080/13873950701742754},
}

@article{Article3,
  author  = {Bosschaert, Maikel M. and Lentjes, Bram and Spek, Len and Kuznetsov, {\mbox{Yu}}. A.},
  title   = {Numerical periodic normalization at codim 1 bifurcations of limit cycles in {DDEs}},
  journal = {{SIAM} Journal on Applied Dynamical Systems},
  year    = {2026},
  volume  = {25},
  number  = {2},
  pages   = {861--901},
  doi     = {10.1137/25M1763573},
}

@article{Article2,
  author  = {Lentjes, Bram and Spek, Len and Bosschaert, Maikel M. and Kuznetsov, {\mbox{Yu}}. A.},
  title   = {Periodic normal forms for bifurcations of limit cycles in {DDEs}},
  journal = {Journal of Differential Equations},
  year    = {2025},
  volume  = {423},
  pages   = {631--694},
  doi     = {10.1016/j.jde.2025.01.064},
}

@article{Lorenz1984,
  author  = {Lorenz, Edward N.},
  title   = {Irregularity: a fundamental property of the atmosphere},
  journal = {Tellus A: Dynamic Meteorology and Oceanography},
  year    = {1984},
  volume  = {36},
  number  = {2},
  pages   = {98--110},
  doi     = {10.3402/tellusa.v36i2.11473},
}

@article{Shilnikov1995,
  author  = {Shilnikov, Andrey L. and Nicolis, Gregoire and Nicolis, Catherine},
  title   = {Bifurcation and predictability analysis of a low-order atmospheric circulation model},
  journal = {International Journal of Bifurcation and Chaos},
  year    = {1995},
  volume  = {5},
  number  = {6},
  pages   = {1701--1711},
  doi     = {10.1142/S0218127495001253},
}

@article{Veen2003,
  author  = {van Veen, Lennaert},
  title   = {Baroclinic flow and the {Lorenz-84} model},
  journal = {International Journal of Bifurcation and Chaos},
  year    = {2003},
  volume  = {13},
  number  = {8},
  pages   = {2117--2139},
  doi     = {10.1142/S0218127403007904},
}

@article{Bosschaert2020,
  author  = {Bosschaert, Maikel M. and Janssens, Sebastiaan G. and Kuznetsov, {\mbox{Yu}}. A.},
  title   = {Switching to nonhyperbolic cycles from codimension two bifurcations of equilibria of delay differential equations},
  journal = {{SIAM} Journal on Applied Dynamical Systems},
  year    = {2020},
  volume  = {19},
  number  = {1},
  pages   = {252--303},
  doi     = {10.1137/19M1243993},
}

@article{Dumortier2013,
  author  = {Dumortier, Freddy and Ibáñez, Santiago and Kokubu, Hiroshi and Simó, Carles},
  title   = {About the unfolding of a {Hopf}-zero singularity},
  journal = {Discrete and Continuous Dynamical Systems},
  year    = {2013},
  volume  = {33},
  number  = {10},
  pages   = {4435--4471},
  doi     = {10.3934/dcds.2013.33.4435},
}

@article{Baldoma2020,
  author  = {Baldomá, Inmaculada and Ibáñez, Santiago and Seara, Teresa M.},
  title   = {{Hopf}-zero singularities truly unfold chaos},
  journal = {Communications in Nonlinear Science and Numerical Simulation},
  year    = {2020},
  volume  = {84},
  eid     = {105162},
  doi     = {10.1016/j.cnsns.2019.105162},
}

@article{Gaspard1993,
  author  = {Gaspard, Pierre},
  title   = {Local birth of homoclinic chaos},
  journal = {Physica D: Nonlinear Phenomena},
  year    = {1993},
  volume  = {62},
  number  = {1--4},
  pages   = {94--122},
  doi     = {10.1016/0167-2789(93)90276-7},
}

@article{Champneys2004,
  author  = {Champneys, Alan R. and Kirk, Vivien},
  title   = {The entwined wiggling of homoclinic curves emerging from saddle-node/{Hopf} instabilities},
  journal = {Physica D: Nonlinear Phenomena},
  year    = {2004},
  volume  = {195},
  number  = {1--2},
  pages   = {77--105},
  doi     = {10.1016/j.physd.2004.03.004},
}

@article{Witte2013,
  author  = {De Witte, Virginie and Della Rossa, Fabio and Govaerts, Willy and Kuznetsov, {\mbox{Yu}}. A.},
  title   = {Numerical periodic normalization for codim 2 bifurcations of limit cycles: computational formulas, numerical implementation, and examples},
  journal = {{SIAM} Journal on Applied Dynamical Systems},
  year    = {2013},
  volume  = {12},
  number  = {2},
  pages   = {722--788},
  doi     = {10.1137/120874904},
}

@book{Iooss1999,
  author    = {Iooss, Gérard and Adelmeyer, Moritz},
  title     = {Topics in Bifurcation Theory and Applications},
  year      = {1999},
  edition   = {2},
  publisher = {World Scientific},
  location  = {Singapore},
  doi       = {10.1142/3990},
}

@article{Iooss1988,
  author  = {Iooss, Gérard},
  title   = {Global characterization of the normal form for a vector field near a closed orbit},
  journal = {Journal of Differential Equations},
  year    = {1988},
  volume  = {76},
  number  = {1},
  pages   = {47--76},
  doi     = {10.1016/0022-0396(88)90063-0},
}

@article{Govaerts2005,
  author    = {Govaerts, Willy and Kuznetsov, {\mbox{Yu}}. and Dhooge, Annick},
  title     = {Numerical continuation of bifurcations of limit cycles in {MATLAB}},
  journal   = {{SIAM} Journal on Scientific Computing},
  year      = {2005},
  volume    = {27},
  number    = {1},
  pages     = {231--252},
  publisher = {Society for Industrial & Applied Mathematics (SIAM)},
  issn      = {1095-7197},
  month     = jan,
  doi       = {10.1137/030600746},
}

@article{Krauskopf1994,
  author  = {Krauskopf, Bernd},
  title   = {Bifurcation sequences at 1:4 resonance: an inventory},
  journal = {Nonlinearity},
  year    = {1994},
  volume  = {7},
  number  = {3},
  pages   = {1073--1091},
  doi     = {10.1088/0951-7715/7/3/017},
}

@misc{DellaRossa2011,
  author      = {Della Rossa, Fabio and De Witte, Virginie and Govaerts, Willy and Kuznetsov, {\mbox{Yu}}. A.},
  title       = {Numerical periodic normalization for codim 2 bifurcations of limit cycles},
  year        = {2011},
  eprinttype  = {arXiv},
  eprintclass = {math.DS},
  doi         = {10.48550/arXiv.1111.4445},
}

@book{Kuznetsov2019,
  author    = {Kuznetsov, {\mbox{Yu}}. A. and Meijer, Hil G. E.},
  title     = {Numerical Bifurcation Analysis of Maps},
  subtitle  = {From Theory to Software},
  year      = {2019},
  publisher = {Cambridge University Press},
  location  = {Cambridge},
  isbn      = {978-1-108-49967-5},
  doi       = {10.1017/9781108585804},
}

@article{Yu2025,
  author  = {Yu, Fei and Gracia, Yumba Musoya and Guo, Rongyao and Ying, Zhijie and Xu, Jiarong and Yao, Wei and Jin, Jie and Lin, Hairong},
  title   = {Dynamic analysis and application of {6D} multistable memristive chaotic system with wide range of hyperchaotic states},
  journal = {Axioms},
  year    = {2025},
  volume  = {14},
  number  = {8},
  eid     = {638},
  doi     = {10.3390/axioms14080638},
}

\end{sloppypar}
\end{document}